\documentclass[11pt]{amsart}
\usepackage{amsmath,amssymb,needspace}
\usepackage{tikz}
\usetikzlibrary{arrows.meta}
\usepackage[margin=1in]{geometry}
\usepackage[colorlinks=true,linkcolor=blue,citecolor=blue,
 pdftitle={Sharp logarithmic improvements for spectral projections}]{hyperref}
\numberwithin{equation}{section}
\newtheorem{theorem}{Theorem}[section]
\newtheorem{corollary}[theorem]{Corollary}
\newtheorem{proposition}[theorem]{Proposition}
\newtheorem{lemma}[theorem]{Lemma}
\theoremstyle{remark}
\newcommand{\iu}{\mathrm{i}}
\newcommand{\R}{\mathbb R}
\newcommand{\Z}{\mathbb Z}
\newcommand{\Sp}{\operatorname{Sp}}
\DeclareMathOperator{\supp}{supp}
\title[Logarithmic improvements for spectral projections]{Sharp logarithmic improvements for spectral projections}
\author[C. Zhang]{Cheng Zhang}
\address{Yau Mathematical Sciences Center, Tsinghua University, Beijing 100084, P.R. China}
\email{czhang98@tsinghua.edu.cn}
\date{}
\begin{document}
\begin{abstract}
We establish sharp $L^2\to L^q$ bounds for spectral projections onto windows of width $1/\log\lambda$ on product manifolds, manifolds without conjugate points, and manifolds with Anosov geodesic flow. The proof combines microlocal decomposition and long-time wave kernel estimates with transverse determinant bounds derived from the product structure or Jacobi fields.
\end{abstract}
\maketitle
\enlargethispage{3pt}

\section{Introduction}
Spectral projection bounds quantify the concentration of high-frequency functions on manifolds. We study how global geometry improves these bounds for shrinking spectral windows. We establish sharp logarithmic improvements on product manifolds, manifolds without conjugate points, and manifolds with Anosov geodesic flow. The latter two classes include manifolds of nonpositive and negative sectional curvature, respectively.

Let $(M,g)$ be a smooth closed Riemannian manifold of dimension $n\ge2$,
with volume measure $dV_g$.
For $\lambda\ge e$, let
\begin{equation}\label{eq:main-parameters}
 P=\sqrt{-\Delta_g},\qquad q_c=\frac{2(n+1)}{n-1},\qquad
 \Pi_\lambda=\mathbf1_{[\lambda,\lambda+1/\log\lambda]}(P).
\end{equation}
Here $\mathbf1_I(P)$ is the spectral projection of $P$ onto $I$.
Write $\|A\|_{p\to q}$ for the operator norm from $L^p(M,dV_g)$ to
$L^q(M,dV_g)$. We write $A\lesssim B$ if $A\le CB$, with a constant
independent of the frequency, and $A\approx B$ if $A\lesssim B\lesssim A$.
For $2\le q\le\infty$, let $1/\infty=0$ and
\begin{equation}\label{eq:all-exponents}
 \sigma(q)=\max\bigg\{
 \frac{n-1}{2}\Big(\frac12-\frac1q\Big),\
 \frac{n-1}{2}-\frac nq\bigg\}.
\end{equation}
Sogge's unit-band estimate \cite{Sog88} is
\begin{equation}\label{eq:sogge-unit-band}
 \|\mathbf1_{[\lambda,\lambda+1]}(P)\|_{2\to q}
 \lesssim_{M,q}\lambda^{\sigma(q)},\qquad 2\le q\le\infty.
\end{equation}
The two powers in \eqref{eq:all-exponents} agree at
$\sigma(q_c)=1/q_c$. The bound \eqref{eq:sogge-unit-band} is sharp on
every closed manifold \cite[Introduction]{HS}: for each fixed $q$,
a matching lower bound holds along a sequence $\lambda_j\to\infty$.
We use this meaning of sharpness throughout. When the window width tends
to zero, improvements depend on the global geometry of $M$.
The upper bounds below also apply to eigenfunctions, since $Pe_\lambda=\lambda e_\lambda$
implies $\Pi_\lambda e_\lambda=e_\lambda$.

\subsection{Product manifolds}
For $2\le k\le n$, let
\begin{equation}\label{eq:product-exponents}
 \beta_k(q)=
 \begin{cases}
 \dfrac{k-1}{2}\Big(\dfrac12-\dfrac1q\Big),&2\le q\le q_c,\\[3pt]
 \dfrac12,&q_c<q\le\infty,
 \end{cases}
 \qquad \beta_*=\beta_k(q_c)=\frac{k-1}{2(n+1)}.
\end{equation}

\begin{theorem}\label{thm:product}
Let $(M,g)=\prod_{i=1}^k(M_i,g_i)$ be a product of $k\ge2$ smooth closed
Riemannian manifolds of dimensions $n_i\ge1$, with $\sum_i n_i=n$.
For $2<q\le\infty$,
\begin{equation}\label{eq:all-upper}
 \|\Pi_\lambda\|_{2\to q}
 \lesssim_{M,q}\lambda^{\sigma(q)}(\log\lambda)^{-\beta_k(q)} .
\end{equation}
For every tuple $(n_1,\dots,n_k)$, the product of round unit spheres
$\prod_i S^{n_i}$ admits one sequence $\lambda_j\to\infty$ and
$u_j=\Pi_{\lambda_j}u_j$, $\|u_j\|_2=1$, such that
\begin{equation}\label{eq:sphere-lower-all}
 \|u_j\|_q\gtrsim_n
 \lambda_j^{\sigma(q)}(\log\lambda_j)^{-\beta_k(q)}
 \qquad (2<q\le q_c).
\end{equation}
For $q>q_c$ the exponent $1/2$ is sharp on every such product.
\end{theorem}

At fixed total dimension, each additional factor contributes $1/(2(n+1))$
to the critical logarithmic exponent, with no curvature assumption on the factors. For $k=n$
the product is locally flat and $\beta_n(q)=\sigma(q)$ for $2<q\le q_c$.
For $q>q_c$, Canzani and Galkowski already obtained \eqref{eq:all-upper}
\cite[Theorem~1.1 and pp.~2268--2269]{CG23}.
Huang, Sogge and Taylor \cite[Section~2, after Corollary~2.4]{HST}
emphasized the difficulty of obtaining any gain for $2<q\le q_c$
and suggested a Kakeya--Nikodym approach for this range.
Theorem~\ref{thm:product} determines the optimal logarithmic exponents
throughout this range for the class of products with $k$ factors.
Moreover, the question of combining gains from both factors was also raised in
\cite[Section~4, final remark]{HST}. For $2<q\le q_c$, joining two blocks
of at least two factors adds $\frac12(\frac12-\frac1q)$ to the sum of
their logarithmic exponents by \eqref{eq:product-exponents}.

\subsection{Manifolds without conjugate points}
A manifold has \emph{no conjugate points} if a Jacobi field vanishing at
two distinct times along a geodesic is identically zero.
Write $K_g(x,V)$ for the sectional curvature of a two-plane $V\subset T_xM$.
Nonpositive sectional curvature $K_g\le0$ implies the absence of conjugate points.

\begin{theorem}\label{thm:no-conjugate}
If $(M,g)$ has no conjugate points, then
\begin{equation}\label{eq:geometric-low}
 \|\Pi_\lambda\|_{2\to q}\lesssim_{M,q}\lambda^{\sigma(q)}
 \begin{cases}
  (\log\lambda)^{-\sigma(q)},&2<q\le q_c,\\
  (\log\lambda)^{-1/2},&q_c<q\le\infty.
 \end{cases}
\end{equation}
For each fixed $2<q\le q_c$, the first bound is sharp on every closed
flat manifold. For $q>q_c$, the second is sharp on every closed manifold
without conjugate points.
\end{theorem}

At $q_c$ the gain is $(\log\lambda)^{-1/q_c}$. For $K_g\le0$,
B\'erard obtained the gain at $q=\infty$ \cite{Berard}, Hassell and Tacy
proved the supercritical bound \cite{HT}, Blair and Sogge obtained a
critical gain \cite[Theorem~1.1]{BS19}, and Huang and Sogge determined
the sharp powers for $2<q\le q_c$ \cite[Theorem~1.1]{HS}.
Bonthonneau extended the supercritical bound to manifolds without
conjugate points \cite[p.~1277]{Bonthonneau}.
Hassell and Tacy asked whether any positive logarithmic gain holds at
$q_c$, including on surfaces without conjugate points
\cite[Introduction]{HT}. Blair and Sogge obtained conditional critical
and subcritical gains without conjugate points and noted that their
Jacobi growth hypothesis remained open in this generality
\cite[Theorem~5.1 and Remarks~5.2--5.3]{BS19}.
Theorem~\ref{thm:no-conjugate} gives the sharp powers under the
no-conjugate-points hypothesis alone.

\subsection{Manifolds with Anosov geodesic flow}
The geodesic flow $\Phi_t$ on the unit cosphere bundle $S^*M$ is
\emph{Anosov} if there is a continuous $D\Phi_t$-invariant splitting
$T(S^*M)=E^s\oplus\mathbb RX\oplus E^u$, where $E^s$ and $E^u$ are the
stable and unstable bundles, $X$ generates the flow, and, for some $C,a>0$,
\[
 \|D\Phi_t|_{E^s}\|+\|D\Phi_{-t}|_{E^u}\|\le Ce^{-at}
 \qquad(t\ge0).
\]
On a closed manifold the following implications hold
\cite{Eberlein,Klingenberg,Mane}.
\begin{equation}\label{eq:geometric-implications}
 K_g<0\quad\Longrightarrow\quad\text{Anosov geodesic flow}
       \quad\Longrightarrow\quad\text{no conjugate points}.
\end{equation}

\begin{theorem}\label{thm:anosov}
If the geodesic flow of $(M,g)$ is Anosov, then for every fixed
$2<q\le\infty$,
\begin{equation}\label{eq:geometric-high}
 \|\Pi_\lambda\|_{2\to q}
 \lesssim_{M,q}\lambda^{\sigma(q)}(\log\lambda)^{-1/2}.
\end{equation}
For every such $q$ the bound is sharp on $(M,g)$.
\end{theorem}

Blair and Sogge already obtained a positive logarithmic gain for manifolds with Anosov geodesic flow \cite[Theorem~5.1 and Remark~5.2]{BS19}.
Huang and Sogge proved \eqref{eq:geometric-high} for $K_g<0$ and
suggested extending the required microlocal kernel estimates to manifolds with Anosov geodesic flow \cite[Theorem~1.1 and p.~954]{HS}.
Theorem~\ref{thm:anosov} extends these sharp logarithmic bounds to all
manifolds with Anosov geodesic flow.
At $q_c$ the gain over \eqref{eq:geometric-low} is a further factor
$(\log\lambda)^{-1/(n+1)}$.

\subsection{Related estimates and smaller windows}
All three geometric classes admit a logarithmic improvement in the
pointwise and global Weyl laws. Let $B^n$ be the Euclidean unit ball and
$|M|=\int_MdV_g$. As $\mu\to\infty$,
\begin{equation}\label{eq:product-local-weyl}
 \begin{aligned}
 E_\mu(x):=\mathbf1_{[0,\mu]}(P)(x,x)
 &=\frac{|B^n|}{(2\pi)^n}\mu^n
  +O_M\!\Big(\frac{\mu^{n-1}}{\log\mu}\Big),\\
 \int_M E_\mu(x)\,dV_g(x)
 &=\frac{|B^n||M|}{(2\pi)^n}\mu^n
  +O_M\!\Big(\frac{\mu^{n-1}}{\log\mu}\Big).
 \end{aligned}
\end{equation}
On products, these bounds were proved by Canzani and Galkowski
\cite[Theorems~1,~3 and Appendix~B.1.1]{CGWeyl}.
Iosevich and Wyman had obtained $o(\mu^{n-1})$ for general products and
$O(\mu^{n-1-(k-1)/(k+1)})$ for products of $k$ round spheres
\cite{IW}. Wang extended the latter remainder to products of Zoll manifolds
\cite[Theorem~1.4]{WangZoll}. Huang, Sogge and Taylor proved transfer
theorems for Weyl remainders on products \cite{HST}.
Without conjugate points, \eqref{eq:product-local-weyl} follows from
B\'erard and Bonthonneau \cite{Berard,Bonthonneau}, so it also holds for
manifolds with Anosov geodesic flow. Keeler extended the pointwise result to the
two-point kernel and its derivatives \cite[Theorem~1.1]{Keeler}.

Let $E_{\lambda-}$ denote the left limit of $E_\mu$ at $\lambda$.
Orthogonality and \eqref{eq:product-local-weyl} give the $L^\infty$ bound
\begin{equation}\label{eq:cg-product-window-infty}
 \|\Pi_\lambda\|_{2\to\infty}^2
 =\sup_{x\in M}\big(E_{\lambda+1/\log\lambda}(x)-E_{\lambda-}(x)\big)
 \lesssim_M\lambda^{n-1}/\log\lambda .
\end{equation}
On products, the same bound follows from the quasimode estimate in
\cite[Corollary~8]{CGbeams}.
On rectangular flat tori it also follows from Landau's lattice point
remainder \cite[Section~4]{Landau} and the shell count in \cite[(1.3)]{GRM}.
The bounds at $q=\infty$ in Theorems~\ref{thm:product}--\ref{thm:anosov},
\eqref{eq:return-bin-power} and the short-time local Weyl expansion
also recover \eqref{eq:product-local-weyl}
by the Fourier--Tauberian argument of \cite[Section~4]{Hor68}.

For $q>q_c$, the common gain $(\log\lambda)^{-1/2}$ for these three geometric classes was already known
\cite{Bonthonneau,CG23,HT}.
For $2<q\le q_c$, our Theorems~\ref{thm:product}--\ref{thm:anosov} give
the sharp logarithmic exponents $\beta_k(q)$, $\sigma(q)$ and $1/2$,
respectively.

At window width $\lambda^{-1}$, Huang, Sogge and Taylor \cite[Theorem~2.3 and Corollaries~2.4--2.5]{HST} obtained power
improvements on products of two round unit spheres for every $q>2$, and on
products with suitable spherical or toral factors for larger $q$.
Germain and Rydin Myerson formulated the thin-window problem on flat tori
and studied related estimates on cylinders \cite{GMcyl,GRM}.
For rectangular tori,
Blair, Huang and Sogge \cite[Theorem~6.1]{BHS} proved the critical bound
$\lambda^{1/q_c}T^{-1/q_c}$ for windows of width $1/T$ and
$1\le T\le\lambda^{1/(n+3)-\varepsilon}$, $0<\varepsilon<1/(n+3)$.
On arbitrary flat tori, Pezzi's critical estimate \cite{Pezzi} and
$L^2$ interpolation give, for $0<\varepsilon<1$,
\begin{equation}\label{eq:flat-critical-comparison}
 \|\mathbf1_{[\lambda,\lambda+w]}(P)\|_{2\to q}
 \lesssim_{\mathbb T^n,q,\varepsilon}(\lambda w)^{\sigma(q)},
 \qquad 2\le q\le q_c,\quad \lambda^{-1+\varepsilon}<w\le1 .
\end{equation}
For generic tori and further results in dimensions two and three,
see \cite{DGtor,GRMg,GRMP}.

Iosevich and Wyman \cite[Conjecture~1.8]{IW} conjectured a power improvement in the global Weyl
remainder on every nontrivial product.
For spectral projections on general products, the corresponding open question
is whether, for each $q>2$, there exist $\varepsilon,\delta>0$ such that
\begin{equation}\label{eq:power-saving-goal}
 \|\mathbf1_{[\lambda,\lambda+\lambda^{-\varepsilon}]}(P)\|_{2\to q}
 \lesssim_{M,q}\lambda^{\sigma(q)-\delta}.
\end{equation}
This would give the same power saving for individual eigenfunctions.
The errors in \eqref{eq:preimage-input-frame} and
\eqref{eq:return-axis-localization} are controlled by
$e^{CT}\lambda^{-1/8}$ at $\theta=\lambda^{-3/8}$. The proof therefore
reaches $T=c\log\lambda$ for small $c$, while \eqref{eq:power-saving-goal}
requires control up to times of order $\lambda^\varepsilon$.

\subsection{Proof and organization}
Our proof combines the microlocal techniques of Blair and Sogge
\cite{BS19}, Blair, Huang and Sogge \cite{BHS}, and Huang and Sogge
\cite{HS} with new long-time wave kernel estimates based on transverse
determinant bounds. We take $T=c\log\lambda$.
On products, factor-speed variation gives the block $\tau I_{k-1}$
in \eqref{eq:direct-return-matrix}, hence the kernel factor
$|\tau|^{-(k-1)/(n+1)}$.
The two-time bound \eqref{eq:quadratic-determinant} controls the remaining
$n-k$ directions through conjugate points. Summation over the time bins
and $TT^*$ then give the gain $T^{-\beta_*}$.
Without conjugate points, \eqref{eq:jacobi-fractional} controls the Jacobi
determinant by fractional integration in time. This gives $T^{-1/q_c}$
without a pointwise linear Jacobi growth assumption.
For Anosov flows, exponential Jacobi growth in
\eqref{eq:anosov-jacobi-growth} makes the time sum
\eqref{eq:anosov-time-sum} convergent and gives $T^{-1/2}$ for
each $2<q\le q_c$. None of these geometric estimates requires a curvature sign.

Section~\ref{sec:main-proofs} states three propositions and deduces
the upper bounds. Section~\ref{sec:preliminaries} constructs the cutoffs.
Section~\ref{sec:geometric-inputs} proves the geometric estimates for
products, manifolds without conjugate points and manifolds with Anosov geodesic flow. Sections~\ref{sec:classical-preliminaries}--\ref{sec:fine-stability}
prove the three propositions. Section~\ref{sec:sharp-example} gives the
matching lower bounds and determines the endpoint behavior of the best constants.
\subsection*{Acknowledgments}
The author is partially supported by National Key R\&D Program of China
2024YFA1015300 and NSFC Grant 12371097.
\section{Proofs of the upper bounds}\label{sec:main-proofs}
We first pass to a smooth spectral multiplier. Three propositions then
give the upper bounds in Theorems~\ref{thm:product}--\ref{thm:anosov}.

For $1<q<\infty$, let $q'=q/(q-1)$, and let $1'=\infty$, $\infty'=1$.
Sequence spaces below use counting measure. For $1\le q,s\le\infty$ write
\begin{equation}\label{eq:sequence-space}
 \|(f_\nu)\|_{\ell^qL^s}=\big\|(\|f_\nu\|_s)_\nu\big\|_{\ell^q},
 \qquad \|(a_\nu)\|_{\ell^\infty}=\sup_\nu|a_\nu|.
\end{equation}
Constants in the estimates may depend on $M$ and finitely many fixed
cutoffs and are uniform in $\lambda$ and the number of localization terms.

\subsection{Spectral multipliers and the sharp window}
Let $\mathcal S$ denote the Schwartz space. For $f\in\mathcal S(\R^m)$ use
\begin{equation}\label{eq:fourier-convention}
 \widehat f(\xi)=\int e^{-\iu x\cdot\xi}f(x)\,dx,\qquad
 \check f(x)=(2\pi)^{-m}\int e^{\iu x\cdot\xi}f(\xi)\,d\xi .
\end{equation}
Sogge's unit-band estimate \cite[Theorems~2.1--2.2, p.~127]{Sog88} gives,
uniformly for $2\le q\le\infty$ and $\mu\ge0$,
\begin{equation}\label{eq:unit-spectral-cluster}
 \|\mathbf1_{[\mu,\mu+1]}(P)\|_{2\to q}\lesssim (1+\mu)^{\sigma(q)}.
\end{equation}
An arbitrary unit interval is contained in two integer bands. For $0\le\mu\le1$
use the finite-rank projection $\mathbf1_{[0,2]}(P)$.
For bounded Borel $F$ on $[0,\infty)$, let $\mathcal P_j=\mathbf1_{[j,j+1)}(P)$.
The spectral theorem and duality give
\[
 F(P)=\sum_{j\ge0}\mathcal P_j F(P)\mathcal P_j,\qquad
 \|\mathcal P_j F(P)\mathcal P_j\|_{q'\to q}\le\|\mathcal P_j\|_{2\to q}^2\sup_{j\le u<j+1}|F(u)|.
\]
Summing and using \eqref{eq:unit-spectral-cluster}, we obtain
\begin{equation}\label{eq:spectral-kernel-sum}
 \|F(P)\|_{q'\to q}\lesssim\sum_{j\ge0}(1+j)^{2\sigma(q)}
 \sup_{j\le u<j+1}|F(u)|.
\end{equation}

For small $\varepsilon_0,\delta_0>0$, choose $\rho,\varrho\in\mathcal S(\R)$ with
\begin{equation}\label{eq:smoothing-cutoffs}
 \rho(0)=\varrho(0)=1,\quad \supp\widehat\rho\subset(-1/2,1/2),\quad
 \supp\widehat\varrho\subset[(1-\delta_0)\varepsilon_0,(1+\delta_0)\varepsilon_0].
\end{equation}
Choose $c_1>0$ so that both have modulus at least $1/2$ on $[-c_1,c_1]$, and let
\begin{equation}\label{eq:smoothing-operators}
 T=c\log\lambda,\qquad 0<c<c_1,\qquad
 R_{\lambda,T}=\varrho(\lambda-P)\rho(T(\lambda-P)).
\end{equation}
Take $c$ sufficiently small depending only on $M$ and the fixed cutoffs,
independently of $q$. By \eqref{eq:unit-spectral-cluster}, it suffices to consider
large $\lambda$, so we assume $T\ge1$.
For $\mu=\lambda+d$ in the spectral window,
$0\le d\le Td\le c$ by \eqref{eq:smoothing-operators}, hence
$|\varrho(-d)\rho(-Td)|\ge1/4$.
Dividing by this multiplier on the window gives, for $2\le q\le\infty$,
\begin{equation}\label{eq:window-inversion}
 \|\Pi_\lambda\|_{2\to q}\le4\|R_{\lambda,T}\|_{2\to q}.
\end{equation}

Fix $\chi\in C_c^\infty(\R)$ equal to one on $[-3,3]$, and let
\[
 W_T(t)=\frac{1}{2\pi}\int\widehat{|\varrho|^2}(t-s)\widehat{|\rho|^2}(s/T)\,ds .
\]
Define
\begin{equation}\label{eq:operator-splitting}
 K_0=\frac1{2\pi T}\int\chi(t)W_T(t)e^{\iu t(\lambda-P)}\,dt,\qquad
 K_1=R_{\lambda,T}R_{\lambda,T}^*-K_0 .
\end{equation}
The Fourier transform of $s\mapsto|\varrho(s)|^2|\rho(Ts)|^2$ is $T^{-1}W_T$,
so Fourier inversion in \eqref{eq:fourier-convention} gives
\begin{equation}\label{eq:filter-weight}
 R_{\lambda,T}R_{\lambda,T}^*=\frac1{2\pi T}\int W_T(t)e^{\iu t(\lambda-P)}\,dt .
\end{equation}
Young's inequality, with $j$ derivatives on $s\mapsto\widehat{|\rho|^2}(s/T)$, gives
\[
 \|W_T^{(j)}\|_\infty\le(2\pi)^{-1}T^{-j}\|\widehat{|\varrho|^2}\|_1
 \|(\widehat{|\rho|^2})^{(j)}\|_\infty.
\]
Together with the Fourier supports in \eqref{eq:smoothing-cutoffs}, this yields
\begin{equation}\label{eq:filter-weight-bounds}
 \supp W_T\subset[-T-2\varepsilon_0\delta_0,T+2\varepsilon_0\delta_0],\qquad
 \|W_T^{(j)}\|_\infty\lesssim_j T^{-j}\quad(j\ge0).
\end{equation}
Integration by parts in \eqref{eq:operator-splitting}, using
\eqref{eq:filter-weight-bounds}, gives for every integer $L\ge0$
\begin{equation}\label{eq:short-multiplier-decay}
 \left|\frac1{2\pi T}\int\chi(t)W_T(t)e^{\iu t(\lambda-\mu)}\,dt\right|
 \lesssim_L T^{-1}(1+|\lambda-\mu|)^{-L}.
\end{equation}
For $2\le q\le\infty$, apply \eqref{eq:spectral-kernel-sum} and
\eqref{eq:short-multiplier-decay} with $L>n$. Since $2\sigma(q)\le n-1$,
\begin{equation}\label{eq:all-short}
 \|K_0\|_{q'\to q}
 \lesssim_L T^{-1}(1+\lambda)^{2\sigma(q)}
 \sum_{j\ge0}(1+|j-\lambda|)^{n-1-L}
 \lesssim T^{-1}\lambda^{2\sigma(q)}.
\end{equation}

\subsection{Three propositions}
Throughout this subsection assume that $M$ is a product as in
Theorem~\ref{thm:product} or has no conjugate points.
By \eqref{eq:geometric-implications} this includes manifolds with Anosov geodesic flow.
Let

\begin{equation}\label{eq:geometric-propagator}
 I_T=[-T/2,T/2],\qquad S_t=e^{\iu t(\lambda-P)}\varrho(\lambda-P),
 \qquad \theta=\lambda^{-3/8}.
\end{equation}
For the finite family of cutoffs $Q_{\alpha,\nu}^{\theta}$
defined in \eqref{eq:cutoff-family}, write

\begin{equation}\label{eq:vector-cutoff-notation}
 \mathsf Q_\theta f=(Q_{\alpha,\nu}^\theta f)_{\alpha,\nu}.
\end{equation}
\begin{proposition}[Long-time kernel bound]\label{prop:large-values-all}
The long-time part of \eqref{eq:operator-splitting} satisfies
\begin{equation}\label{eq:long-kernel-sup}
 \|K_1\|_{1\to\infty}\lesssim T^{-1}\lambda^{n-5/4}.
\end{equation}
\end{proposition}
\begin{proposition}[Recombination]\label{prop:global-recombination}
At $q_c$,
\begin{equation}\label{eq:recombination-statement}
 \|R_{\lambda,T}f\|_{q_c}\lesssim
 \|\mathsf Q_\theta R_{\lambda,T}f\|_{\ell^{q_c}L^{q_c}}
 +\lambda^{1/q_c}T^{-1/2}\|f\|_2 .
\end{equation}
For $2<q\le q_0=2(n+2)/n$, with a constant independent of $q$,
\begin{equation}\label{eq:anosov-refinement}
 \|R_{\lambda,T}f\|_q
 \lesssim_M\|\mathsf Q_\theta R_{\lambda,T}f\|_{\ell^qL^q}
       +\lambda^{\sigma(q)-(q-2)/(32q)}\|f\|_2 .
\end{equation}
\end{proposition}

\begin{proposition}[Fine-scale estimates]\label{prop:sharp-fine-vector}
\textup{(i)} On a product of $k$ factors as in Theorem~\ref{thm:product},
\begin{equation}\label{eq:fine-vector-statement}
 \|\mathsf Q_\theta R_{\lambda,T}\|_{2\to\ell^{q_c}L^{q_c}}
 \lesssim_M\lambda^{1/q_c}T^{-\beta_*}.
\end{equation}
\textup{(ii)} If $M$ has no conjugate points, then
\begin{equation}\label{eq:critical-vector-time}
 \|\mathsf Q_\theta S_t f\|_{L^{q_c}(I_T;\ell^{q_c}L^{q_c})}
 \lesssim_M\lambda^{1/q_c}\|f\|_2 .
\end{equation}
\textup{(iii)} If the geodesic flow is Anosov, then for $2<q\le q_c$,
\begin{equation}\label{eq:anosov-fine-vector}
 \|\mathsf Q_\theta R_{\lambda,T}\|_{2\to\ell^qL^q}
 \lesssim_M(q-2)^{-1/2}\lambda^{\sigma(q)}T^{-1/2}.
\end{equation}
\end{proposition}

\subsection{Interpolation and the three upper bounds}
We use the same interpolation at $q_c$ in the three proofs. Suppose
\begin{equation}\label{eq:common-critical-bound}
 \|R_{\lambda,T}\|_{2\to q_c}\lesssim_M\lambda^{1/q_c}T^{-b},
 \qquad 0\le b\le1/2 .
\end{equation}
Since $\|R_{\lambda,T}\|_{2\to2}\lesssim1$ by \eqref{eq:smoothing-operators},
interpolation gives
\begin{equation}\label{eq:common-subcritical-bound}
 \|R_{\lambda,T}\|_{2\to q}\lesssim_M\lambda^{\sigma(q)}T^{-sb},
 \qquad s=(n+1)(1/2-1/q),\quad 2\le q\le q_c ,
\end{equation}
where $s/q_c=\sigma(q)$ by \eqref{eq:all-exponents}.
For $q>q_c$, \eqref{eq:operator-splitting}, \eqref{eq:all-short} and
\eqref{eq:common-critical-bound} give
$\|K_1\|_{q_c'\to q_c}\lesssim_M\lambda^{2/q_c}T^{-2b}$.
Interpolate this with \eqref{eq:long-kernel-sup} and add $K_0$ using
\eqref{eq:all-short}. Since $a=q_c/q$ satisfies the equality
$2\sigma(q)=2a/q_c+(1-a)(n-1)$,
\begin{equation}\label{eq:all-uniform-super}
 T\lambda^{-2\sigma(q)}\|R_{\lambda,T}\|_{2\to q}^2
 \lesssim_M 1+T^{(1-2b)a}\lambda^{-(1-a)/4}
 \lesssim_M (1-a)^{2b-1}.
\end{equation}
The last step uses $T=c\log\lambda\ge1$ and
$\sup_{x>0}x^{1-2b}e^{-x/4}<\infty$ with $x=(1-a)\log\lambda$.

\begin{proof}[Upper bound in Theorem~\ref{thm:product}]
Equations \eqref{eq:recombination-statement} and \eqref{eq:fine-vector-statement}
give \eqref{eq:common-critical-bound} with $b=\beta_*$, since
$\beta_*<1/2$. For $q\le q_c$, $s\beta_*=\beta_k(q)$ by
\eqref{eq:product-exponents}. Equations \eqref{eq:common-subcritical-bound},
\eqref{eq:all-uniform-super} and \eqref{eq:window-inversion} give
\eqref{eq:all-upper}.
\end{proof}

\begin{proof}[Upper bound in Theorem~\ref{thm:no-conjugate}]
Fourier inversion in \eqref{eq:smoothing-cutoffs}--\eqref{eq:smoothing-operators}
and \eqref{eq:geometric-propagator} gives

\begin{equation}\label{eq:critical-time-average}
 R_{\lambda,T}f=\frac1{2\pi T}\int_{I_T}\widehat\rho(t/T)S_t f\,dt .
\end{equation}
H\"older's inequality in \eqref{eq:critical-time-average} and
\eqref{eq:critical-vector-time} give

\begin{equation}\label{eq:geometric-fine-endpoint}
 \|\mathsf Q_\theta R_{\lambda,T}f\|_{\ell^{q_c}L^{q_c}}
 \lesssim T^{-1/q_c}
 \|\mathsf Q_\theta S_t f\|_{L^{q_c}(I_T;\ell^{q_c}L^{q_c})}
 \lesssim (\lambda/T)^{1/q_c}\|f\|_2 .
\end{equation}
Inserting \eqref{eq:geometric-fine-endpoint} in \eqref{eq:recombination-statement}
gives \eqref{eq:common-critical-bound} with $b=1/q_c$. Equations
\eqref{eq:common-subcritical-bound}, \eqref{eq:all-uniform-super} and
\eqref{eq:window-inversion} now give \eqref{eq:geometric-low}.
\end{proof}

\begin{proof}[Upper bound in Theorem~\ref{thm:anosov}]
At $q_c$ combine \eqref{eq:recombination-statement} with
\eqref{eq:anosov-fine-vector}. For $2<q\le q_0$, combine
\eqref{eq:anosov-refinement} with \eqref{eq:anosov-fine-vector} and use
$\lambda^{-(q-2)/(32q)}\lesssim_q T^{-1/2}$.
Since $\sigma(q)$ is affine in $1/q$ on $[q_0,q_c]$, interpolation gives
\[
 \|R_{\lambda,T}\|_{2\to q}\lesssim_{M,q}
 \lambda^{\sigma(q)}T^{-1/2}\qquad(2<q\le q_c).
\]
Apply \eqref{eq:window-inversion}. For $q>q_c$, use
\eqref{eq:geometric-implications} and Theorem~\ref{thm:no-conjugate}.
\end{proof}

\section{Preliminaries}\label{sec:preliminaries}
We construct cutoffs along the geodesic flow and record the short-time kernel
formulas and bilinear estimate used below.
For long-time errors, first fix the finitely many required powers in
$O(\lambda^{-L})$ and the corresponding expansion and derivative orders.
Fix the mesh constant before choosing $c$ in $T=c\log\lambda$.
Take $c$ small enough that $e^{C(1+2T)}\lesssim\lambda^{1/32}$ for each
of the finitely many exponents $C$ needed at these orders.

\subsection{Geodesic flow and microlocal cutoffs}
Use column gradients, the operator norm for matrices, and the conventions
\[
 \partial_x f=(\partial_{x^i}f)_i,\qquad
 D_xF=(\partial_{x^j}F_i)_{ij},\qquad f_{xy}=D_y(\partial_x f).
\]
Here $df$ is the total differential, and $D^j$ denotes partial derivatives
of total order $j$ in the indicated variables.
In a chart with $dV_g=J_g(x)\,dx$,
the unitary map $f\mapsto J_g^{1/2}f$ from $L^2(dV_g)$ to $L^2(dx)$
represents an operator $A$ by
\begin{equation}\label{eq:coordinate-density-conjugation}
 J_g^{1/2}AJ_g^{-1/2}.
\end{equation}
All local kernels below use Lebesgue measure. This multiplication gives
equivalent $L^q$ norms on compact supports. For $m\ge1$ use
\begin{equation}\label{eq:gauss-quantization}
 \operatorname{Op}_\lambda(a)f(x)=
 \Big(\frac{\lambda}{2\pi}\Big)^m
 \iint e^{\iu\lambda(x-y)\cdot\eta}a(x,\eta)f(y)\,dy\,d\eta .
\end{equation}
Thus $\lambda\eta$ is the unscaled covector. Let
\[
 p(x,\xi)=|\xi|_g=(\xi\cdot(g(x)^{-1}\xi))^{1/2},\qquad S^*M=\{p(x,\xi)=1\},
\]
Here $p$ is the covector norm, $S^*M$ is the unit cosphere bundle,
and $g(x)$ is the metric matrix. Under $\widetilde x=\kappa(x)$,
the same covector has the two coordinate expressions
\[
 \xi^Tdx=\widetilde\xi^Td\widetilde x.
\]
Thus
\begin{equation}\label{eq:covector-coordinate-change}
 \widetilde\xi=D\kappa(x)^{-T}\xi,\qquad
 |\det D_\xi\widetilde\xi|=|\det D\kappa(x)|^{-1},\qquad
 \left|\det\frac{D(\widetilde x,\widetilde\xi)}{D(x,\xi)}\right|=1 .
\end{equation}
For initial data $(x_0,\xi_0)$ with $\xi_0\ne0$, let the trajectory
$(x(t),\xi(t))$ solve
\begin{equation}\label{eq:hamilton-coordinate-equations}
 \begin{gathered}
 \dot x(t)=\partial_\xi p(x(t),\xi(t)),\qquad
 \dot\xi(t)=-\partial_xp(x(t),\xi(t)),\\
 (x(0),\xi(0))=(x_0,\xi_0).
 \end{gathered}
\end{equation}
The Hamilton flow is
\[
 \Phi_t(x_0,\xi_0)=(x(t),\xi(t)).
\]
It satisfies
\begin{equation}\label{eq:flow-law}
 \Phi_{t+h}=\Phi_t\circ\Phi_h,\qquad
 \Phi_t^{-1}=\Phi_{-t}.
\end{equation}

\begin{figure}[htbp]
\centering
\begin{tikzpicture}[
  x=1cm,y=1cm,
  >=Latex,
  every node/.style={font=\small},
  orbit/.style={draw=black!40,line width=.55pt,->},
  selected/.style={draw=blue!55!black,line width=.95pt},
  return/.style={draw=blue!55!black,line width=.75pt,dashed,->}
]
  \fill[black!2] (0,0) rectangle (12.4,4.20);
  \draw[black!45,line width=.55pt,rounded corners=2pt]
    (0,0) rectangle (12.4,4.20);
  \node[anchor=north west] at (.16,4.13) {$\mathcal U_\alpha$};
  \node[anchor=north east,text=black!65] at (12.23,4.13)
    {$p(x,\xi)=r$};

  \foreach \y in {.55,3.55}
    \draw[orbit] (.32,\y) -- (12.06,\y);
  \draw[black!60,densely dashed,line width=.65pt]
    (3.0,.10) -- (3.0,4.07);
  \node[anchor=south] at (3.0,4.32)
    {$\Sigma_\alpha=\{s=0\}$};

  \draw[selected,->] (.32,2.05) -- (12.06,2.05);
  \draw[selected,->] (5.4,2.05) -- (6.8,2.05);
  \fill[blue!55!black] (3.0,2.05) circle (1.65pt);
  \fill[blue!55!black] (9.15,2.05) circle (1.65pt);
  \node[anchor=south east,inner sep=3pt] at (2.91,2.13)
    {$(x_0,\xi_0)$};
  \node[anchor=south west,inner sep=3pt] at (9.22,2.13)
    {$(x,\xi)$};
  \node[anchor=south,inner sep=3pt,text=blue!55!black]
    at (6.075,2.13) {$\Phi_t$};
  \node[anchor=north,inner sep=4pt,text=blue!55!black]
    at (6.075,2.05) {$\pi_\alpha(x,\xi)=(z,\eta_z)$};

  \draw[return] (9.15,1.82)
    .. controls (8.3,1.00) and (3.85,1.00) .. (3.0,1.82);
  \node[anchor=north,inner sep=1pt,text=blue!55!black]
    at (6.075,1.12) {$t_\alpha(x,\xi)=-t$};
\end{tikzpicture}

\caption{Flow coordinates at $p(x,\xi)=r$.
The dashed line lies over $\Sigma_\alpha$.
Here $(x,\xi)=\Phi_t(x_0,\xi_0)$, with
$(x_0,\xi_0)=((0,z),r(\eta_s,\eta_z))$.}
\label{fig:flow-box}
\end{figure}
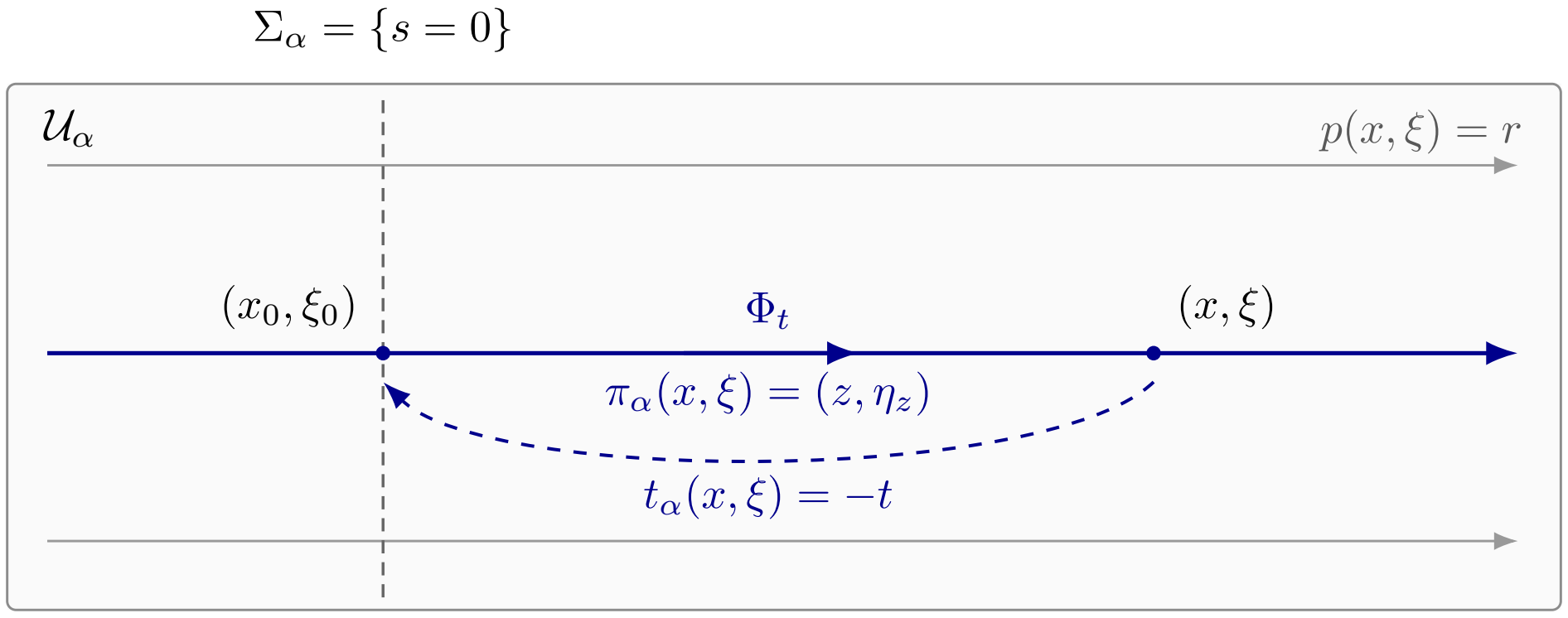

Choose a finite cover by coordinate charts $U_l$ and a partition of unity
$0\le\omega_l\in C_c^\infty(U_l)$,
$\sum_l\omega_l=1$. For each $l$, cover $S^*M$ over $\supp\omega_l$ by
finitely many flow boxes $\mathcal U_\alpha\subset T^*U_l$,
$\alpha\in\mathcal A_l$, and let $\mathcal A=\bigsqcup_l\mathcal A_l$.
Use base coordinates $(s,z)$, with $s$ longitudinal and $z$ transverse.
Let $\Sigma_\alpha=\{s=0\}$ be the section.
Each flow box $\mathcal U_\alpha$ is the image of
\begin{equation}\label{eq:flow-box-cover}
 (t,r,z,\eta_z)\longmapsto\Phi_t\big((0,z),r(\eta_s,\eta_z)\big),
 \qquad p\big((0,z),(\eta_s,\eta_z)\big)=1,
\end{equation}
restricted to a short interval about $t=0$, a small ball in $(z,\eta_z)$
and $\tfrac12<r<2$, on which the map is a diffeomorphism.
Choose the $s$-axis so that $\dot s\ge c_0>0$ on the box.
At the section, $\dot s=\partial_{\eta_s}p$. Thus the normalization in \eqref{eq:flow-box-cover} determines the
longitudinal covector component $\eta_s$ smoothly from $(z,\eta_z)$,
and each local flow segment crosses
$\Sigma_\alpha$ once.
Every $(x,\xi)\in\mathcal U_\alpha$ has a unique representation
in \eqref{eq:flow-box-cover}, where $t$ is the parameter of $\Phi_t$ and $r=p(x,\xi)$
is the covector length. Define the crossing time and the transverse coordinates by
\begin{equation}\label{eq:section-label-definition}
 t_\alpha(x,\xi)=-t,\qquad
 \pi_\alpha(x,\xi)=(z,\eta_z)\in\R^{2n-2}.
\end{equation}
The crossing time $t_\alpha(x,\xi)$ satisfies
\[
 \Phi_{t_\alpha(x,\xi)}(x,\xi)
 =\big((0,z),r(\eta_s,\eta_z)\big).
\]
Here $z$ is the transverse position and $\eta_z$ consists of the transverse
components of the unit covector at the crossing with $\Sigma_\alpha$.
The flow translates $t$ and leaves $(r,z,\eta_z)$ fixed. In particular,
\begin{equation}\label{eq:section-flow-invariance}
 \pi_\alpha\bigl(\Phi_t(x,\xi)\bigr)=\pi_\alpha(x,\xi)
\end{equation}
for flow segments contained in $\mathcal U_\alpha$.
Both $t_\alpha(x,\xi)$ and $\pi_\alpha(x,\xi)$ are independent of $r$
by homogeneity of $p$.
See Figure~\ref{fig:flow-box}.

Choose smooth cutoffs $\chi_\alpha,\widetilde\chi_\alpha\in C_c^\infty(\mathcal U_\alpha)$
with $0\le\chi_\alpha,\widetilde\chi_\alpha\le1$ and
\begin{equation}\label{eq:box-partition}
 \sum_{\alpha\in\mathcal A_l}\chi_\alpha=\omega_l\quad\text{near }S^*M,
 \qquad \widetilde\chi_\alpha=1\quad\text{near }\supp\chi_\alpha .
\end{equation}
Take $\varepsilon_0$ in \eqref{eq:smoothing-cutoffs} small enough that
\[
 \Phi_t(\supp\widetilde\chi_\alpha)\subset\mathcal U_\alpha
 \qquad (|t|\le2\varepsilon_0).
\]
Choose $0\le a\in C_c^\infty(\R^{2n-2})$ whose integer translates sum to one.
Fix $r_a$ so that $a$ and its fixed enlarged cutoffs are supported in $B(0,r_a)$.
Choose $0<\theta_{\max}<1$ and a compact set $K_\alpha\subset\R^{2n-2}$ with
\[
 \pi_\alpha(\supp\widetilde\chi_\alpha)\subset K_\alpha,\qquad
 K_\alpha+\overline B(0,r_a\theta_{\max})
 \subset\pi_\alpha(\mathcal U_\alpha).
\]
For $b\in C_c^\infty(\mathcal U_\alpha)$ with $\pi_\alpha(\supp b)\subset K_\alpha$,
$0<\theta\le\theta_{\max}$ and $\nu\in\theta\Z^{2n-2}$, let
\begin{equation}\label{eq:classical-phase-cutoff}
 q_{\alpha,\nu}^\theta[b]=b\,a\big((\pi_\alpha-\nu)/\theta\big),
 \qquad Q_{\alpha,\nu}^\theta[b]=\operatorname{Op}_\lambda(q_{\alpha,\nu}^\theta[b]).
\end{equation}
Use \eqref{eq:gauss-quantization} on $U_l$ with a fixed input cutoff
equal to one near $\supp\omega_l$ and the spatial symbol supports.
The family $\mathsf Q_\theta$ in
\eqref{eq:vector-cutoff-notation} consists of
\begin{equation}\label{eq:cutoff-family}
 \begin{gathered}
 \Lambda_\alpha(\theta)=
 \{\nu\in\theta\Z^{2n-2}:\operatorname{dist}(\nu,K_\alpha)\le r_a\theta\},\\
 Q_{\alpha,\nu}^\theta=Q_{\alpha,\nu}^\theta[\widetilde\chi_\alpha],
 \qquad \alpha\in\mathcal A,\quad \nu\in\Lambda_\alpha(\theta).
 \end{gathered}
\end{equation}
For fixed $\alpha,b$, write
\begin{equation}\label{eq:fixed-box-notation}
 q_\nu^\theta=q_{\alpha,\nu}^\theta[b],\qquad
 Q_\nu^\theta=Q_{\alpha,\nu}^\theta[b].
\end{equation}
Only centers within $r_a\theta$ of $\pi_\alpha(x,\xi)$ contribute at $(x,\xi)$.
The partition by integer translates and lattice counting therefore give
\begin{equation}\label{eq:section-lattice-overlap}
 \begin{gathered}
 \sum_{\nu\in\Lambda_\alpha(\theta)}q_\nu^\theta=b,\qquad
 \#\Lambda_\alpha(\theta)\lesssim\theta^{-(2n-2)},\\
 \sup_{x,\xi}\#\{\nu:(x,\xi)\in\supp q_\nu^\theta\}\lesssim1 .
 \end{gathered}
\end{equation}

For an integer $m\ge0$, let $I_m$ denote the $m\times m$ identity matrix and define
\[
 \mathbb J_m=\begin{pmatrix}0&I_m\\-I_m&0\end{pmatrix},\qquad
 \Sp(2m,\R)=\{S\in\R^{2m\times2m}:S^T\mathbb J_mS=\mathbb J_m\}.
\]
Empty determinants equal one.

\begin{lemma}\label{lem:flow-crossing-derivatives}
Let $w=(x,\xi)$ satisfy $0<r_-\le p(x,\xi)\le r_+$.
Then $p(\Phi_t w)=p(x,\xi)$. If $p(x,\xi)=1$, then
\begin{equation}\label{eq:unit-geodesic-lift}
 \Phi_t w=(\gamma(t),g(\gamma(t))\dot\gamma(t)),
\end{equation}
where $\gamma$ is a unit-speed geodesic.
With derivatives in $w$ at fixed $t$, in local coordinates,
\begin{equation}\label{eq:flow-matrix-identity}
 (D\Phi_t)^T\mathbb J_nD\Phi_t=\mathbb J_n,
\end{equation}
and for $j\ge1$,
\begin{equation}\label{eq:return-flow-derivatives}
 \|D^j\Phi_t\|+\|D^j\Phi_t^{-1}\|\le C_j e^{C_j|t|}.
\end{equation}
For a fixed smooth real-valued $b$, let $F(t,w)=b(\Phi_t w)$.
If $F(t_0,w_0)=0$ and $|F_t(t_0,w_0)|\ge c_0>0$, then
$F(\tau(w),w)=0$ has a smooth local solution with $\tau(w_0)=t_0$ and
\begin{equation}\label{eq:wave-crossing-derivative}
 \partial_w\tau=-\frac{\partial_w F}{F_t}\bigg|_{t=\tau(w)},\qquad
 |D^j\tau(w)|\le C_j e^{C_j|\tau(w)|}\quad(j\ge1).
\end{equation}
\end{lemma}
\begin{proof}
Equation \eqref{eq:hamilton-coordinate-equations} gives
$\frac{d}{dt}p(\Phi_t w)=0$. For $p(x,\xi)=1$, $d(p^2/2)=dp$,
so the Hamilton equations agree with those for $p^2/2$.
Equations \eqref{eq:unit-geodesic-lift} and \eqref{eq:flow-matrix-identity} follow from
\cite[Chapter~1, Sections~11 and~14]{TaylorPDEI}.

Smooth dependence \cite[Section~2.4]{TeschlODE} and the chain rule on the
compact annulus give the first estimate below:
\begin{equation}\label{eq:flow-pullback-bound}
 \|f\circ\Phi_h\|_{C^j}\le C_j\|f\|_{C^j}\quad(|h|\le1),\qquad
 \|f\circ\Phi_t\|_{C^j}\le C_j^{1+|t|}\|f\|_{C^j}.
\end{equation}
Iterating the first estimate in \eqref{eq:flow-pullback-bound} using
\eqref{eq:flow-law} gives the second.
Apply \eqref{eq:flow-pullback-bound} to cutoff coordinate functions and use
\eqref{eq:flow-law} to obtain \eqref{eq:return-flow-derivatives}.

The implicit function theorem at $(0,\Phi_{t_0}w_0)$ gives $\sigma$ with
\[
 b(\Phi_{\sigma(v)}v)=0,\qquad
 \sigma(\Phi_{t_0}w_0)=0,\qquad
 |D^j\sigma(\Phi_{t_0}w_0)|\le C_j.
\]
The derivative bound uses compactness and $|F_t(t_0,w_0)|\ge c_0$.
By \eqref{eq:flow-law},
\[
 \tau(w)=t_0+\sigma(\Phi_{t_0}w).
\]
The chain rule and \eqref{eq:return-flow-derivatives} give the bound in
\eqref{eq:wave-crossing-derivative}. Differentiating $F(\tau(w),w)=0$
gives its first identity.
\end{proof}

\begin{lemma}\label{lem:symplectic-minor}
Let $m\ge1$ and let $B,D$ be the upper and lower blocks of the last $m$
columns of $S\in\Sp(2m,\R)$. With subscripts denoting rows,
\begin{equation}\label{eq:symplectic-minor}
 \max_{I\sqcup J=\{1,\ldots,m\}}
 \left|\det\binom{B_I}{D_J}\right|\ge 2^{-m}\|S^{-1}\|^{-m}.
\end{equation}
\end{lemma}
\begin{proof}
Symplecticity gives $B^TD=D^TB$. Applying $S$ to $\binom0v$ gives
$B^TB+D^TD\ge\|S^{-1}\|^{-2}I_m$. Thus
\[
 \|S^{-1}\|^{-m}\le\det(B^TB+D^TD)^{1/2}
 =|\det(B+\iu D)|
 \le\sum_{I\sqcup J}\left|\det\binom{B_I}{D_J}\right|.
\]
The last inequality is the row expansion, with $2^m$ terms.
\end{proof}

Write $d_g$ for the Riemannian distance on each component.
Use Fermi coordinates $(u,z)$ along a short unit-speed geodesic $\gamma$
in dimension $m$ \cite[pp.~740--741]{ManasseMisner1963}. Along its axis,
\begin{equation}\label{eq:ray-chart}
 \gamma(u)=(u,0),\qquad g(u,0)=I_m,\qquad Dg(u,0)=0.
\end{equation}
By compactness, the coordinate changes to and from a fixed atlas have bounded
$C^j$ norms on sufficiently short segments, for each $j$.
Take $\varepsilon_0$ smaller than a fixed fraction of the injectivity radius.

\begin{lemma}\label{lem:short-distance-label}
Suppose the unit lift of the Fermi segment lies in a fixed compact subset
of $\mathcal U_\alpha$, with transverse coordinates $\nu_0$.
For bounded $X,Y\in\R^{n-1}$, let
\[
 x=(u,\theta X),\qquad y=(s,\theta Y),\qquad
 u-s\approx\varepsilon_0>0,\qquad 0<\theta\le\theta_{\max}.
\]
For $\theta_{\max}$ sufficiently small and every $j\ge0$,
\begin{equation}\label{eq:short-scaled-label}
 \begin{gathered}
 w:=\pi_\alpha(x,\partial_xd_g(x,y))
   =\pi_\alpha(y,-\partial_yd_g(x,y)),\\
 \|d_g(x,y)-(u-s)\|_{C^j}\lesssim_j\theta^2,\qquad
 \|w-\nu_0\|_{C^j}\lesssim_j\theta .
 \end{gathered}
\end{equation}
The norms are in $(u,X,s,Y)$.
\end{lemma}
\begin{proof}
Let $c:[0,\ell]\to M$ be the unit-speed minimizing geodesic from $y$ to $x$,
where $\ell=d_g(x,y)$. The first variation formula gives
\[
 \partial_xd_g(x,y)=g(x)\dot c(\ell),\qquad
 -\partial_yd_g(x,y)=g(y)\dot c(0).
\]
Equation \eqref{eq:unit-geodesic-lift} gives
\[
 \Phi_\ell\bigl(y,-\partial_yd_g(x,y)\bigr)
 =\bigl(x,\partial_xd_g(x,y)\bigr).
\]
For small $\theta_{\max}$, the compact-containment hypothesis and smooth
dependence keep this flow segment in $\mathcal U_\alpha$.
Equation \eqref{eq:section-flow-invariance} gives the first identity in
\eqref{eq:short-scaled-label}. By \eqref{eq:ray-chart},
\[
 \begin{gathered}
 \ell\big|_{\theta=0}=u-s,\qquad w\big|_{\theta=0}=\nu_0,\\
 \partial_\theta\ell\big|_{\theta=0}
 =(1,0)^T(0,X)-(1,0)^T(0,Y)=0.
 \end{gathered}
\]
Smoothness and Taylor's formula in $\theta$, with values in
$C^j(u,X,s,Y)$, give the remaining bounds in \eqref{eq:short-scaled-label}.
\end{proof}

\subsection{Wave kernels and oscillatory integrals}
Let $U(t)=e^{-\iu tP}$. Use \eqref{eq:coordinate-density-conjugation}
and the spatial cutoffs of the preceding subsection.

\begin{lemma}\label{lem:short-half-wave}
For sufficiently small $h>0$ there is a smooth real phase $\phi$,
homogeneous of degree one in $\eta\ne0$, such that for $|t|\le3h$,
\begin{equation}\label{eq:wave-short-eikonal}
 \phi_t=-p(x,\partial_x\phi),\qquad \phi(0,x,\eta)=x\cdot\eta,\qquad
 \phi_{x\eta}=I+O(h).
\end{equation}
For $F\in C_c^\infty((0,\infty))$, $|t|\le h$ and $\lambda\ge1$,
\begin{equation}\label{eq:wave-short-mixed}
 [U(t)F(P/\lambda)](x,z)
 =(\lambda/2\pi)^n\int e^{\iu\lambda(\phi(t,x,\eta)-z\cdot\eta)}
 b_\lambda(t,x,\eta)\,d\eta+O_{C^j(t,x,z)}(\lambda^{-N})
\end{equation}
for all integers $j,N\ge0$. The amplitudes $b_\lambda$ and $b_0$ are
supported in a fixed annulus $c_F\le|\eta|\le C_F$, with $c_F>0$, and
\begin{equation}\label{eq:short-principal-amplitude}
 \|b_\lambda-b_0\|_{C^j(t,x,\eta)}\lesssim_{j,F}\lambda^{-1},
 \qquad b_0\text{ independent of }\lambda .
\end{equation}
\end{lemma}
\begin{proof}
Use the local half-wave parametrix \cite[Theorem~4.1.2 and its proof]{SogFIO}
with the multiplier $F(P/\lambda)$ \cite[Section~4.3]{SogFIO}.
Rescaling the covector by $\lambda$ gives \eqref{eq:wave-short-mixed},
with $b_0$ the leading amplitude.
Differentiating the initial condition in \eqref{eq:wave-short-eikonal}
gives $\phi_{x\eta}(0)=I$ and hence $\phi_{x\eta}=I+O(h)$ for small $h$.
\end{proof}

\begin{lemma}\label{lem:short-distance-kernel}
For $\lambda\ge1$ and $j,N\ge0$,
\begin{equation}\label{eq:commutator-distance-kernel}
 \begin{gathered}
 \relax[\varrho(\lambda-P)](x,y)=
 \lambda^{(n-1)/2}e^{\iu\lambda d_g(x,y)}a_\lambda(x,y)+O_N(\lambda^{-N}),\\
 \supp a_\lambda\subset
 \{(x,y):|d_g(x,y)-\varepsilon_0|\le2\delta_0\varepsilon_0\},
 \qquad \|a_\lambda\|_{C^j}\le C_j .
 \end{gathered}
\end{equation}
\end{lemma}
\begin{proof}
In the Fourier inversion formula for $\varrho(\lambda-P)$ the critical time
is $t=d_g(x,y)$. Stationary phase gives \eqref{eq:commutator-distance-kernel}
\cite[Lemma~5.1.3 and its proof]{SogFIO}. Outside the displayed support,
\eqref{eq:smoothing-cutoffs} gives a nonstationary integral
\cite[(A.50)]{HS}.
\end{proof}

\begin{lemma}\label{lem:lee-bilinear}
Fix longitudinal coordinates $r_1,r_2$ in a short Fermi chart. For $\theta>0$, let
\begin{equation}\label{eq:bilinear-exponent}
 q_0=\frac{2(n+2)}n,\qquad
 \phi_i(s,X,Y)=d_g\big((s,\theta X),(r_i,\theta Y)\big).
\end{equation}
Fix $R,c_*>0$ and sufficiently small $\varepsilon_0>0$. Take boxes
$B_1,B_2\subset\{|Y|\le R\}$ with $\operatorname{dist}(B_1,B_2)\ge c_*$.
Let
\[
 D=\{(s,X):|X|\le R,\quad
        \max_i|s-r_i-\varepsilon_0|\le4\delta_0\varepsilon_0\}.
\]
For sufficiently small $\delta_0,\theta>0$, $\lambda\theta^2\ge1$,
and $\varepsilon>0$,
\begin{equation}\label{eq:lee-input}
 \Big\|\prod_{i=1}^2\int_{B_i}e^{\iu\lambda\phi_i(s,X,Y)}f_i(Y)\,dY
 \Big\|_{L^{q_0/2}(D)}
 \lesssim_\varepsilon (\lambda\theta^2)^{-2n/q_0+\varepsilon}\prod_{i=1}^2\|f_i\|_{L^2(B_i)} .
\end{equation}
\end{lemma}
\begin{proof}
The factorization
\[
 e^{\iu\lambda\phi_i}
 =e^{\iu\lambda(s-r_i)}
  \exp\!\left(\iu(\lambda\theta^2)\frac{\phi_i-s+r_i}{\theta^2}\right)
\]
gives the rescaled phase of \cite[(A.53), (A.62)]{HS} at frequency
$\lambda\theta^2$. The first factor has modulus one and is independent of $Y$.
Insert smooth cutoffs equal to one on $B_i$ and supported in their
$c_*/4$-neighborhoods. On $D$, $|r_1-r_2|\le8\delta_0\varepsilon_0$,
so \cite[(A.64)]{HS} holds. The transversality check in
\cite[(A.82)--(A.88) and the paragraph after (A.88)]{HS} covers both
$r_1=r_2$ and $r_1\ne r_2$. Apply Lee's theorem \cite[Theorem~1.1]{Lee06}
at frequency $\lambda\theta^2$ for $n\ge3$, as in \cite[(A.65)]{HS}.
For $n=2$ the sum of the two rescaled phases has nonzero mixed determinant.
H\"ormander's $L^2$ theorem \cite[Theorem~1.1]{Hor73} applied to
$f_1\otimes f_2$ gives $(\lambda\theta^2)^{-1}$.
\end{proof}

\section{Geometric estimates}\label{sec:geometric-inputs}
This section provides the geometric estimates for the long-time kernel
bounds in Section~\ref{sec:classical-preliminaries} and the fine-scale
estimates in Section~\ref{sec:fine-stability}.

Fix $w\in S^*M$ and let $\gamma_w$ be its unit-speed geodesic as in
\eqref{eq:unit-geodesic-lift}. Use Fermi coordinates with parallel
orthonormal frames near $\gamma_w(0)$ and $\gamma_w(L)$, $L\in\R$.
Write
\begin{equation}\label{eq:product-endpoint-coordinates}
 Y=(s,x'),\qquad X=(t,x),\qquad x',x\in\R^{n-1},\qquad \tau_*=L+t-s .
\end{equation}
Write $\eta=(\eta_s,\eta')$ and $\xi=(\xi_t,\xi')$ for the initial and
final covector components.
Along the central geodesic, $(s,0)=\gamma_w(s)$ in the initial chart
and $(t,0)=\gamma_w(L+t)$ in the final chart.
Fix $Y=(s,0)$ and $t$. For $\eta'$ near zero, define $\tau(\eta')$ by
\begin{equation}\label{eq:product-endpoint-time}
 \Phi_{\tau(\eta')}\big((s,0),(\sqrt{1-|\eta'|^2},\eta')\big)
 =\big((t,x(\eta')),(\xi_t(\eta'),\xi'(\eta'))\big),
 \qquad \tau(0)=\tau_* .
\end{equation}
The longitudinal velocity is one along the central geodesic, so the
implicit function theorem applies. For $I\sqcup J=\{1,\ldots,n-1\}$ let
\begin{equation}\label{eq:product-endpoint-rows}
 B(t,s)=D_{\eta'}x(0),\qquad V=D_{\eta'}(x_I,\xi'_J)(0).
\end{equation}

\subsection{Product manifolds}\label{sec:product-structure}
In a product of $k$ factors, variation of the factor speeds gives $k-1$
explicit rows of \eqref{eq:product-endpoint-rows}. Let $m=n-k$.

The half-wave symbol is
\begin{equation}\label{eq:product-symbol}
 p(x,\eta)=\Big(\sum_{i=1}^k|\eta_i|_{g_i}^2\Big)^{1/2},
\end{equation}
where $\eta_i$ is the covector component in the $i$th factor.
Write $w=(x_0,\xi_0)$, so $p(x_0,\xi_0)=1$. Let $\xi_{0,i}$ be the
$i$th factor component of $\xi_0$ and let
\[
 a_i=|\xi_{0,i}|_{g_i},\qquad
 a=(a_1,\ldots,a_k)^T,\qquad |a|=1.
\]
For each $i$, let $\gamma_i$ be a unit-speed geodesic starting at the
$i$th component of $x_0$. Its initial covector is $\xi_{0,i}/a_i$ if
$a_i>0$, and any unit covector at that point if $a_i=0$. Use Fermi coordinates
\[
 (b_i,y_i)\in\R\times\R^{n_i-1},
\]
where $b_i$ is signed arclength along $\gamma_i$, with $b_i=0$ at the initial
point, and $y_i$ consists of its normal coordinates.
Continue the same parallel frames in successive short charts. Let
\[
 b=(b_1,\ldots,b_k)\in\R^k,\qquad
 y=(y_1,\ldots,y_k)\in\R^m.
\]
Choose an orthogonal matrix $O$ with first row $a^T$ and let
\[
 (r,z)=Ob\in\R\times\R^{k-1},\qquad r=a^Tb,\qquad x=(r,z,y).
\]
Here $r$ is the coordinate in the direction $a$, and $z$ gives coordinates
in $a^\perp$ in the $b$ variables. Thus $(z,y)$ comprises the transverse
position coordinates. Write $\eta=(\eta_r,\eta_z,\eta_y)$ for the
corresponding covector components. The charts and $O$ are fixed when the initial data vary.
Let
\[
 \widetilde\gamma(u)=((u,0,0),(1,0,0)).
\]

\begin{lemma}\label{lem:return-flat-field}
The Hamilton trajectory $\widetilde\gamma$ and its base geodesic $\gamma$ satisfy
\begin{equation}\label{eq:product-central-flow}
 \Phi_{u-v}(\widetilde\gamma(v))=\widetilde\gamma(u),\qquad
 \gamma(u)=\big(\gamma_i(a_i u)\big)_{i=1}^k .
\end{equation}
In the coordinate order $(r,\eta_r;z,\eta_z;y,\eta_y)$,
\begin{equation}\label{eq:return-flat-field}
 D\Phi_{u-v}(\widetilde\gamma(v))=I_2\oplus
 \begin{pmatrix}I_{k-1}&(u-v)I_{k-1}\\0&I_{k-1}\end{pmatrix}
 \oplus S(u,v),
\end{equation}
where
\begin{equation}\label{eq:product-normal-bound}
 S(u,v)\in\Sp(2m,\R),\qquad
 \|S(u,v)\|+\|S(u,v)^{-1}\|\lesssim e^{C|u-v|}.
\end{equation}
\end{lemma}
\begin{proof}
The product metric and the constant orthogonal change $(r,z)=Ob$ preserve
\eqref{eq:ray-chart}. Thus, on $y=0$, for $\eta\ne0$,
\begin{equation}\label{eq:product-axis-metric}
 \begin{gathered}
 g=I_n,\qquad Dg=0,\qquad
 p(x,\eta)=\sqrt{\eta^Tg(x)^{-1}\eta}=|\eta|,\\
 \partial_{x^j}p(x,\eta)
 =-\frac{\eta^Tg^{-1}(\partial_{x^j}g)g^{-1}\eta}{2p(x,\eta)}=0
 \qquad(1\le j\le n).
 \end{gathered}
\end{equation}
At $\widetilde\gamma(u)$,
\[
 \widetilde\gamma'(u)=((1,0,0),(0,0,0))
 =(\partial_\eta p,-\partial_xp)(\widetilde\gamma(u)),\qquad
 b=O^T(u,0)=ua.
\]
Uniqueness in \eqref{eq:hamilton-coordinate-equations} gives
\eqref{eq:product-central-flow}.
Since $\partial_xp(r,z,0,\eta)=0$ and
\[
 \partial_\eta^2|\eta|
 =\frac{I_n}{|\eta|}-\frac{\eta\eta^T}{|\eta|^3},
\]
differentiation in $(r,z,\eta)$ gives, at $\widetilde\gamma(u)$,
\begin{equation}\label{eq:product-axis-hessians}
 p_{x\eta}=0,\qquad p_{xx}=0_{k\times k}\oplus p_{yy},\qquad
 p_{\eta\eta}=0\oplus I_{k-1}\oplus I_m.
\end{equation}
The Jacobian of \eqref{eq:hamilton-coordinate-equations} with respect to the
initial position and covector satisfies, in the paired coordinate order,
\[
 \partial_uD\Phi_{u-v}(\widetilde\gamma(v))=
 \left[0_{2\times2}\oplus
 \begin{pmatrix}0&I_{k-1}\\0&0\end{pmatrix}\oplus
 \begin{pmatrix}0&I_m\\-p_{yy}(\widetilde\gamma(u))&0\end{pmatrix}\right]
 D\Phi_{u-v}(\widetilde\gamma(v)),
\]
with $D\Phi_0(\widetilde\gamma(v))=I_{2n}$.
Solving the first two blocks gives \eqref{eq:return-flat-field}, where
\begin{equation}\label{eq:product-speed-flow}
 \partial_uS(u,v)=
 \begin{pmatrix}0&I_m\\-p_{yy}(\widetilde\gamma(u))&0\end{pmatrix}S(u,v),
 \qquad S(v,v)=I_{2m}.
\end{equation}
Restricting \eqref{eq:flow-matrix-identity} and \eqref{eq:return-flow-derivatives}
to this last block gives \eqref{eq:product-normal-bound}.
\end{proof}

Use the product coordinates $(r,z,y)$ just constructed at both endpoints
in \eqref{eq:product-endpoint-coordinates}. Thus $s=r$ initially,
$t=r-L$ finally, and the transverse coordinates are ordered as $(z,y)$.

Let
\begin{equation}\label{eq:product-complementary-transfer}
 S_0=S(L,0),\qquad S_-(s)=S(s,0),\qquad S_+(t)=S(L+t,L).
\end{equation}
Define the $m\times m$ matrices $B_\perp(t,s),D_\perp(t,s)$ by
\begin{equation}\label{eq:product-transverse-blocks}
 \binom{B_\perp(t,s)}{D_\perp(t,s)}
 =S(L+t,s)\binom{0}{I_m}.
\end{equation}

\begin{lemma}\label{lem:return-transverse-minor}
The matrices in \eqref{eq:product-complementary-transfer} satisfy
\begin{equation}\label{eq:product-transfer-composition}
 S(L+t,s)=S_+(t)S_0S_-(s)^{-1}.
\end{equation}
At $\eta'=0$,
\begin{equation}\label{eq:direct-return-matrix}
 \begin{gathered}
 D_{\eta'}\tau(0)=0,\qquad
 B(t,s)=\tau_* I_{k-1}\oplus B_\perp(t,s),\\
 |\det B(t,s)|=|\tau_*|^{k-1}|\det B_\perp(t,s)|.
 \end{gathered}
\end{equation}
If $\tau_*\ne0$, one can choose the rows $I,J$ in \eqref{eq:product-endpoint-rows} so that
\begin{equation}\label{eq:return-mixed-minor}
 \{1,\ldots,k-1\}\subset I,\qquad |J|\le m,\qquad
 |\det V|\ge|\tau_*|^{k-1}e^{-C(1+|\tau_*|)} .
\end{equation}
\end{lemma}
\begin{proof}
Equations \eqref{eq:flow-law} and \eqref{eq:return-flat-field} give
\[
 S(L+t,s)S(s,0)=S(L+t,0)=S(L+t,L)S(L,0),
\]
which proves \eqref{eq:product-transfer-composition}.
Let $r(u,\eta')$ be the longitudinal position coordinate after time $u$
for the initial data in \eqref{eq:product-endpoint-time}, in the final chart
for $u$ near $\tau_*$. By \eqref{eq:product-central-flow} and
\eqref{eq:return-flat-field},
\[
 \left.D_{\eta'}\sqrt{1-|\eta'|^2}\right|_{\eta'=0}=0,\qquad
 r(\tau_*,0)=L+t,\qquad
 D_{\eta'}r(\tau_*,0)=0,\qquad \partial_u r(\tau_*,0)=1.
\]
The implicit function theorem gives $\tau(\eta')$.
Differentiating the longitudinal component of
\eqref{eq:product-endpoint-time} at $\eta'=0$ gives
\[
 \begin{aligned}
 r(\tau(\eta'),\eta')&=L+t,\\
 0&=D_{\eta'}r(\tau_*,0)
   +\partial_u r(\tau_*,0)D_{\eta'}\tau(0)
   =D_{\eta'}\tau(0).
 \end{aligned}
\]
The chain rule, \eqref{eq:return-flat-field} and
\eqref{eq:product-transverse-blocks} now give
\[
 D_{\eta'}x(0)=\tau_* I_{k-1}\oplus B_\perp(t,s),\qquad
 D_{\eta'}\xi'(0)=I_{k-1}\oplus D_\perp(t,s).
\]
The first determinant gives \eqref{eq:direct-return-matrix}.
For $m\ge1$, \eqref{eq:symplectic-minor} and
\eqref{eq:product-normal-bound} give
\[
 \max_{\substack{I\sqcup J=\{1,\ldots,n-1\}\\
                  \{1,\ldots,k-1\}\subset I}}|\det V|
 \ge |\tau_*|^{k-1}e^{-C(1+|\tau_*|)}.
\]
Such $I,J$ have $|J|\le m$. For $m=0$, take
$I=\{1,\ldots,n-1\}$ and $J=\varnothing$.
\end{proof}

\begin{lemma}\label{lem:product-short-transfer}
Define the $m\times m$ matrices $A_\pm(u),D_\pm(u)$ by
\[
 \begin{pmatrix}A_\pm(u)&D_\pm(u)\end{pmatrix}
 =\begin{pmatrix}I_m&0\end{pmatrix}S_\pm(u).
\]
There is $h_0>0$, depending only on the product metric, such that for
$|u|\le h_0$,
\begin{equation}\label{eq:product-short-transfer}
 \begin{gathered}
 A_\pm(u)=I_m+O(u^2),\qquad \|A_\pm(u)^{-1}\|\le2,\\
 R_\pm(u):=A_\pm(u)^{-1}D_\pm(u)=R_\pm(u)^T,\\
 R_\pm'(u)=(A_\pm(u)^TA_\pm(u))^{-1}\ge\tfrac12 I_m.
 \end{gathered}
\end{equation}
\end{lemma}
\begin{proof}
For $v\in\{0,L\}$, equation \eqref{eq:product-speed-flow} gives
\[
 \begin{gathered}
 S(v+u,v)=\begin{pmatrix}A(u)&D(u)\\A'(u)&D'(u)\end{pmatrix},\qquad
 A''(u)=-p_{yy}(\widetilde\gamma(v+u))A(u),\\
 A(0)=D'(0)=I_m,\qquad A'(0)=D(0)=0.
 \end{gathered}
\]
The metric bounds in \eqref{eq:ray-chart} and
\eqref{eq:product-normal-bound} give $\|A''(u)\|\lesssim1$ on a fixed short
interval. Thus
\[
 A(u)-I_m=\int_0^u(u-w)A''(w)\,dw=O(u^2).
\]
Choose $h_0$ so that, for $|u|\le h_0$,
\[
 \|A(u)-I_m\|\le\tfrac14,\qquad
 \|A(u)^{-1}\|\le\tfrac43<2,\qquad A(u)^TA(u)\le2I_m.
\]
The symplectic condition in \eqref{eq:product-normal-bound} gives
\[
 A^TA'=A'^TA,\qquad A^TD'-A'^TD=I_m.
\]
Let $R=A^{-1}D$. Substitution of $D=AR$ gives
\[
 I_m=A^T(A'R+AR')-A'^TAR=(A^TA)R'.
\]
Consequently,
\[
 R'=(A^TA)^{-1}\ge\tfrac12 I_m,\qquad
 R(u)=\int_0^u(A(w)^TA(w))^{-1}\,dw=R(u)^T.
\]
\end{proof}

\begin{lemma}\label{lem:complementary-determinant}
Let $0\le m<n-1$, $S_0\in\Sp(2m,\mathbb R)$, and let $R_\pm$
be symmetric $C^1$ matrix functions on bounded intervals $I_\pm$
with $R_\pm'\ge c_*I_m$, $c_*>0$. Let
\begin{equation}\label{eq:quadratic-positive-curve}
 \begin{pmatrix}E&G\\ C&F\end{pmatrix}
 =\begin{pmatrix}I_m&R_+(t)\\0&I_m\end{pmatrix}
 S_0\begin{pmatrix}I_m&-R_-(s)\\0&I_m\end{pmatrix}.
\end{equation}
For each $s$, $\det G(\cdot,s)$ has at most $m$ zeros, and
\begin{equation}\label{eq:quadratic-determinant}
 \left\|\int_{I_-}|\det G(\cdot,s)|^{-1/(n+1)}f(s)\,ds\right\|_{L^{q_c}(I_+)}
 \lesssim_{c_*,|I_\pm|,m,n}\|f\|_{L^{q_c'}(I_-)} .
\end{equation}
\end{lemma}
\begin{proof}
For $m=0$ the kernel is one, so H\"older gives
\eqref{eq:quadratic-determinant}. Suppose $m>0$ and fix $s$.
The block $F$ is independent of $t$, and
\[
 F^TG=G^TF,\qquad F^TG|_{\ker F}=0,\qquad
 \partial_t(F^TG)=F^TR_+'F>0\quad\text{on }(\ker F)^\perp.
\]
Since $\ker F\cap\ker G=\{0\}$, projection onto $(\ker F)^\perp$ gives
\[
 \det G=0\quad\Longrightarrow\quad
 \ker\big((F^TG)|_{(\ker F)^\perp}\big)\ne\{0\}.
\]
The restricted matrix has $\operatorname{rank}F\le m$ strictly increasing
eigenvalues. Each vanishes at most once. The inverse of
\eqref{eq:quadratic-positive-curve} gives the same count at fixed $t$.

Off these zeros let $Y=G^{-1}E$ and $u=\operatorname{tr}Y$.
Symplecticity gives $Y=Y^T$ and $C-FY=-G^{-T}$. Differentiate $GY=E$
using \eqref{eq:quadratic-positive-curve} to get
\[
 GY_t=R_+'(C-FY),\qquad GY_s=E R_-'Y .
\]
Taking traces after multiplication by $G^{-1}$, then applying the
arithmetic--geometric mean inequality and Cauchy--Schwarz, gives
\begin{equation}\label{eq:reciprocal-trace}
 -u_t=\operatorname{tr}(G^{-1}R_+'G^{-T})\gtrsim|\det G|^{-2/m},
 \qquad u_s=\operatorname{tr}(YR_-'Y)\gtrsim u^2.
\end{equation}
Let $q=q_c$, $p=q'$, $K=|\det G|^{-1/(n+1)}$ and $a=m/(n-1)$. Choose $a<b<1$ and let $\omega=(1+|u|)^b$. By \eqref{eq:reciprocal-trace}, $K^q\lesssim(-u_t)^a$. Between successive zeros use H\"older in $t$ with exponent $1/a$ and change variables to $u$. In $s$ use the interval length on $|u|\le1$ and $ds\lesssim du/u^2$ on $|u|>1$. Each slice has at most $m+1$ such intervals, so
\begin{equation}\label{eq:determinant-marginals}
 \begin{aligned}
 \sup_s\int_{I_+}K^q\omega^{-1}\,dt
 &\lesssim |I_+|^{1-a}\Big(\int_{\mathbb R}(1+|v|)^{-b/a}\,dv\Big)^a\lesssim1,\\
 \sup_t\int_{I_-}\omega\,ds&\lesssim |I_-|+\int_1^\infty v^{b-2}\,dv\lesssim1 .
 \end{aligned}
\end{equation}
H\"older in $s$ gives
\[
 \left|\int K(t,s)f(s)\,ds\right|^p
 \le\Big(\int\omega\,ds\Big)^{p/q}\int |f(s)|^p K^p\omega^{-p/q}\,ds .
\]
Since $q/p=q-1>1$, Minkowski in $L_t^{q/p}$ and \eqref{eq:determinant-marginals} give
\[
 \left\|\int K(\cdot,s)f(s)\,ds\right\|_{L_t^q}^p
 \lesssim\int |f(s)|^p\Big(\int K^q\omega^{-1}\,dt\Big)^{p/q}ds
 \lesssim\|f\|_{L_s^p}^p .\qedhere
\]
\end{proof}

\subsection{Manifolds without conjugate points}
In a parallel orthonormal frame normal to $\gamma_w$, let
$\mathcal R_w(t)v=R_g(v,\dot\gamma_w(t))\dot\gamma_w(t)$, where $R_g$
is the curvature tensor. Define the normal Jacobi tensor $A_w(t,s)$ and
its determinant by
\begin{equation}\label{eq:jacobi-central-times}
 \begin{gathered}
 \partial_t^2 A_w(t,s)+\mathcal R_w(t)A_w(t,s)=0,\qquad
 A_w(s,s)=0,\qquad \partial_t A_w(s,s)=I_{n-1},\\
 J_w(t,s)=|\det A_w(t,s)|.
 \end{gathered}
\end{equation}

\begin{lemma}\label{lem:jacobi-fractional}
If $M$ has no conjugate points, then for every bounded interval $I$ and every
$w\in S^*M$,
\begin{equation}\label{eq:jacobi-fractional}
 \left\|\int_I J_w(t,s)^{-1/(n+1)}F(s)\,ds\right\|_{L^{q_c}(I)}
 \le C_n\|F\|_{L^{q_c'}(I)} .
\end{equation}
For $|t-s|\ge1$ and $|N|\ge1$, respectively,
\begin{align}
 J_w(t,s)&\gtrsim_M1,\qquad
 |\partial_t\log J_w(t,s)|+|\partial_s\log J_w(t,s)|\lesssim_M1,
 \label{eq:jacobi-endpoint-bounds}\\
 |\partial_w\log J_w(0,-N)|&\lesssim_M e^{C_M|N|}.
 \label{eq:jacobi-direction-bound}
\end{align}
Here $\partial_w$ denotes differentiation in fixed charts on $S^*M$.
\end{lemma}
\begin{proof}
Fix $a<\inf I$. Since there are no conjugate points, $Y(t)=A_w(t,a)$
is invertible on $I$. Let $H=(Y^T Y)^{-1}$.
The Jacobi Wronskian gives $Y^TY'=(Y')^TY$, hence $2Y'H+YH'=0$.
The Jacobi equation and the initial values in \eqref{eq:jacobi-central-times} give
\begin{equation}\label{eq:jacobi-reduction}
 A_w(t,s)=Y(t)\bigg(\int_s^t H(v)\,dv\bigg)Y(s)^T .
\end{equation}
For $t>s$, let $G=\int_s^t H(v)\,dv$. The arithmetic--geometric mean inequality
for $G^{-1/2}H(v)G^{-1/2}$ gives
\begin{equation}\label{eq:jacobi-det-mean}
 \int_s^t\frac{(\det H(v))^{1/(n-1)}}{(\det G)^{1/(n-1)}}\,dv
 \le \frac1{n-1}\int_s^t\operatorname{tr}\!\big(G^{-1}H(v)\big)\,dv=1 .
\end{equation}
Choose $z$ with $z'=(\det H)^{1/(n-1)}=|\det Y|^{-2/(n-1)}$.
Taking determinants in \eqref{eq:jacobi-reduction} and using
\eqref{eq:jacobi-det-mean} in either time order yields
\begin{equation}\label{eq:jacobi-clock}
 J_w(t,s)^{-1/(n+1)}
 \le \frac{[z'(t)z'(s)]^{1/q_c}}{|z(t)-z(s)|^{2/q_c}} .
\end{equation}
Let $g(z(s))=z'(s)^{-1/q_c'}|F(s)|$ and extend $g$ by zero off $z(I)$.
Changing both variables in \eqref{eq:jacobi-clock} and applying the
one-dimensional Hardy--Littlewood--Sobolev inequality give
\[
 \left\|\int_I J_w(\cdot,s)^{-1/(n+1)}F(s)\,ds\right\|_{L^{q_c}(I)}
 \le \||\,\cdot\,|^{-2/q_c}*g\|_{L^{q_c}(\R)}
 \lesssim_n\|g\|_{L^{q_c'}(\R)}=\|F\|_{L^{q_c'}(I)} .
\]
This proves \eqref{eq:jacobi-fractional}.

By \cite[Lemmas~4--5]{Bonthonneau}, for $|t-s|\ge1$,
$\|A_w(t,s)^{-1}\|+\|(\partial_t A_w)A_w^{-1}\|\lesssim_M1$.
Take the trace of the second matrix and use
$A_w(s,t)=-A_w(t,s)^T$ from \eqref{eq:jacobi-reduction} to obtain
\eqref{eq:jacobi-endpoint-bounds}.
The differential of the base point of $\Phi_{-N}w$ in the angular
covector variables is $A_w(-N,0)$. In smooth orthonormal frames at the
endpoints, \eqref{eq:return-flow-derivatives} for $j=1,2$ therefore gives
$\|\partial_w A_w(-N,0)\|\lesssim_M e^{C_M|N|}$.
Use the inverse bound and $\partial\log|\det A|=\operatorname{tr}(A^{-1}\partial A)$
to obtain \eqref{eq:jacobi-direction-bound}.
\end{proof}

\begin{lemma}\label{lem:geometric-final-minor}
Along the central geodesic in \eqref{eq:product-endpoint-time}, let
$(\bar X,\xi)=\Phi_\tau(Y,\eta)$, with $\bar X=(\bar t,\bar x)$.
At $\tau=\tau_*$ and $\eta=(1,0)$,
\begin{equation}\label{eq:geometric-final-minor}
 D_{\eta'}\tau(0)=0,\qquad B(t,s)=A_w(L+t,s),\qquad
 D_\eta(\xi_t,\bar x)=
 \begin{pmatrix}1&0\\0&A_w(L+t,s)\end{pmatrix}.
\end{equation}
If there are no conjugate points, the last determinant has absolute value
at least $c_{M,t_0}>0$ whenever $|\tau_*|\ge t_0>0$.
\end{lemma}
\begin{proof}
Varying $\eta'$ in a direction $v$ gives the Jacobi field with initial
values $(0,v)$ in \eqref{eq:jacobi-central-times}. It stays normal, so
$D_{\eta'}\bar t=0$ and $D_{\eta'}\bar x=A_w(L+t,s)$.
Differentiate $\bar t(\tau(\eta'),\eta')=t$ and use
$\partial_\tau\bar t=1$ to obtain $D_{\eta'}\tau(0)=0$.
At the central trajectory, \eqref{eq:ray-chart} gives
$g(Y)=g(\bar X)=I_n$, $Dg(\bar X)=0$ and $\xi=(1,0)$.
Energy conservation and differentiation at $\eta=(1,0)$ therefore give
\[
 \begin{gathered}
 \xi^Tg(\bar X)^{-1}\xi=p(\bar X,\xi)^2
 =p(Y,\eta)^2=|\eta|^2,\\
 2D_{\eta'}\xi_t
 =D_{\eta'}\big(\xi^Tg(\bar X)^{-1}\xi\big)
 =D_{\eta'}|\eta|^2=0.
 \end{gathered}
\]
Homogeneity gives
\[
 \Phi_{\tau_*}(Y,r\eta)=(\bar X,r\xi)\quad(r>0),\qquad
 D_{\eta_s}\bar x=0,\quad D_{\eta_s}\xi_t=1
 \quad\text{at }\eta=(1,0).
\]
Together with $D_{\eta'}\bar x=A_w(L+t,s)$, these identities give
\eqref{eq:geometric-final-minor}.
The determinant bound follows from \eqref{eq:jacobi-endpoint-bounds}
for $|\tau_*|\ge1$ and from compactness for $t_0\le|\tau_*|\le1$.
\end{proof}

\subsection{Manifolds with Anosov geodesic flow}
\begin{lemma}\label{lem:anosov-growth}
If the geodesic flow is Anosov, then for some $a>0$,

\begin{equation}\label{eq:anosov-jacobi-growth}
 J_w(t,s)^{1/(n-1)}
 \ge \inf_{|v|=1}|A_w(t,s)v|\gtrsim_M e^{a|t-s|},
 \qquad w\in S^*M,\quad |t-s|\ge1 .
\end{equation}
\end{lemma}
\begin{proof}
Eberlein's Jacobi field estimate \cite[proof of Proposition~3.15]{Eberlein},
applied in both time directions, gives the second inequality in
\eqref{eq:anosov-jacobi-growth} for $|t-s|\ge t_0$ with $t_0\ge1$.
On $1\le |t-s|\le t_0$ use compactness and
\eqref{eq:geometric-implications}. The first inequality follows from
\eqref{eq:jacobi-central-times} by multiplying the singular values.
\end{proof}

\section{Long-time kernel bounds}\label{sec:classical-preliminaries}
To prove Proposition~\ref{prop:large-values-all}, we compose the short-time
kernels of Lemma~\ref{lem:short-half-wave} in mixed coordinates. At the
last step, \eqref{eq:return-mixed-minor} or \eqref{eq:geometric-final-minor}
leaves at most $n-2$ angular variables. Fourier integration in the radial
covector gives the remaining factor $\lambda^{-1}$.

\subsection{The wave kernel at logarithmic times}\label{sec:wave-mixed-coordinates}\label{sec:wave-iteration}
Choose $\psi,\widetilde\psi\in C_c^\infty((0,\infty))$ with $\psi=1$ near $1$, $0\le\widetilde\psi\le1$ and $\widetilde\psi=1$ near $\supp\psi$. Choose a compact interval $\mathcal I\Subset(0,\infty)$ such that
\[
 \{p(y,\eta):(y,\eta)\in\supp b_\lambda(0,\cdot,\cdot)\}
 \subset\mathcal I\qquad(\lambda\ge1)
\]
for the amplitudes in \eqref{eq:wave-short-mixed} with $F=\overline\psi$.
Fix $h$ as in Lemma~\ref{lem:short-half-wave}.
For $T\ge1$ and $|t|\le T$, let $N=\lceil T/h\rceil$ and $u=t/N$.
At each step $i=0,\ldots,N$, choose $I\sqcup J=\{1,\ldots,n\}$ and let
\begin{equation}\label{eq:wave-principal-mixed}
 (\bar x,\xi)=\Phi_{iu}(y,\eta),\qquad
 F_i(t,y,\eta)=(t,y,\bar x_I,\xi_J),\qquad
 \mathcal J_i=|\det D_\eta(\bar x_I,\xi_J)|.
\end{equation}
Use $x_I=\bar x_I$ and $v=\xi_J$, with $x_J$ free.

Fix $A$ large, then $C_0=C_0(A)$ large. Let $\delta=e^{-C_0(1+T)}$. On $|t|\le T$, $p(y,\eta)\in\mathcal I$, multiply $\omega_l(y)$ by a smooth product partition on a grid of spacing $\delta/(4n)$ in $(t,y,\eta)$. Let $\mathcal E_l$ index the cutoffs $\chi_e$ that do not vanish identically on this region, and let $z_e$ be the corresponding grid centers. They satisfy
\begin{equation}\label{eq:wave-mesh-partition}
 \sum_{e\in\mathcal E_l}\chi_e=\omega_l(y),\qquad
 \supp\chi_e\subset B(z_e,\delta),\qquad 0\le\chi_e\le1,\quad
 |D^r\chi_e|\lesssim_r\delta^{-r}.
\end{equation}
Counting grid points gives
\begin{equation}\label{eq:wave-mesh-packing}
 \#\mathcal E_l\lesssim(1+T)\delta^{-(2n+1)},\qquad
 \sup_z\#\{e:|z-z_e|<4\delta\}\lesssim1 .
\end{equation}

\begin{lemma}\label{lem:wave-mixed-charts}
The map $F_i$ has an inverse branch on $B(F_i(z_e),\sqrt\delta)$ satisfying
\begin{equation}\label{eq:wave-inverse-ball}
 \|F_i^{-1}\|_{C^r}\lesssim_r e^{C_rT},\qquad
 F_i(B(z_e,4\delta))\subset B(F_i(z_e),\sqrt\delta/(10n)),
\end{equation}
for any $I,J$ satisfying
\begin{equation}\label{eq:wave-final-rows}
 \mathcal J_i(z_e)\ge e^{-A(1+T)} .
\end{equation}
Such $I,J$ exist for each $i,e$. At $\tau=iu$ the mixed phase is $S_i+x_J\cdot v$, where
\begin{equation}\label{eq:wave-action-derivative}
 S_i=-\bar x_J\cdot v,\qquad dS_i=-p(y,\eta)\,d\tau-\eta\cdot dy+\xi_I\cdot dx_I-\bar x_J\cdot dv .
\end{equation}
\end{lemma}
\begin{proof}
Lemma~\ref{lem:symplectic-minor} and \eqref{eq:return-flow-derivatives}
give \eqref{eq:wave-final-rows}. The identities
\[
 |\det DF_i(z_e)|=\mathcal J_i(z_e),\qquad
 DF_i(z_e)^{-1}=\frac{\operatorname{adj}DF_i(z_e)}{\det DF_i(z_e)}
\]
give $\|DF_i(z_e)^{-1}\|+\|F_i\|_{C^2}\le M=Ce^{CT}$.
For $|z-z_e|\le(2M^2)^{-1}$ and $|w-F_i(z_e)|\le(4M^3)^{-1}$,
\[
 \begin{aligned}
 \|I_{2n+1}-DF_i(z_e)^{-1}DF_i(z)\|
 &\le M^2|z-z_e|\le\tfrac12,\\
 |z+DF_i(z_e)^{-1}(w-F_i(z))-z_e|
 &\le\tfrac12|z-z_e|+M|w-F_i(z_e)|\le(2M^2)^{-1}.
 \end{aligned}
\]
The contraction mapping theorem gives the unique solution
$z=F_i^{-1}(w)$ of $F_i(z)=w$ in this ball.
Choose $C_0$ so that $\sqrt\delta<(4M^3)^{-1}$ and
$4M\delta<\sqrt\delta/(10n)$. Differentiating
$F_i\circ F_i^{-1}=\mathrm{id}$ gives
\[
 D(F_i^{-1})=(DF_i\circ F_i^{-1})^{-1},\qquad
 \|D(F_i^{-1})\|\le2M.
\]
For $r\ge2$, with norms on these balls and their inverse images,
\[
 \|D^r(F_i^{-1})\|
 \lesssim_r M\sum_{j=2}^r\|D^jF_i\|
 \sum_{\substack{r_1+\cdots+r_j=r\\r_\nu\ge1}}
 \prod_{\nu=1}^j\|D^{r_\nu}(F_i^{-1})\|
 \lesssim_r e^{C_rT}.
\]
Finally,
\[
 |F_i(z)-F_i(z_e)|\le4M\delta<\frac{\sqrt\delta}{10n}
 \qquad(z\in B(z_e,4\delta)),
\]
which proves \eqref{eq:wave-inverse-ball}.

Let $\partial_j$ be any coordinate derivative $\partial_{y_j}$ or $\partial_{\eta_j}$
of the initial data at fixed $\tau$. Equation \eqref{eq:hamilton-coordinate-equations} and Euler's identity give
\[
 \partial_\tau(\xi\cdot\partial_j\bar x)=\partial_j(\xi\cdot\partial_\xi p-p)=0,
 \qquad \xi\cdot\partial_\tau\bar x=p .
\]
At $\tau=0$ we have $(\bar x,\xi)=(y,\eta)$. Hence
$\xi\cdot d\bar x=\eta\cdot dy+p\,d\tau$, which gives \eqref{eq:wave-action-derivative} by the product rule.
\end{proof}

At fixed $(t,y)$, use $F_i^{-1}$ to express $\eta$ in terms of $(x_I,v)$.
Then $dx_I\,dv=\mathcal J_i\,d\eta$. Define
\begin{equation}\label{eq:wave-partial-fourier}
 (\mathcal F_{J,\lambda}f)(x_I,v)
 =\Big(\frac{\lambda}{2\pi}\Big)^{|J|/2}
 \int e^{-\iu\lambda x_J\cdot v}f(x_I,x_J)\,dx_J .
\end{equation}
Choose $I'\sqcup J'=\{1,\ldots,n\}$ for step $i+1$.
For each $i$, choose $\chi_i\in C_c^\infty$ in the corresponding position
chart, with $0\le\chi_i\le1$ and $\|\chi_i\|_{C^r}\lesssim_r e^{C_rT}$.
Let $\chi_i=1$ in an $e^{-CT}$ neighborhood of the positions of
$\Phi_{iu}(y,\eta)$ for $(t,y,\eta)\in B(z_e,4\delta)$.
Let
\begin{equation}\label{eq:wave-normalized-step}
 \begin{gathered}
 (\mathcal B_i a)(x_I,v)=e^{\iu\lambda S_i}\mathcal J_i^{-1/2}a(\eta),
 \qquad W_u=U(u)\widetilde\psi(P/\lambda),\\
 V_i=\mathcal F_{J',\lambda}\chi_{i+1}
 W_u\chi_i\mathcal F_{J,\lambda}^{-1}.
 \end{gathered}
\end{equation}
Use \eqref{eq:coordinate-density-conjugation}. Under
$\widetilde x=\kappa(x)$, the phase and amplitude in
\eqref{eq:wave-short-mixed} become
\[
 \phi(u,\kappa^{-1}(\widetilde x),\omega),\qquad
 |\det D\kappa^{-1}(\widetilde x)|^{1/2}
 b_\lambda(u,\kappa^{-1}(\widetilde x),\omega).
\]
Renaming $\widetilde x$ as $x$, \eqref{eq:wave-short-eikonal} gives
$|\det\phi_{x\omega}|\approx1$.

\begin{lemma}\label{lem:wave-mixed-step}\label{lem:wave-stationary-time}
Let $a(t,y,\eta)$ be supported in $B(z_e,\delta)$ with $\|a\|_{C^r}\lesssim_r e^{C_rT}$.
For integers $K\ge1$ and $\lambda\ge e^{C_KT}$,
\begin{equation}\label{eq:wave-uniform-remainder}
 V_i\mathcal B_i a=\mathcal B_{i+1}\sum_{\ell<K}\lambda^{-\ell}L_{i,\ell}a
   +O_K\big(e^{C_KT}\lambda^{-K}(1+|v|)^{-n-1}\big),\qquad v=\xi_{J'} .
\end{equation}
Here $L_{i,0}a=g_i a$, with $|g_i|\le1$ and $g_i$ independent of $\lambda$.
As operators in $\eta$,
\begin{equation}\label{eq:wave-step-coefficients}
 L_{i,\ell}=\sum_{|\gamma|\le2\ell} c_\gamma\partial_\eta^\gamma,\qquad
 \|c_\gamma\|_{C^r(t,y,\eta)}\lesssim_{K,r}e^{C_{K,r}T}.
\end{equation}
For $\ell>0$, the coefficients may depend on $\lambda$.
\end{lemma}
\begin{proof}
Use $z,\omega$ in \eqref{eq:wave-short-mixed} and $\nu$ in
$\mathcal F_{J,\lambda}^{-1}\mathcal B_i a$.
For $J\ne\varnothing$, \eqref{eq:wave-action-derivative} and the choice of
$\chi_i$ give, on the amplitude support with $\chi_i(z)\ne1$,
\[
 |z_J+\partial_\nu S_i|\gtrsim e^{-CT},\qquad
 \frac{(z_J+\partial_\nu S_i)\cdot\partial_\nu}
 {\iu\lambda|z_J+\partial_\nu S_i|^2}
 e^{\iu\lambda(S_i+z_J\cdot\nu)}
 =e^{\iu\lambda(S_i+z_J\cdot\nu)}.
\]
Repeated integration by parts removes $\chi_i$ with an error
$O_{C^r}(e^{C_{K,r}T}\lambda^{-K})$ for every $K,r$.
If $J=\varnothing$, then $\chi_i=1$ on the amplitude support.
Fourier inversion gives
\[
 \Big(\frac{\lambda}{2\pi}\Big)^{|J|}
 \iint e^{\iu\lambda z_J\cdot(\nu-\omega_J)}
 (\mathcal B_i a)(z_I,\nu)\,dz_J\,d\nu
 =(\mathcal B_i a)(z_I,\omega_J).
\]
The remaining variables $Z=(z_I,\omega,x_{J'})$ have prefactor
$(\lambda/2\pi)^{\dim Z/2}$ and phase
\begin{equation}\label{eq:wave-composition-phase}
 \Xi=\phi(u,x,\omega)-z_I\cdot\omega_I+S_i(t,y,z_I,\omega_J)-x_{J'}\cdot v .
\end{equation}
Let $w=(z_I,\omega_J)$ and $w'=(x_{I'},v)$. Then
\begin{equation}\label{eq:wave-critical-equations}
 R:=\partial_Z\Xi=
 \big(\partial_{z_I}S_i-\omega_I,\,
 \partial_\omega\phi-(z_I,-\partial_{\omega_J}S_i),\,
 \partial_{x_{J'}}\phi-v\big).
\end{equation}
The first two components vanish only when $x$ is the position of
$\Phi_{(i+1)u}(y,\eta)$. By \eqref{eq:wave-short-eikonal} and
\eqref{eq:wave-inverse-ball},
\[
 \chi_{i+1}(x)\ne1
 \quad\Longrightarrow\quad
 |\partial_{(z_I,\omega)}\Xi|\gtrsim e^{-CT}.
\]
The same integration by parts, in $(z_I,\omega)$, therefore gives
\begin{equation}\label{eq:wave-spatial-cutoff-errors}
 \|(1-\chi_i)\mathcal F_{J,\lambda}^{-1}\mathcal B_i a\|_{C^r}
 +\|(1-\chi_{i+1})W_u\chi_i
       \mathcal F_{J,\lambda}^{-1}\mathcal B_i a\|_{C^r}
 \lesssim_{K,r}e^{C_{K,r}T}\lambda^{-K}.
\end{equation}
At fixed $w$, the first equation for $R$ determines $\omega_I$, the second determines $x$ by \eqref{eq:wave-short-eikonal}, and the third gives $v$. At $R=0$ the resulting map $w\mapsto w'$ is $F_{i+1}F_i^{-1}$ at fixed $(t,y)$. By \eqref{eq:wave-inverse-ball}, both this map and its inverse are $O(e^{CT})$-Lipschitz on the enlarged charts. Thus for $|R|\le e^{-C_1T}$ on the support there is a unique critical point $Z_*$ at the same $w'$, and
\begin{equation}\label{eq:wave-critical-point}
 |Z-Z_*|\lesssim e^{CT}|R|,\qquad
 \Xi(Z_*)=S_{i+1}.
\end{equation}
At the critical point let $z_J=-\partial_{\omega_J}S_i$.
Euler's identity and \eqref{eq:wave-action-derivative} give
\[
 \phi(u,x,\omega)=\omega\cdot\partial_\omega\phi=z\cdot\omega,
 \qquad S_i=-z_J\cdot\omega_J,\qquad
 \Xi(Z_*)=-x_{J'}\cdot v=S_{i+1}.
\]

Fix $(t,y,w')$ and let $H=\Xi_{ZZ}(Z_*)$.
Eliminating $\omega_I,x,v$ in \eqref{eq:wave-critical-equations} gives
\[
 |\det D_{(Z,w')}(R,w)|=|\det\phi_{x\omega}|,\qquad
 |\det D_w w'|=\frac{\mathcal J_{i+1}}{\mathcal J_i}.
\]
Changing $(R,w)$ to $(R,w')$ and using \eqref{eq:wave-final-rows} gives
\[
 |\det H|=|\det\phi_{x\omega}|\frac{\mathcal J_{i+1}}{\mathcal J_i}
 \gtrsim e^{-CT},\qquad
 \|H^{-1}\|\lesssim\frac{\|H\|^{\dim Z-1}}{|\det H|}\lesssim e^{CT}.
\]
Let
\[
 Z-Z_*=\varepsilon|H|^{-1/2}s,\qquad |H|=(H^2)^{1/2},\qquad \varepsilon=e^{-D_KT}.
\]
On $|s|\le1$, $\varepsilon^{-2}(\Xi-\Xi(Z_*))$ has Hessian
$H|H|^{-1}$ at zero and derivatives of orders $r\ge3$ bounded by
$C_r\varepsilon e^{C_rT}$. Insert a smooth cutoff supported in $|s|<1$
and equal to one on $|s|\le1/2$.
Choose $D_K$ large enough to bound the derivatives needed in
\cite[Theorem~7.7.5]{HorSP}. Apply stationary phase with parameter
$\lambda\varepsilon^2\ge1$ through order $K+\lceil\dim Z/2\rceil$
and retain the first $K$ terms. Since
\[
 \Big(\frac{\lambda}{2\pi}\Big)^{\dim Z/2}\,dZ
 =\Big(\frac{\lambda\varepsilon^2}{2\pi}\Big)^{\dim Z/2}
  |\det H|^{-1/2}\,ds,
\]
the remainder is bounded by
\[
 e^{C_KT}|\det H|^{-1/2}(\lambda\varepsilon^2)^{-K}
 \lesssim e^{C_KT}\lambda^{-K}.
\]
The determinant identity above gives the normalization in $\mathcal B_{i+1}$:
\[
 |\det H|^{-1/2}\mathcal J_i^{-1/2}
 =|\det\phi_{x\omega}|^{-1/2}\mathcal J_{i+1}^{-1/2}.
\]

Off the inner ball, either $|R|>e^{-C_1T}$ or
\eqref{eq:wave-critical-point} applies with
$|Z-Z_*|\ge\varepsilon/(2\|H\|^{1/2})$. Hence
\[
 |R|\gtrsim e^{-C_KT},\qquad
 \frac{R\cdot\partial_Z}{\iu\lambda|R|^2}
 e^{\iu\lambda\Xi}=e^{\iu\lambda\Xi}.
\]
For large $|v|$, the bounded covector support gives
$|\partial_{x_{J'}}\phi-v|\gtrsim1+|v|$.
Use the same identity in $x_{J'}$ with this gradient.
More than $K+\dim Z/2+n+1$ integrations by parts absorb the prefactor
$(\lambda/2\pi)^{\dim Z/2}$ and give
\[
 O_K\big(e^{C_KT}\lambda^{-K}(1+|v|)^{-n-1}\big).
\]

The stationary-phase coefficient at order $\ell$ differentiates the amplitude
at most $2\ell$ times. The product rule and the chain rule through
$F_i^{-1}$, using \eqref{eq:wave-inverse-ball}, give
\eqref{eq:wave-step-coefficients}.
In the leading coefficient, write
\[
 b_\lambda=b_0+\lambda^{-1}\big[\lambda(b_\lambda-b_0)\big],\qquad
 \|\lambda(b_\lambda-b_0)\|_{C^r}\lesssim_r1.
\]
The $b_0$ term gives $L_{i,0}a=g_i a$ with $g_i$ independent of $\lambda$.
For $K\ge2$, absorb the second term into the zero-order part of $L_{i,1}$.
For $K=1$, it belongs to the remainder. This proves
\eqref{eq:wave-uniform-remainder}--\eqref{eq:wave-step-coefficients}.

Finally, we prove $|g_i|\le1$.
For fixed $T,t,y$, Plancherel and \eqref{eq:wave-normalized-step} give
$\|\mathcal B_i a\|_2=\|a\|_2$ and $\|V_i\|_{2\to2}\le1$.
Taking $K=1$ in \eqref{eq:wave-uniform-remainder} yields
\[
 \|g_i a\|_2=\lim_{\lambda\to\infty}\|V_i\mathcal B_i a\|_2\le\|a\|_2
\]
for every test amplitude $a$. Hence $|g_i|\le1$.
\end{proof}

\begin{proposition}\label{prop:classical-wave-construction}
Let $L>0$, $|t|\le T$ and $1\le T\le c_L\log\lambda$, with $c_L>0$
sufficiently small. On each mesh ball, choose $I\sqcup J=\{1,\ldots,n\}$
satisfying \eqref{eq:wave-final-rows} at $i=N$.
Up to a pointwise $O_L(\lambda^{-L})$ error, the kernel of
$U(t)\psi(P/\lambda)$ is a sum over $l$ and $e\in\mathcal E_l$ of
\begin{equation}\label{eq:wave-annular-mixed}
 \chi_N(x)(\lambda/2\pi)^{(n+|J|)/2}
 \int e^{\iu\lambda[S_{N}(t,y,x_I,v)+x_J\cdot v]}a_\lambda(t,y,x_I,v)\,dv .
\end{equation}
The amplitude satisfies
\[
 \supp a_\lambda\subset
 F_N\big(\supp\chi_e\cap\{p(y,\eta)\in\mathcal I\}\big)
\]
and
\begin{equation}\label{eq:wave-annular-coefficient-bounds}
 \mathcal J_{N}^{1/2}|a_\lambda|\lesssim1,\qquad
 \|a_\lambda\|_{C^r}+\|S_{N}\|_{C^r}\lesssim_{r,L}e^{C_{r,L}T}.
\end{equation}
\end{proposition}
\begin{proof}
Take all covector rows at $i=0$. The adjoint of \eqref{eq:wave-short-mixed} at time zero with $F=\overline\psi$ gives $a_{0,0}=\chi_e\overline{b_\lambda(0,y,\eta)}$. Fix an integer $K>L+2n+1$ and let $a_{0,j}=0$ for $1\le j<K$. By \eqref{eq:wave-uniform-remainder}, the coefficients satisfy
\begin{equation}\label{eq:wave-coefficient-iteration}
 a_{i+1,j}=g_i a_{i,j}+\sum_{\ell=1}^j L_{i,\ell}a_{i,j-\ell},\qquad 0\le j<K .
\end{equation}
Their supports stay in $\supp a_{0,0}$ and $|a_{i,0}|\le|a_{0,0}|$. After $r$ derivatives of \eqref{eq:wave-coefficient-iteration}, a derivative on $g_i$ lowers the order on $a_{i,j}$. For $\ell\ge1$, \eqref{eq:wave-step-coefficients} gives
\[
 3(j-\ell)+(r+2\ell)=3j+r-\ell<3j+r .
\]
Thus only $g_iD^ra_{i,j}$ has weight $3j+r$. Since $|g_i|\le1$, summation over $i<N\lesssim T$ closes the induction on $3j+r$. The resulting coefficient bound and final amplitude are
\[
 \sup_{i\le N}\|a_{i,j}\|_{C^r}\lesssim_{K,r}e^{C_{K,r}T},\qquad
 a_\lambda=\mathcal J_N^{-1/2}\sum_{j=0}^{K-1}\lambda^{-j}a_{N,j}.
\]
Now \eqref{eq:wave-annular-coefficient-bounds} follows from the bound on $a_{N,0}$ and \eqref{eq:wave-inverse-ball}--\eqref{eq:wave-action-derivative} for small $c_L$.

At fixed $t$, let $\mathcal K_i$ be the operators with kernels
\[
 \mathcal K_i(x,y)=\Big(\frac{\lambda}{2\pi}\Big)^{n/2}
 \sum_l\sum_{e\in\mathcal E_l}\chi_i(x)
 \mathcal F_{J,\lambda}^{-1}
 \Big[\mathcal B_i\Big(\sum_{j<K}\lambda^{-j}a_{i,j}\Big)\Big](x).
\]
The formula at time zero gives
\[
 \|\psi(P/\lambda)-\mathcal K_0\|_{1\to\infty}
 \lesssim_K e^{C_KT}\lambda^{-K}.
\]
Apply \eqref{eq:wave-uniform-remainder} at order $K-j$ to
$\lambda^{-j}a_{i,j}$. Since
\[
 \Big(\frac{\lambda}{2\pi}\Big)^{(n+|J|)/2}
 \int_{\R^{|J|}}(1+|v|)^{-n-1}\,dv\lesssim\lambda^n,
\]
\eqref{eq:wave-spatial-cutoff-errors} and \eqref{eq:wave-mesh-packing} give
\begin{equation}\label{eq:wave-step-kernel-error}
 \|W_u\mathcal K_i-\mathcal K_{i+1}\|_{1\to\infty}
 \lesssim_K e^{C_KT}\lambda^{n-K}.
\end{equation}
For $d\ge1$, \eqref{eq:spectral-kernel-sum} and compactness give
\[
 \|W_u^d\|_{1\to\infty}
 \lesssim\sum_{0\le j\le C\lambda}(1+j)^{n-1}\lesssim\lambda^n,
 \qquad \|W_u^d\|_{\infty\to\infty}\lesssim\lambda^n.
\]
Since $Nu=t$ and $\widetilde\psi=1$ on $\supp\psi$,
$W_u^N\psi(P/\lambda)=U(t)\psi(P/\lambda)$. Thus
\[
 U(t)\psi(P/\lambda)-\mathcal K_N
 =W_u^N\big(\psi(P/\lambda)-\mathcal K_0\big)
 +\sum_{i=0}^{N-1}W_u^{N-1-i}(W_u\mathcal K_i-\mathcal K_{i+1}).
\]
Hence
\[
 \|U(t)\psi(P/\lambda)-\mathcal K_N\|_{1\to\infty}
 \lesssim_K(1+N)e^{C_KT}\lambda^{2n-K}
 \lesssim_L\lambda^{-L},
\]
by \eqref{eq:wave-step-kernel-error}, $N\lesssim T$ and small $c_L$.
\end{proof}

\subsection{Radial integration}\label{sec:proof-long-kernel}
\begin{lemma}\label{lem:return-bin-sup}
For each fixed $t_0>0$ and $2\le T\le c'\log\lambda$, with $c'>0$
sufficiently small,
\begin{equation}\label{eq:return-bin-power}
 \sup_{X,Y\in M}\int_{t_0<|\tau|<T}|[U(\tau)\psi(P/\lambda)](X,Y)|\,d\tau
\lesssim_{t_0} e^{CT}
 \begin{cases}
  \lambda^{n-(k+1)/2},&\text{on a product of $k$ factors},\\
  \lambda^{(n-1)/2},&\text{without conjugate points}.
 \end{cases}
\end{equation}
Here $C,c'$ may depend on $t_0$.
\end{lemma}
\begin{proof}
Choose $A$ and $C_0$ large depending also on $t_0$, so that
$\delta<t_0/2$.
For a mesh ball meeting $t_0<|\tau|<T$, write its center as
$z_e=(L,x_0,\xi_0)$, so $|L|\ge t_0/2$.
Apply \eqref{eq:product-endpoint-coordinates} to
the trajectory $\Phi_u(x_0,\xi_0/p(x_0,\xi_0))$ with this $L$.
Write $Y=(s,x')$, $X=(t,x)$ and
$(\bar X,\xi)=\Phi_\tau(Y,\eta)$, with $\bar X=(\bar t,\bar x)$.
For $I\sqcup J=\{1,\ldots,n-1\}$, let $V$ be as in
\eqref{eq:product-endpoint-rows}.
At the mesh center, $Y=(0,0)$ and $\tau_*=L$.
Let $\eta(q,\omega)=q(\sqrt{1-|\omega|^2},\omega)$, where $q>0$ and
$\omega\in\R^{n-1}$ is near zero. At fixed $\tau$, write
$\Phi_\tau(Y,\eta(q,\omega))=(\bar X(q,\omega),\xi(q,\omega))$.
Homogeneity of $p$ gives
\[
 \bar X(q,\omega)=\bar X(1,\omega),\qquad
 \xi(q,\omega)=q\xi(1,\omega).
\]
Let $\tau(\omega)$ be defined by \eqref{eq:product-endpoint-time}.
At $\omega=0$, \eqref{eq:direct-return-matrix} or \eqref{eq:geometric-final-minor}
gives $D_\omega\tau(0)=0$. Thus

\[
 \left.D_\omega\big[\Phi_{\tau(\omega)}(Y,\eta(q,\omega))\big]\right|_{\omega=0}
 =\left.D_\omega\big[\Phi_{\tau_*}(Y,\eta(q,\omega))\big]\right|_{\omega=0}.
\]
At the center $\xi_t=q$ and
\[
 |\det D_{(q,\omega)}\eta|=q^{n-1},\qquad
 |\det D_{(q,\omega)}(\xi_t,\bar x_I,\xi'_J)|=q^{|J|}|\det V|.
\]
Dividing these determinants gives, at the center,
\begin{equation}\label{eq:axial-mixed-jacobian}
 \big|\det D_\eta(\xi_t,\bar x_I,\xi'_J)\big|=\xi_t^{-|I|}|\det V|.
\end{equation}
For a change $Y\mapsto\kappa(Y)$, \eqref{eq:covector-coordinate-change} gives
\[
 \widetilde\eta=D\kappa(Y)^{-T}\eta,\qquad
 |\det D_{\widetilde\eta}\eta|=|\det D\kappa(Y)|\approx1.
\]
On products use the rows in \eqref{eq:return-mixed-minor}, with $|J|\le n-k$.
Without conjugate points take $J=\varnothing$ in \eqref{eq:geometric-final-minor}.
In both cases \eqref{eq:axial-mixed-jacobian} gives \eqref{eq:wave-final-rows}
for $(\xi_t,\bar x_I,\xi'_J)$. Use these coordinates with $\bar x_I=x_I$.

The phase in \eqref{eq:wave-annular-mixed} is $\xi_t r$, where
\begin{equation}\label{eq:cap-radial-phase}
 \begin{gathered}
 \zeta=\xi'_J/\xi_t,\qquad \xi_t\approx1,\qquad |J|\le n-2,\\
 r=t-\bar t+(x_J-\bar x_J)\cdot\zeta,\qquad
 \partial_{\xi_t}r=0,\qquad -\partial_\tau r=p(Y,\eta)/\xi_t\approx1 .
 \end{gathered}
\end{equation}
Fix $X,Y,\zeta$. With $\tau$ fixed,
homogeneity makes $r$ independent of $\xi_t$. With $\xi_t$ fixed,
\eqref{eq:wave-action-derivative} gives $\partial_\tau(\xi_t r)=-p(Y,\eta)$.
This proves \eqref{eq:cap-radial-phase}.

Let $a\in C_c^\infty$ be supported in this chart.
At fixed $X,Y$, let $E$ be the projection of $\supp a$ onto the $\zeta$ variables.
We claim
\begin{equation}\label{eq:wave-radial-integral}
 \int_E\!\int\left|\int e^{\iu\lambda \xi_t r}a\,d\xi_t\right|d\tau\,d\zeta
 \lesssim \lambda^{-1}|E|\,\|(1-\partial_{\xi_t}^2)a\|_\infty .
\end{equation}
For fixed $X,Y,\zeta$, the $(\tau,\xi_t)$ slice of the ball in \eqref{eq:wave-inverse-ball} is convex because its mixed coordinates are affine in $(\tau,\xi_t)$. By \eqref{eq:cap-radial-phase},
\[
 v=-\lambda r(\tau),\qquad \frac{dv}{d\tau}\approx\lambda,\qquad
 \widehat a(\tau,v)=\int e^{-\iu v\xi_t}a(\tau,\xi_t)\,d\xi_t .
\]
Integration by parts in $\xi_t$ gives
\[
 |\widehat a(\tau,v)|\lesssim(1+v^2)^{-1}
 \|(1-\partial_{\xi_t}^2)a\|_\infty.
\]
Hence
\[
 \int |\widehat a(\tau,-\lambda r(\tau))|\,d\tau
 \lesssim \lambda^{-1}\|(1-\partial_{\xi_t}^2)a\|_\infty
          \int_{\mathbb R}(1+v^2)^{-1}\,dv .
\]
Integrating over $E$ proves \eqref{eq:wave-radial-integral}. In \eqref{eq:wave-annular-mixed}, absorb the Jacobian $\xi_t^{|J|}$ into $a$. Since $|E|\lesssim1$, \eqref{eq:wave-annular-coefficient-bounds} and \eqref{eq:wave-radial-integral} bound each ball by $Ce^{CT}\lambda^{(n+1+|J|)/2-1}$. Sum by \eqref{eq:wave-mesh-packing} and use $|J|\le n-k$ on products and $|J|=0$ without conjugate points.
\end{proof}

\begin{proof}[Proof of Proposition~\ref{prop:large-values-all}]
For $b\in C_c^\infty(\mathbb R)$ and integers $K>n$, integration by parts and \eqref{eq:spectral-kernel-sum} give
\begin{equation}\label{eq:return-spectral-localization}
 \|\widehat b(P-\lambda)(1-\psi(P/\lambda))\|_{1\to\infty}
 \lesssim_K\|b^{(K)}\|_1\sum_{j\ge0}(1+j)^{n-1}(\lambda+j)^{-K}
 \lesssim_K\lambda^{n-K}\|b^{(K)}\|_1,
\end{equation}
since $|\lambda-\mu|\gtrsim\lambda+\mu$ where $\mu\ge0$ and $\psi(\mu/\lambda)\ne1$.
For $b=(1-\chi)W_T$, \eqref{eq:operator-splitting}--\eqref{eq:filter-weight-bounds} give
\[
 2\pi T K_1=\widehat b(P-\lambda),\qquad
 \supp b\subset\{3\le|\tau|<2T\},\qquad
 \|b\|_\infty+\|b^{(n+1)}\|_1\lesssim1 .
\]
Apply \eqref{eq:return-bin-power} with $t_0=2$ at $2T$ and
\eqref{eq:return-spectral-localization} with $K=n+1$. Both powers
in \eqref{eq:return-bin-power} are at most $n-3/2$.
For $c$ small, $e^{CT}\le\lambda^{1/4}$, so
\[
 T\|K_1\|_{1\to\infty}\lesssim
 e^{CT}\lambda^{n-3/2}+\lambda^{-1}\lesssim\lambda^{n-5/4}.\qedhere
\]
\end{proof}

\section{Recombination of the localized pieces}\label{sec:multiscale-physical}
\label{sec:proof-iteration}
We prove Proposition~\ref{prop:global-recombination} by iterating the
cutoff decomposition \eqref{eq:box-partition}--\eqref{eq:section-lattice-overlap}.
Separated pairs satisfy the bilinear estimate \eqref{eq:lee-input}.
For large values we use the radial bound \eqref{eq:wave-radial-integral}
with the rows chosen in \eqref{eq:cap-radial-phase}.

\subsection{Microlocal cutoffs}
Use \eqref{eq:classical-phase-cutoff}--\eqref{eq:fixed-box-notation} with a fixed smooth weight $b$ supported in $\supp\widetilde\chi_\alpha$ in each box. Write $\mathsf Q_\theta[b]$ for this family and $\|\cdot\|_s$ for $\ell^sL^s$ on vectors. In the short-time expansions below, $O(\lambda^{-\infty})$ denotes a pointwise $O_D(\lambda^{-D})$ for every $D>0$.

\begin{proposition}\label{prop:section-cutoff-family}
The cutoffs in \eqref{eq:classical-phase-cutoff} satisfy
\begin{align}
 \sup_x\operatorname{diam}\{\xi/|\xi|_g:(x,\xi)\in\supp q_\nu^\theta\}
     &\lesssim\theta,\label{eq:scaled-section-direction}\\
 \sup_x\int |Q_\nu^\theta(x,y)|\,dy&\lesssim1.\label{eq:rough-schur}
\end{align}
If $\theta\ge\lambda^{-1/2}$ and $2\le s\le\infty$, then
\begin{equation}\label{eq:all-box-frame}
 \|\mathsf Q_\theta[b] f\|_{\ell^sL^s}\lesssim\|f\|_s .
\end{equation}
For symbols $p_\nu$ on $\mathbb R^{2m}$ with bounded support overlap,
\begin{equation}\label{eq:cutoff-family-bound}
 \Big(\sum_\nu\|\operatorname{Op}_\lambda(p_\nu)f\|_2^2\Big)^{1/2}
 \lesssim\max_{|\beta|\le2m}\lambda^{-|\beta|/2}\sup_\nu\|D^\beta p_\nu\|_\infty\,\|f\|_2 .
\end{equation}
\end{proposition}
\begin{proof}
Since $\dot s\ge c_0$, the coordinates $\pi_\alpha(x,\xi)$ and $s$
determine $(x,\xi)$ smoothly on $p(x,\xi)=1$.
Thus $|\pi_\alpha(x,\xi)-\nu|\le r_a\theta$ gives
\eqref{eq:scaled-section-direction}.
At fixed $x$, rotate a supported direction to the first axis and define,
in these covector coordinates,
\[
 A(r,H)=q_\nu^\theta(x,(r,\theta H)),\qquad
 r\in\R,\quad H\in\R^{n-1}.
\]
The support of $A$ lies in a fixed bounded set with $r\approx1$.
Its derivatives are uniformly bounded: homogeneity makes the angular
variables depend on $\theta H/r$, whose positive-order derivatives are
$O(\theta)$. Write $x=(x_1,x')$, $y=(y_1,y')$ in the rotated coordinates.
The change of variables
$(\lambda(x_1-y_1),\lambda\theta(x'-y'))$ in the kernel integral
\eqref{eq:gauss-quantization}, followed by Cauchy--Schwarz and Plancherel,
gives
\[
 \int|Q_\nu^\theta(x,y)|\,dy
 \lesssim\|\widehat A\|_1
 \lesssim\|(1+|\cdot|^2)^{n/2}\widehat A\|_2
 \lesssim\sum_{|\beta|\le n}\|\partial^\beta A\|_2\lesssim1 .
\]
Here $(1+|\cdot|^2)^{-n/2}\in L^2(\R^n)$.
This proves \eqref{eq:rough-schur}.

The unitary dilation $f(x)\mapsto\lambda^{-m/4}f(x/\sqrt\lambda)$
conjugates $\operatorname{Op}_\lambda(p_\nu)$ to
$\operatorname{Op}_1(p_\nu(\cdot/\sqrt\lambda,\cdot/\sqrt\lambda))$.
For any finite choice of signs $\epsilon_\nu\in\{-1,1\}$,
only a bounded number of symbols contribute at each point, so
\[
 \left\|D^\beta\sum_\nu\epsilon_\nu
 p_\nu(\cdot/\sqrt\lambda,\cdot/\sqrt\lambda)\right\|_\infty
 \lesssim\lambda^{-|\beta|/2}\sup_\nu\|D^\beta p_\nu\|_\infty .
\]
Apply the Calder\'on--Vaillancourt theorem \cite{CV} in the form of
\cite[Theorem~2]{Hwang}, which uses at most one derivative in each
position and covector coordinate, hence at most $2m$ in total.
Average over independent signs taking $\pm1$ with equal probability.
The cross terms vanish, giving
\[
 \sum_\nu\|\operatorname{Op}_\lambda(p_\nu)f\|_2^2
 =\mathbb E\bigl\|\sum_\nu\epsilon_\nu
                 \operatorname{Op}_\lambda(p_\nu)f\bigr\|_2^2
 \lesssim\max_{|\beta|\le2m}\lambda^{-|\beta|}
            \sup_\nu\|D^\beta p_\nu\|_\infty^2\,\|f\|_2^2 .
\]
Taking square roots proves \eqref{eq:cutoff-family-bound}, first for finite
subfamilies and then for the full family.
For $p_\nu=q_\nu^\theta$, the derivative bounds
$\|D^j q_\nu^\theta\|_\infty\lesssim_j\theta^{-j}$ and
$\lambda\theta^2\ge1$ give the $\ell^2L^2$ estimate.
Interpolation with \eqref{eq:rough-schur} proves \eqref{eq:all-box-frame}.
\end{proof}

\begin{lemma}\label{lem:endpoint-composition}
Let $a\in C^\infty(\mathbb R^{2m})$, $b\in C_c^\infty(\mathbb R^m)$ and $\phi\in C^\infty(\mathbb R^m;\mathbb R)$. Suppose $T\ge0$, $\lambda^{-1/2}\le\theta\le1$ and
\begin{equation}\label{eq:endpoint-composition-hypotheses}
 \|\partial_x\phi\|_{C^r}+\theta^r(\|D^ra\|_\infty+\|D^rb\|_\infty)
 \lesssim_r e^{C_r(1+T)}\qquad(r\ge0).
\end{equation}
For $S=\operatorname{Op}_\lambda(a)$ or its transpose and integers $j\ge1$,
\begin{equation}\label{eq:endpoint-expansion}
 e^{-\iu\lambda\phi}S(e^{\iu\lambda\phi}b)
 =\sum_{l<j}\lambda^{-l}c_l+O_j\big(e^{C_j(1+T)}(\lambda\theta^2)^{-j}\big).
\end{equation}
With $u=y-x$ let
\begin{equation}\label{eq:endpoint-shift}
 \eta=z+\int_0^1\partial_x\phi(x+tu)\,dt,\qquad
 B(u,z)=b(x+u)\begin{cases}a(x,\eta),&S=\operatorname{Op}_\lambda(a),\\
                             a(x+u,-\eta),&S=\operatorname{Op}_\lambda(a)^{\mathsf T}.
              \end{cases}
\end{equation}
For several endpoint blocks use the corresponding sign in each block. Then
\begin{equation}\label{eq:endpoint-coefficient-jets}
 c_l=\sum_{|\alpha|=l}\frac{\iu^{-l}}{\alpha!}(\partial_u^\alpha\partial_z^\alpha B)(0,0),
 \qquad c_0=a(x,\pm\partial_x\phi)b(x).
\end{equation}
Each term in $c_l$ has at least $l$ covector derivatives on $a$
and at most $2l$ derivatives on $a,b$.
\end{lemma}
\begin{proof}
The shift \eqref{eq:endpoint-shift} gives
\[
 e^{-\iu\lambda\phi(x)}S(e^{\iu\lambda\phi}b)(x)
 =\Big(\frac\lambda{2\pi}\Big)^m
   \iint e^{-\iu\lambda u\cdot z}B(u,z)\,du\,dz,
\]
with the integral understood in the oscillatory sense.
Taylor expand $B$ in $u$ at zero. Since
$u^\alpha e^{-\iu\lambda u\cdot z}
=(-\iu\lambda)^{-|\alpha|}\partial_z^\alpha e^{-\iu\lambda u\cdot z}$,
integration by parts and Fourier inversion give
\[
 \Big(\frac\lambda{2\pi}\Big)^m
 \iint e^{-\iu\lambda u\cdot z}
 \frac{u^\alpha}{\alpha!}(\partial_u^\alpha B)(0,z)\,du\,dz
 =\frac{(\iu\lambda)^{-|\alpha|}}{\alpha!}
   (\partial_z^\alpha\partial_u^\alpha B)(0,0).
\]
Grouping by $|\alpha|=l$ proves \eqref{eq:endpoint-coefficient-jets}.
The $l$ derivatives in $z$ all fall on the covector argument of $a$,
and the $l$ derivatives in $u$ add at most $l$ derivatives on $a,b$.

The remainder consists of oscillatory integrals multiplied by
$(\iu\lambda)^{-j}$, with amplitudes
\[
 (\partial_z^\alpha\partial_u^\alpha B)(su,z),\qquad
 |\alpha|=j,\quad 0\le s\le1,
\]
averaged in $s$ with weights $j(1-s)^{j-1}/\alpha!$.
After dilating both variables by $\lambda^{-1/2}$, use successively
\[
 \begin{aligned}
 (1-\Delta_u)^{m+1}e^{-\iu u\cdot z}
   &=(1+|z|^2)^{m+1}e^{-\iu u\cdot z},\\
 (1-\Delta_z)^{m+1}e^{-\iu u\cdot z}
   &=(1+|u|^2)^{m+1}e^{-\iu u\cdot z}.
 \end{aligned}
\]
Integration by parts yields the integrable weight
$(1+|u|^2)^{-m-1}(1+|z|^2)^{-m-1}$ and at most $4m+4$
additional amplitude derivatives, uniformly in $s$.
By \eqref{eq:endpoint-composition-hypotheses} and the chain rule,
$\|D^rB\|_\infty\lesssim_r e^{C_r(1+T)}\theta^{-r}$.
The remainder is therefore bounded by
\[
 \begin{aligned}
 C_{j,m}\lambda^{-j}\max_{0\le r\le4m+4}
       \lambda^{-r/2}\|D^{2j+r}B\|_\infty
 &\lesssim_j e^{C_j(1+T)}(\lambda\theta^2)^{-j}
       \max_{0\le r\le4m+4}(\lambda^{-1/2}\theta^{-1})^r\\
 &\le C_j e^{C_j(1+T)}(\lambda\theta^2)^{-j},
 \end{aligned}
\]
since $\theta\ge\lambda^{-1/2}$. This proves \eqref{eq:endpoint-expansion}.
\end{proof}

\subsection{Large values and separated directions}\label{sec:cap-rough}\label{sec:ms-separated-pairs}
\begin{lemma}\label{lem:large-values}
Let $\lambda^{-3/8}\le\theta\le\theta_{\max}$, $\|f\|_2\le1$,
and $T=c\log\lambda$ with $c>0$ sufficiently small. Let
\begin{equation}\label{eq:high-threshold}
 \mathbf v=\mathsf Q_\theta[b]R_{\lambda,T}f,\qquad H_\theta=\lambda^{-1/32}(\lambda\theta)^{(n-1)/2}.
\end{equation}
With $s_+=\max(s,0)$,
\begin{equation}\label{eq:high-critical-infty}
 \big\|(|\mathbf v|-H_\theta)_+\big\|_{\ell^{q_c}L^{q_c}}
 \lesssim\lambda^{1/q_c}T^{-1/2}.
\end{equation}
\end{lemma}
\begin{proof}
Insert $\psi(P/\lambda)$ into $K_1$ by \eqref{eq:return-spectral-localization}.
Fix a component $q_\nu^\theta[b]$.
Fix $\xi_t$ in \eqref{eq:cap-radial-phase} and rescale the cutoff's
covector variable by $\eta\mapsto\xi_t\eta$.
Extend $r$ from the amplitude support by a cutoff in
\eqref{eq:wave-inverse-ball}. Apply \eqref{eq:endpoint-expansion} with
parameter $\lambda\xi_t$, phase $r$ and amplitude
$\xi_t^{|J|}a_\lambda$.
For the radial derivatives hold $X,Y,\tau,\zeta$ fixed.
Both $r$ and the angular cutoff in $q_\nu^\theta[b](\cdot,\xi_t\eta)$ are then
independent of $\xi_t$. Since $\xi_t\approx1$, equations
\eqref{eq:wave-annular-coefficient-bounds} and
\eqref{eq:endpoint-coefficient-jets} bound the first two radial
derivatives and the value of the order-$l$ term by
$C_le^{C_lT}(\lambda\theta^2)^{-l}$.
On the support of each coefficient, $\zeta=\xi'_J/\xi_t$ with
$(X,\xi)\in\supp q_\nu^\theta[b]$.
Let $B$ be the sum of the retained amplitudes, including their factors
$\lambda^{-l}$. Equations \eqref{eq:covector-coordinate-change} and
\eqref{eq:scaled-section-direction} give
\begin{equation}\label{eq:ms-radial-amplitude}
 \|(1-\partial_{\xi_t}^2)B\|_\infty\lesssim e^{CT},\qquad
 |\operatorname{proj}_{\zeta}\supp B|\lesssim\theta^{|J|}\quad(X,Y\text{ fixed}).
\end{equation}
Here $\operatorname{proj}_\zeta\supp B$ is the set of $\zeta$ occurring
in the amplitude support with $X,Y$ fixed, and its size is Lebesgue measure.
Since $\lambda\theta^2\ge\lambda^{1/4}$, the remainder summed by \eqref{eq:wave-mesh-packing} is $O(\lambda^{-n})$ for sufficiently high expansion order and the choice of $c$ in Section~\ref{sec:preliminaries}.

Write $\mathsf Q=\mathsf Q_\theta[b]$. By \eqref{eq:rough-schur}, $\|\mathsf Q^*\|_{1\to1}\lesssim1$. Apply \eqref{eq:wave-radial-integral} to \eqref{eq:ms-radial-amplitude} in each row of $\mathsf Q K_1$. Since $|J|\le n-2$ by \eqref{eq:cap-radial-phase}, \eqref{eq:filter-weight-bounds}, \eqref{eq:all-short} and \eqref{eq:all-box-frame} give
\begin{align}
 \|\mathsf Q K_0\mathsf Q^*\|_{q_c'\to q_c}
 &\lesssim T^{-1}\lambda^{2/q_c},\label{eq:short-vector-rough}\\
 \|\mathsf Q K_1\mathsf Q^*\|_{1\to\infty}
 &\lesssim T^{-1}e^{CT}(\lambda\theta)^{n-1}(\lambda\theta^2)^{-1/2}
 \le H_\theta^2.\label{eq:all-long}
\end{align}
The last inequality uses $T\ge1$ and
\[
 e^{CT}(\lambda\theta^2)^{-1/2}\lesssim\lambda^{1/32-1/8}
 =o(\lambda^{-1/16}).
\]
By $TT^*$ and \eqref{eq:operator-splitting},
\[
 |\langle\mathbf v,h\rangle|
 \le C\lambda^{1/q_c}T^{-1/2}\|h\|_{q_c'}+H_\theta\|h\|_1 .
\]
Test with the phase of $\mathbf v$ times nonnegative functions supported on $|\mathbf v|>H_\theta$ and use duality.
\end{proof}

\begin{lemma}\label{lem:ms-bilinear-pair}
Choose $A$ large and then $\delta_0,\theta_{\max}$ sufficiently small.
In a fixed box, let
\[
 v_\mu=Q_\mu^t[b]R_{\lambda,T}f,\qquad
 \|f\|_2\le1,\qquad \lambda^{-3/8}\le t\le\theta_{\max}.
\]
For $At<R\le6r_a\theta_{\max}$,
\begin{equation}\label{eq:ms-one-pair}
 \sum_{At<|\mu-\mu'|\le R}\|v_\mu v_{\mu'}\|_{q_0/2}^{q_0/2}
 \lesssim_\varepsilon (R/t)^{C_n}\lambda^{1+\varepsilon}(\lambda t)^{-2/n}.
\end{equation}
\end{lemma}
\begin{proof}
Write $Q_\mu=Q_\mu^t[b]$. Choose $\widetilde b\in C_c^\infty(\mathcal U_\alpha)$
equal to one near $\bigcup_{0\le u\le2\varepsilon_0}\Phi_{-u}(\supp b)$,
and $\widetilde a\in C_c^\infty(\mathbb R^{2n-2})$ equal to one near
$\overline B(0,r_a)$. Let
\[
 \widetilde q_\mu=\widetilde b\,\widetilde a\big((\pi_\alpha-\mu)/t\big),
 \qquad \widetilde Q_\mu=\operatorname{Op}_\lambda(\widetilde q_\mu).
\]
On the support in \eqref{eq:commutator-distance-kernel},
\eqref{eq:short-scaled-label} gives
\[
 \pi_\alpha(x,\partial_xd_g(x,y))
 =\pi_\alpha(y,-\partial_yd_g(x,y)),\qquad
 d_g(x,y)<2\varepsilon_0.
\]
Thus $\widetilde q_\mu=1$ near
every input covector paired with $\supp q_\mu^t[b]$.
All coefficients of $Q_\mu\varrho(\lambda-P)(I-\widetilde Q_\mu)$
in \eqref{eq:endpoint-expansion} vanish, and $\lambda t^2\ge\lambda^{1/4}$.
The enlarged balls have bounded overlap and
$\|D^j\widetilde q_\mu\|_\infty\lesssim_j t^{-j}$. Applying \eqref{eq:cutoff-family-bound} and using $\|\rho(T(\lambda-P))f\|_2\lesssim1$ gives
\begin{equation}\label{eq:ms-input-identity}
 h_\mu=\widetilde Q_\mu\rho(T(\lambda-P))f,\qquad
 v_\mu=Q_\mu\varrho(\lambda-P)h_\mu+O(\lambda^{-\infty}),\qquad
 \sum_\mu\|h_\mu\|_2^2\lesssim1 .
\end{equation}
Let $\vartheta=|\mu-\mu'|$. At a common output both values of $\pi_\alpha$ are $O(\vartheta)$
from $\mu$, so smoothness of the short flow gives $|X|+|Y_i|\lesssim1$
in the coordinates of Lemma~\ref{lem:lee-bilinear} along the geodesic with transverse coordinates $\mu$.
At fixed $(s,X)$, the derivatives of $\pi_\alpha$ in $(r,Y)$ are $O(\vartheta)$ by
\eqref{eq:short-scaled-label}. The mean value theorem between the two inputs
and the distance support in \eqref{eq:commutator-distance-kernel} give
\[
 \vartheta-2r_a t\lesssim\vartheta(|Y_1-Y_2|+|r_1-r_2|),\qquad
 |s-r_i-\varepsilon_0|\le2\delta_0\varepsilon_0+O(\vartheta^2).
\]
Since $\vartheta>At$, our choices of $A,\delta_0,\theta_{\max}$ give $|Y_1-Y_2|\ge c>0$. Subdivide into boxes of diameter $<c/4$. Each pair with a common output then satisfies the hypotheses of \eqref{eq:lee-input}.

For $i=1,2$, let $a_i(s,X,r_i,Y)$ be the amplitudes after factoring out
$\lambda^{(n-1)/2}$, multiplied by fixed compactly supported smooth cutoffs equal to one on
their boxes. Integrating in $Y$, with $W\le Y$ componentwise, gives
\[
 \begin{aligned}
 a_i(s,X,r_i,Y)
 &=\int_{W\le Y}\partial_{W_1}\cdots\partial_{W_{n-1}}
       a_i(s,X,r_i,W)\,dW,\\
 \int\sup_{s,X,r_i}|\partial_{W_1}\cdots\partial_{W_{n-1}}
       a_i(s,X,r_i,W)|\,dW
 &\lesssim(\vartheta/t)^{n-1}.
 \end{aligned}
\]
The bound follows from \eqref{eq:short-scaled-label}, \eqref{eq:endpoint-coefficient-jets} and $\lambda^{-l}t^{-2l}\le1$. Since $\vartheta>At$ and $t\ge\lambda^{-3/8}$, we have $\lambda\vartheta^2\ge\lambda^{1/4}$. Apply \eqref{eq:lee-input} with $\theta=\vartheta$ on these boxes, restricting the inputs to $Y_i\ge W_i$. Their $L^2$ norms only decrease. Use Minkowski in $W_1,W_2$. The changes $x=(s,\vartheta X)$ and $y=(r,\vartheta Y)$ give
\[
 dx=\vartheta^{n-1}\,ds\,dX,\qquad
 dy=\vartheta^{n-1}\,dr\,dY,\qquad
 \int\|h_\mu(r,\vartheta\,\cdot)\|_{L_Y^2}\,dr
 \lesssim\vartheta^{-(n-1)/2}\|h_\mu\|_2.
\]
Applying this also to $h_{\mu'}$, the two integrals in $y$ contribute
$\vartheta^{n-1}\|h_\mu\|_2\|h_{\mu'}\|_2$.
Taking the $q_0/2$ power and using the formula for $dx$ gives
\[
 \lambda^{(n-1)q_0/2}\vartheta^{(n-1)(1+q_0/2)}
 (\lambda\vartheta^2)^{-n+\varepsilon}
 =\lambda(\lambda\vartheta)^{-2/n}(\lambda\vartheta^2)^\varepsilon
 \lesssim\lambda^{1+\varepsilon}(\lambda t)^{-2/n}.
\]
Each $\mu$ has $O((R/t)^{2n-2})$ partners. Apply $2ab\le a^2+b^2$ to the input factors and sum using \eqref{eq:ms-input-identity} and $q_0>2$.
\end{proof}

\subsection{Finite iteration}
Fix a large integer $J=J(n)$. Let
\begin{equation}\label{eq:ms-scales}
 d=(\lambda^{-3/8}/\theta_{\max})^{1/J},\qquad
 \theta_j=\theta_{\max}d^j\quad(0\le j\le J),\qquad g=R_{\lambda,T}f .
\end{equation}
Since $\widetilde\chi_\alpha=1$ near $\supp\chi_\alpha$, each box admits fixed smooth weights with
\begin{equation}\label{eq:ms-nested-weights}
 b_0=\chi_\alpha,\quad b_J=\widetilde\chi_\alpha,\quad
 b_{j+1}=1\text{ near }\supp b_j,\qquad
 v_\nu^j=Q_\nu^{\theta_j}[b_j]g .
\end{equation}

\begin{lemma}\label{lem:ms-refinement}
For $0\le j<J$ and $\|f\|_2\le1$, let
$\theta=\theta_j$, $t=\theta_{j+1}$ and
$I_\nu=\{\mu\in\Lambda_\alpha(t):|\mu-\nu|\le2r_a\theta\}$. Then
\begin{align}
 v_\nu^j&=Q_\nu^\theta[b_j]\sum_{\mu\in I_\nu}v_\mu^{j+1}
          +O(\lambda^{-\infty}),\label{eq:ms-local-sum}\\
 \sum_\nu\|v_\nu^j\|_{q_c}^{q_c}
 &\lesssim\sum_\mu\|v_\mu^{j+1}\|_{q_c}^{q_c}
 +\lambda T^{-q_c/2}.\label{eq:ms-refinement}
\end{align}
\end{lemma}
\begin{proof}
Apply \eqref{eq:endpoint-expansion} to $Q_\nu^\theta[b_j]$ acting on
$e^{\iu\lambda x\cdot\eta}q_\mu^t[b_{j+1}](x,\eta)$.
For this linear phase, \eqref{eq:endpoint-coefficient-jets} gives
\[
 \sum_{|\beta|=l}\frac{\iu^{-l}}{\beta!}
 \partial_\eta^\beta q_\nu^\theta[b_j](x,\eta)\,
 \partial_x^\beta q_\mu^t[b_{j+1}](x,\eta).
\]
A point in both symbol supports satisfies
\[
 |\mu-\nu|\le|\mu-\pi_\alpha(x,\eta)|+|\pi_\alpha(x,\eta)-\nu|
 \le r_a(t+\theta)\le2r_a\theta.
\]
Thus all coefficients vanish when $\mu\notin I_\nu$.
By \eqref{eq:section-lattice-overlap}, summing over all $\mu$ replaces the
second symbol by $b_{j+1}$. Since $b_{j+1}=1$ near
$\supp q_\nu^\theta[b_j]$ by \eqref{eq:ms-nested-weights}, only the leading
coefficient remains, and it equals $q_\nu^\theta[b_j]$.
At expansion order $M$, the summed kernel remainder is bounded by
\[
 C_M\lambda^n t^{-(2n-2)}(\lambda t^2)^{-M}
 \lesssim_M\lambda^{n+3(n-1)/4-M/4}.
\]
Here $\lambda^n$ is the kernel prefactor,
\eqref{eq:section-lattice-overlap} bounds the number of cutoffs, and
$t\ge\lambda^{-3/8}$.
Since $M$ is arbitrary and $\|g\|_1\lesssim\|g\|_2\lesssim1$ by
\eqref{eq:smoothing-operators}, this proves \eqref{eq:ms-local-sum}.

At each point let $\mu_*$ maximize $|v_\mu^{j+1}|$ in $I_\nu$. Split the sum into $N_\nu$ over $|\mu-\mu_*|\le At$ and $F_\nu$ over the rest, taking both zero for $I_\nu=\varnothing$. The near sum has $O(1)$ terms, and each far term satisfies
\[
 |v_\mu^{j+1}|^2\le |v_\mu^{j+1}v_{\mu_*}^{j+1}|,\qquad
 At<|\mu-\mu_*|\le4r_a\theta .
\]
Counting points in the $\theta$- and $t$-lattices gives
\[
 \sup_\mu\#\{\nu:\mu\in I_\nu\}\lesssim1,\qquad
 \#I_\nu\lesssim(\theta/t)^{2n-2}=d^{-(2n-2)}.
\]
This and the bounded number of near terms give the first estimate below.
For the second, the maximality of $\mu_*$ and H\"older's inequality give
\[
 |F_\nu|^{q_0}\lesssim d^{-C_n}
 \sum_{\substack{\mu,\mu'\in I_\nu\\At<|\mu-\mu'|\le4r_a\theta}}
 |v_\mu^{j+1}v_{\mu'}^{j+1}|^{q_0/2}.
\]
Each pair occurs for only $O(1)$ values of $\nu$.
Integrating and applying \eqref{eq:ms-one-pair} with $R=4r_a\theta$ gives
\begin{equation}\label{eq:ms-broad-narrow}
 \sum_\nu\|N_\nu\|_{q_c}^{q_c}\lesssim\sum_\mu\|v_\mu^{j+1}\|_{q_c}^{q_c},
 \qquad
 \sum_\nu\|F_\nu\|_{q_0}^{q_0}
 \lesssim_\varepsilon d^{-C_n}\lambda^{1+\varepsilon}(\lambda t)^{-2/n}.
\end{equation}
Decompose
\[
 |v_\nu^j|=(|v_\nu^j|-H_\theta)_++\min\{|v_\nu^j|,H_\theta\}.
\]
Equation \eqref{eq:high-critical-infty} with weight $b_j$ gives
$\sum_\nu\|(|v_\nu^j|-H_\theta)_+\|_{q_c}^{q_c}
\lesssim\lambda T^{-q_c/2}$.
For the second term, use \eqref{eq:ms-local-sum} and
\[
 \min(a+b,H)^{q_c}\lesssim a^{q_c}+H^{q_c-q_0}b^{q_0}\qquad(a,b,H\ge0),
\]
with $a=|Q_\nu^\theta[b_j]N_\nu|$, $b=|Q_\nu^\theta[b_j]F_\nu|$
and $H=H_\theta$.
The individual $L^{q_c}$ and $L^{q_0}$ bounds in \eqref{eq:all-box-frame},
followed by \eqref{eq:ms-broad-narrow}, give
\[
 \sum_\nu\|v_\nu^j\|_{q_c}^{q_c}
 \lesssim \lambda T^{-q_c/2}+\sum_\mu\|v_\mu^{j+1}\|_{q_c}^{q_c}
 +C_\varepsilon d^{-C_n}\lambda^{1+\varepsilon}
       H_\theta^{q_c-q_0}(\lambda t)^{-2/n}.
\]
Since $(n-1)(q_c-q_0)/2=2/n$, \eqref{eq:high-threshold} gives
\[
 H_\theta^{q_c-q_0}(\lambda t)^{-2/n}=\lambda^{-(q_c-q_0)/32}d^{-2/n}.
\]
Choose $J$ large and then $\varepsilon>0$ small so that
\[
 \varepsilon+\frac{3(C_n+2/n)}{8J}<\frac{q_c-q_0}{64}.
\]
By \eqref{eq:ms-scales}, the error is
$O(\lambda^{1-(q_c-q_0)/64})$, hence $O(\lambda T^{-q_c/2})$.
\end{proof}
\begin{proof}[Proof of Proposition~\ref{prop:global-recombination}]
Assume $\|f\|_2=1$. By \eqref{eq:section-lattice-overlap} at $j=0$, the sum in each box is $\operatorname{Op}_\lambda(\chi_\alpha)g$. By \eqref{eq:box-partition} the symbols sum to $\omega_l(x)$ near the unit covectors in \eqref{eq:commutator-distance-kernel}. Applying \eqref{eq:endpoint-expansion} and summing $\omega_l$ gives
\[
 g=\sum_{\alpha,\nu}v_\nu^0+O(\lambda^{-\infty}).
\]
The sum has $O(1)$ terms. Iterate \eqref{eq:ms-refinement} down to
$\theta_J=\lambda^{-3/8}$ to obtain \eqref{eq:recombination-statement}.

For $2<q\le q_0$, take $N_\nu,F_\nu$ from the proof of
Lemma~\ref{lem:ms-refinement}. In a fixed box $\alpha$ let
$p_\nu=\sum_{\mu\in I_\nu}q_\mu^t[b_{j+1}]$, where $t=\theta_{j+1}$.
By \eqref{eq:classical-phase-cutoff} and \eqref{eq:section-lattice-overlap},
\[
 \|D^\ell p_\nu\|_\infty\lesssim_\ell t^{-\ell}\quad(\ell\ge0),\qquad
 \supp p_\nu\subset\{|\pi_\alpha-\nu|\le3r_a\theta_j\}.
\]
The coarse supports have bounded overlap. Since $t\ge\lambda^{-3/8}$,
\eqref{eq:cutoff-family-bound} bounds
$\sum_\nu\|N_\nu+F_\nu\|_2^2$ by $C\|g\|_2^2\lesssim1$.
At each point $N_\nu$ has $O(1)$ terms, and each $\mu$ belongs to
$O(1)$ sets $I_\nu$. Hence for $2\le q\le q_0$,
\begin{equation}\label{eq:near-all-exponents}
 \sum_\nu\|N_\nu\|_q^q\lesssim_n\sum_\mu\|v_\mu^{j+1}\|_q^q .
\end{equation}
At $q=2$ the right side is bounded by \eqref{eq:all-box-frame}.
At $q_0$, use the far bound in \eqref{eq:ms-broad-narrow},
$q_0\sigma(q_0)=1-1/n$, and $t\ge\lambda^{-3/8}$. Fix
$\varepsilon<1/(16n)$ and then $J=J(n)$ large enough that
$d^{-C_n}\lesssim\lambda^{1/(16n)}$ in \eqref{eq:ms-scales}. Thus
\begin{equation}\label{eq:anosov-far-bounds}
 \sum_\nu\|F_\nu\|_2^2\lesssim1,\qquad
 \sum_\nu\|F_\nu\|_{q_0}^{q_0}
 \lesssim_M\lambda^{q_0\sigma(q_0)-1/(8n)} .
\end{equation}
H\"older in \eqref{eq:anosov-far-bounds}, with
$(q-2)/(q_0-2)=n(q-2)/4$, gives
\begin{equation}\label{eq:anosov-far-interpolation}
 \sum_\nu\|F_\nu\|_q^q\lesssim_M\lambda^{q\sigma(q)-(q-2)/32}.
\end{equation}
Insert \eqref{eq:near-all-exponents} and \eqref{eq:anosov-far-interpolation}
in \eqref{eq:ms-local-sum}, using \eqref{eq:all-box-frame} on each row.
Iterate over the fixed $J$ scales, take the $q$th root and rescale $f$.
This gives \eqref{eq:anosov-refinement}.
\end{proof}

\section{Fine-scale estimates}\label{sec:fine-stability}
We prove Proposition~\ref{prop:sharp-fine-vector}. The three cases use
the same transverse kernel bound \eqref{eq:quadratic-unitary-kernel}.
Section~\ref{sec:geometric-inputs} supplies the determinant estimate in
each case.

Let $\theta=\lambda^{-3/8}$ and $T=c\log\lambda$ with $c$ sufficiently small.
The choice $3/8$ balances the small factors in the input cutoff estimate
\eqref{eq:preimage-input-frame} and the cubic phase remainder
\eqref{eq:return-axis-localization}:
\[
 (\sqrt\lambda\,\theta)^{-1}=\lambda\theta^3=\lambda^{-1/8}.
\]
This section only requires $\sqrt\lambda\,\theta\to\infty$ and
$\lambda\theta^3\to0$, so any exponent in $(1/3,1/2)$ can replace $3/8$
after decreasing $c$. For the full proof with the threshold
\eqref{eq:high-threshold} unchanged, any exponent in $(1/3,7/16)$ works:
in the case $|J|=n-2$, \eqref{eq:all-long} requires
$(\lambda\theta^2)^{-1/2}=o(\lambda^{-1/16})$.
The larger interval is available if the threshold exponent $1/32$
is also decreased sufficiently.

Choose $h_0<1/2$ small enough that flow segments of length at most $2h_0$ through each cutoff support stay in a larger flow box where the longitudinal velocity is at least $c_0$. On products also require $h_0$ to satisfy Lemma~\ref{lem:product-short-transfer}. Choose the finite cover in Section~\ref{sec:preliminaries} so that $|t_\gamma(X,\xi)|<h_0/8$ on the output support in each box $\gamma$. Then choose $0<h<h_0/8$ as in \eqref{eq:wave-short-eikonal}. For a smooth partition of unity $\sum_{N\in h\mathbb Z}\upsilon(\tau-N)=1$, with $\supp\upsilon\subset(-h,h)$, let
\begin{equation}\label{eq:return-bin}
 G_N=\frac1{2\pi}\int e^{\iu\tau(\lambda-P)}\upsilon(\tau-N)(1-\chi(\tau))W_T(\tau)\,d\tau .
\end{equation}

\subsection{Time integration and nonstationary phase}\label{sec:return-unit-energy}
If $G_N\ne0$, then $2\le|N|\le2T$ by \eqref{eq:filter-weight-bounds}. Use the mesh \eqref{eq:wave-mesh-partition} in $U=(Y,\tau,\eta)$ with $\delta=e^{-C_0(3+|N|)}$, taking $C_0$ large in terms of \eqref{eq:return-flow-derivatives} and \eqref{eq:wave-crossing-derivative}. Let $U_e$ be its grid centers. In each source box let the weights sum to $\chi_\alpha(Y,\eta/p(Y,\eta))$ as in \eqref{eq:box-partition}. Write $(\bar X,\xi)=\Phi_\tau(Y,\eta)$. For each fixed cutoff, choose $I\sqcup J=\{1,\ldots,n\}$ so that the determinant below satisfies \eqref{eq:wave-final-rows}. Let
\begin{equation}\label{eq:return-time-phase}
 \begin{gathered}
 \mathcal J=|\det D_\eta(\bar X_I,\xi_J)|,\qquad X_I=\bar X_I,\\
 z=(\tau,\xi_J),\qquad
 \Psi=\tau+(X_J-\bar X_J)\cdot\xi_J .
 \end{gathered}
\end{equation}

\begin{lemma}\label{lem:section-return-kernel}
Modulo a pointwise $O(\lambda^{-4n})$ error,
$G_N=\sum_\alpha G_N^\alpha$, where each $G_N^\alpha$ is a sum over mesh balls of
\begin{equation}\label{eq:raw-section-integral}
 \begin{gathered}
 (\lambda/2\pi)^{(n+|J|)/2}\int e^{\iu\lambda\Psi}a_N\,dz,
 \qquad \supp_U a_N\subset B(U_e,\delta),\\
 \mathcal J^{1/2}|a_N|\lesssim1,\qquad
 \|D^j a_N\|_\infty\lesssim_j e^{C_j|N|}.
 \end{gathered}
\end{equation}
For amplitudes $a$ with the same supports and endpoint symbols $q,b$ satisfying
\begin{equation}\label{eq:return-endpoint-cutoff-bounds}
 \|D^ja\|_\infty+\|D^jq\|_\infty+\|D^jb\|_\infty
 \lesssim_j e^{C_j|N|}\theta^{-j},
\end{equation}
the corresponding sum, composed on the left and right with
$\operatorname{Op}_\lambda(q)$ and $\operatorname{Op}_\lambda(b)$,
is $O(\lambda^{-4n})$ pointwise if
\begin{equation}\label{eq:return-support-test}
 \supp a\cap\{|\partial_z\Psi|\le\delta\theta\}
 \cap\{(X,\xi)\in\supp q\}\cap\{(Y,\eta)\in\supp b\}=\varnothing .
\end{equation}
On fixed endpoint slices use tangential derivatives and covectors. An unrestricted endpoint
has symbol one.
\end{lemma}
\begin{proof}
Insert $\psi(P/\lambda)$ by \eqref{eq:return-spectral-localization},
taking its error to an arbitrarily high order. Integrate
\eqref{eq:wave-annular-mixed} against the weight in \eqref{eq:return-bin}.
The amplitude bounds follow from \eqref{eq:wave-annular-coefficient-bounds}
and \eqref{eq:filter-weight-bounds}. By \eqref{eq:wave-action-derivative},
\[
 d\Psi=\xi\cdot dX-\eta\cdot dY
       +(1-p(Y,\eta))\,d\tau+(X_J-\bar X_J)\cdot d\xi_J .
\]
Consequently,
\begin{equation}\label{eq:return-critical-coordinates}
 (\partial_X\Psi,-\partial_Y\Psi)=(\xi,\eta),\qquad
 \partial_z\Psi=(1-p(Y,\eta),X_J-\bar X_J).
\end{equation}

Apply Lemma~\ref{lem:endpoint-composition} to the two endpoints, using the
transpose for the right cutoff. For an integer $j\ge1$, the resulting
amplitude is
\[
 \sum_{\ell<j}\lambda^{-\ell}c_\ell
 +O_j\big(e^{C_j|N|}(\lambda\theta^2)^{-j}\big),\qquad
 \|D_z^r c_\ell\|_\infty
 \lesssim_{r,\ell}e^{C_{r,\ell}|N|}\theta^{-2\ell-r}.
\]
The derivative count follows from \eqref{eq:endpoint-coefficient-jets}.
Each coefficient is a sum of products of derivatives of $a,q,b$ at
$(X,\xi;Y,\eta)$. Thus \eqref{eq:return-support-test} gives
$c_\ell=0$ for $|g|\le\delta\theta$, where $g=\partial_z\Psi$.
On the remaining support,
\[
 \begin{gathered}
 \int e^{\iu\lambda\Psi}c_\ell\,dz
 =-\frac1{\iu\lambda}\int e^{\iu\lambda\Psi}
      \operatorname{div}_z\!\left(\frac{g}{|g|^2}c_\ell\right)dz,\\
 \left|D_z^r\!\left(\frac{g}{|g|^2}\right)\right|
 \lesssim_r e^{C_r|N|}(\delta\theta)^{-1-r}.
 \end{gathered}
\]
After $j$ integrations by parts, these estimates and
$\delta^{-1}=e^{C_0(3+|N|)}$ give
\[
 \lambda^{-\ell}\left|\int e^{\iu\lambda\Psi}c_\ell\,dz\right|
 \lesssim_j e^{C_j|N|}
 (\lambda\theta^2)^{-\ell}(\lambda\theta^2)^{-j}
 \qquad(\ell<j).
\]
The mesh count in \eqref{eq:wave-mesh-packing} is absorbed by
$e^{C_j|N|}$, and the kernel prefactor is at most $C\lambda^n$.
The coefficient sum and the expansion remainder are therefore bounded by
\[
 C_j e^{C_j|N|}\lambda^n(\lambda\theta^2)^{-j}
 =C_j e^{C_j|N|}\lambda^{n-j/4}.
\]
Choose $j/4>5n+1$ and then $c$ so that $2cC_j\le1$.
Since $|N|\le2c\log\lambda$, this is $O(\lambda^{-4n})$.
Restricting the endpoint variables gives the same proof on slices.
\end{proof}

\subsection{Localization at the input}\label{sec:summing}\label{sec:return-coordinates}\label{sec:returns}
Fix source and output boxes $\alpha,\gamma$, and let
$q_\nu=q_{\gamma,\nu}^\theta[\widetilde\chi_\gamma]$ and
$Q_\nu=\operatorname{Op}_\lambda(q_\nu)$.
On the source slice $Y=(\sigma,y')$ let $w_\sigma$ be the unit covector with
tangential data $w=(y',\eta')$ and $\dot\sigma>0$.
For a lattice label $\nu$ in any box $\beta$, let $\nu_o$ be the unit
covector over $\Sigma_\beta$ satisfying $\pi_\beta(\nu_o)=\nu$.

On the slice with $\sigma$ fixed, $DF_\sigma$ denotes the Jacobian in $w$ of
\begin{equation}\label{eq:preimage-fixed-time}
 F_\sigma(w)=\pi_\gamma(\Phi_N(w_\sigma)),\qquad w_\nu=F_\sigma^{-1}(\nu).
\end{equation}
Here $w_\nu$ is determined by the crossing of $\Phi_v(\Phi_{-N}(\nu_o))$
with the source slice near $\supp\chi_\alpha$, for $|v|<h_0/2$.
The bound $\dot\sigma\ge c_0$ gives uniqueness in this box.
If there is no such crossing for a given $\sigma$, let
$c_\nu(\sigma,\cdot)=0$. Otherwise, with
$a_{\rm in}\in C_c^\infty(\mathbb R^{2n-2})$ equal to one on a sufficiently
large ball, let
\begin{equation}\label{eq:input-true-pullback}
 \begin{aligned}
 c_\nu(\sigma,w)
 &=a_{\rm in}\big(\theta^{-1}DF_\sigma(w_\nu)(w-w_\nu)\big),\\
 (C_{\nu,N}f)(\sigma,y')
 &=\Big(\frac{\lambda}{2\pi}\Big)^{n-1}
   \iint e^{\iu\lambda(y'-z')\cdot\eta'}
   c_\nu(\sigma,y',\eta')f(\sigma,z')\,dz'\,d\eta'.
 \end{aligned}
\end{equation}
Use the fixed chart cutoffs and
\eqref{eq:coordinate-density-conjugation}.

\begin{lemma}\label{lem:input-localization}
For $2\le q\le\infty$,
\begin{equation}\label{eq:preimage-input-frame}
 \|(C_{\nu,N}f)_\nu\|_{\ell^qL^{q'}}\lesssim\|f\|_{q'}.
\end{equation}
$c_\nu=1$ near the tangential data of
\begin{equation}\label{eq:input-tested-set}
 U\in\supp_U a_N,\qquad (X,\xi)\in\supp q_\nu,\qquad |\partial_z\Psi|\le\delta\theta .
\end{equation}
\end{lemma}
\begin{proof}
On \eqref{eq:input-tested-set}, \eqref{eq:return-critical-coordinates} gives $|X-\bar X|+|p(Y,\eta)-1|\lesssim\delta\theta$. By \eqref{eq:classical-phase-cutoff}, $|\pi_\gamma(X,\xi)-\nu|\le r_a\theta$. Let $u=-t_\gamma(X,\xi)$. Then $|u|<h_0/8$, and \eqref{eq:flow-box-cover} and \eqref{eq:return-flow-derivatives} give
\begin{equation}\label{eq:input-ray-bounds}
 (X,\xi)=\Phi_u(\nu_o)+O(\theta),\qquad
 (Y,\eta)=\Phi_{u-\tau}(\nu_o)+O(e^{C|N|}\theta).
\end{equation}
Take $v=N+u-\tau$, so $|v|<h_0/4$. By \eqref{eq:input-ray-bounds},
$\Phi_v(\Phi_{-N}(\nu_o))$ is within $O(e^{C|N|}\theta)$ of the source point.
Since $\dot\sigma\ge c_0$, a time correction of size $O(e^{C|N|}\theta)=o(1)$
gives the crossing defining $w_\nu$ and
$|w-w_\nu|\lesssim e^{C|N|}\theta$.
The lift $w_\sigma$ differs from $(Y,\eta/p(Y,\eta))$ by $O(\delta\theta)$.
Equations \eqref{eq:section-flow-invariance} and \eqref{eq:wave-crossing-derivative} give
\[
 |F_\sigma(w)-\nu|\lesssim\theta+e^{C|N|}\delta\theta\lesssim\theta .
\]
Equations \eqref{eq:return-flow-derivatives} and
\eqref{eq:wave-crossing-derivative} give
$\|D^j F_\sigma^{\pm1}\|\lesssim_j e^{C_j|N|}$
on these branches. By \eqref{eq:input-true-pullback}, $\supp c_\nu$ also lies
within $O(e^{C|N|}\theta)$ of $w_\nu$. Its time-$N$ image lies in the larger output box, since
the center has a fixed distance from the boundary and the image has diameter
$O(e^{C'|N|}\theta)=o(1)$.
Taylor's formula on the ball gives
\[
 |F_\sigma(w)-\nu-DF_\sigma(w_\nu)(w-w_\nu)|
 \lesssim e^{C|N|}\theta^2=o(\theta).
\]
Thus $c_\nu=1$ near \eqref{eq:input-tested-set}, and $F_\sigma(\supp c_\nu)\subset B(\nu,C\theta)$ gives bounded overlap.

On each source slice, affine change of variables gives
$\|\widehat c_\nu\|_1=\|\widehat a_{\rm in}\|_1$.
For the Fourier modes $e^{\iu(\zeta_y\cdot y'+\zeta_\eta\cdot\eta')}$,
$\zeta_y,\zeta_\eta\in\R^{n-1}$, \eqref{eq:gauss-quantization} gives
\[
 \operatorname{Op}_\lambda
 \big(e^{\iu(\zeta_y\cdot y'+\zeta_\eta\cdot\eta')}\big)g(y')
 =e^{\iu\zeta_y\cdot y'}g(y'+\zeta_\eta/\lambda).
\]
Fourier inversion and translation invariance of the $L^1$ norm yield
\[
 \|C_{\nu,N}g\|_{L^1_{y'}}
 \le(2\pi)^{-2(n-1)}\|\widehat c_\nu\|_1\|g\|_{L^1_{y'}}
 \lesssim\|g\|_{L^1_{y'}}.
\]
Bounded overlap and \eqref{eq:cutoff-family-bound} give
\[
 \begin{gathered}
 \sum_\nu\|C_{\nu,N}g\|_{L^2_{y'}}^2\lesssim\|g\|_{L^2_{y'}}^2,\\
 \lambda^{-j/2}\|D^jc_\nu\|_\infty
 \lesssim_j\big(e^{C_j|N|}\lambda^{-1/8}\big)^j\lesssim_j1
 \quad(0\le j\le2n-2).
 \end{gathered}
\]
Integrating in $\sigma$ gives $L^1\to\ell^\infty L^1$ and
$L^2\to\ell^2L^2$. Interpolation proves \eqref{eq:preimage-input-frame}.
\end{proof}

\subsection{Transverse quadratic kernels}
Use \eqref{eq:product-endpoint-coordinates} along the Hamilton trajectory from $\Phi_{-N}(\nu_o)$ to $\nu_o$, with the grid \eqref{eq:wave-mesh-partition} in these coordinates. Choose $I,J$ so that $\mathcal J$ in \eqref{eq:return-time-phase} satisfies \eqref{eq:wave-final-rows}. At fixed $(t,s)$ let
\begin{equation}\label{eq:return-transverse-variables}
 \tau_*=N+t-s,\qquad U_*=((s,0),\tau_*,(1,0)),\qquad
 W=(x,x',z-z(U_*)),\qquad r=\theta/\delta .
\end{equation}
Write $\mathcal J(0)$ for the value of $\mathcal J$ at $U_*$.
Let $P_2$ be the quadratic Taylor polynomial in $W$ of $\Psi$ at $W=0$ in each chart containing $U_*$.

\begin{lemma}\label{lem:fine-transverse-localization}
There is a kernel $K_\nu$ supported in $|t|,|s|<h_0$ with
\begin{equation}\label{eq:fine-cap-exterior-preimage}
 Q_\nu G_N^\alpha=Q_\nu K_\nu C_{\nu,N}+O_{L^{q'}\to L^q}(\lambda^{-n}),
 \qquad 2\le q\le\infty.
\end{equation}
At fixed $(t,s)$ it is a sum of $O(1)$ kernels
\begin{equation}\label{eq:quadratic-mixed-phase}
 \frac{(\lambda/2\pi)^{(n+|J|)/2}}{\mathcal J(0)^{1/2}}
 \int e^{\iu\lambda P_2(W)}a(W)\,dz,\qquad \|\widehat a\|_{L^1(\mathbb R^{\dim W})}\lesssim1 .
\end{equation}
\end{lemma}
\begin{proof}
On \eqref{eq:input-tested-set}, \eqref{eq:input-ray-bounds} gives $|t|,|s|<h_0/3$ and bounds the distance to this Hamilton trajectory. Since $|N|\le2T$, $\delta=e^{-C_0(3+|N|)}$ and $r=\lambda^{-3/8}/\delta$, the choices of $C_0$ and $c$ give
\begin{equation}\label{eq:return-axis-localization}
 \begin{gathered}
 |U-U_*|+|W|\lesssim e^{C(1+|N|)}\theta\ll r\ll\delta,\\
 \frac r\delta+e^{C|N|}\lambda r^3
 \lesssim e^{C'(1+2T)}\lambda^{-1/8}=o(1).
 \end{gathered}
\end{equation}
In each cell of \eqref{eq:raw-section-integral} insert smooth cutoffs to $|U_e-U_*|<3\delta$, $|W|<2r$ and $|t|,|s|<h_0$, equal to one for $|U_e-U_*|\le2\delta$, $|W|\le r$ and $|t|,|s|\le h_0/3$. Let $K_\nu$ be the sum of the resulting kernels. By \eqref{eq:return-axis-localization} and Lemma~\ref{lem:input-localization} these cutoffs and $c_\nu$ equal one on \eqref{eq:input-tested-set}. Apply \eqref{eq:return-support-test} in the original endpoint charts to $Q_\nu(G_N^\alpha-K_\nu)$ and $Q_\nu K_\nu(I-C_{\nu,N})$, taking tangential derivatives on the source slice, to obtain \eqref{eq:fine-cap-exterior-preimage}. For each fixed $(t,s)$, \eqref{eq:wave-mesh-packing} gives
$\#\{e:|U_e-U_*(t,s)|<3\delta\}\lesssim1$.
On each such cell \eqref{eq:wave-inverse-ball} extends the phase to $|W|<2r$.

The flow bound \eqref{eq:return-flow-derivatives} and the inverse bound \eqref{eq:wave-inverse-ball}
control $D_W\mathcal J$ in mixed coordinates. The reciprocal $\mathcal J(0)^{-1}$ is the absolute Jacobian of that inverse at the image of $U_*$. Thus for $|V|\le2$,
\[
 \left|\frac{\mathcal J(rV)}{\mathcal J(0)}-1\right|
 \le 2r\,\frac{\sup_{|W|\le2r}|D_W\mathcal J(W)|}{\mathcal J(0)}
 \lesssim e^{C(1+|N|)}r=o(1).
\]
Thus $\mathcal J(0)^{1/2}|a_N(rV)|\lesssim1$ by \eqref{eq:raw-section-integral}.
For $1\le j\le2n$, the same amplitude bounds give
\[
 \mathcal J(0)^{1/2}r^j|D_W^j a_N(rV)|\lesssim_j r^j e^{C_j(1+|N|)}\lesssim1 .
\]
Taylor's formula through order two, $D^jP_2=0$ for $j\ge3$, and \eqref{eq:return-axis-localization} give
\[
 \|\lambda(\Psi-P_2)(r\,\cdot)\|_{C^{2n}(|V|\le2)}
 \lesssim e^{C(1+|N|)}\lambda r^3\lesssim1 .
\]
Include $e^{\iu\lambda(\Psi-P_2)}$ and the cutoffs in $a$.
Since $a(r\,\cdot)$ has fixed support and $\dim W\le3n-1<4n$, Plancherel and Cauchy--Schwarz give
\[
 \|\widehat a\|_1=\|\widehat{a(r\,\cdot)}\|_1
 \lesssim\|a(r\,\cdot)\|_{H^{2n}}\lesssim1 .
\]
The Fermi coordinate maps and their inverses have Jacobian determinants
bounded independently of $\nu,N,\lambda$. By
\eqref{eq:coordinate-density-conjugation},
\[
 \|K_\nu\|_{L^{q'}(M)\to L^q(M)}
 \lesssim
 \|K_\nu\|_{L^{q'}(ds\,dx')\to L^q(dt\,dx)}.
\]
Use each full operator $K_\nu$ in the fixed endpoint charts when composing
with $C_{\nu,N}$ or taking sequence norms. The operator $C_{\nu,N}$
retains the $\sigma$-slice definition \eqref{eq:input-true-pullback}.
\end{proof}

Write $K_\nu(t,s)$ for the operator in the transverse variables $(x,x')$
with the endpoint coordinates $t,s$ fixed.

\begin{lemma}\label{lem:quadratic-kernel-bound}
If $\det B(t,s)\ne0$ and $2\le q\le q_c$, then
\begin{equation}\label{eq:quadratic-unitary-kernel}
 \|K_\nu(t,s)\|_{q'\to q}
 \lesssim\lambda^{2\sigma(q)}|\det B(t,s)|^{-1/2+1/q} .
\end{equation}
\end{lemma}
\begin{proof}
Fix $Y$ and $X_J$ and evaluate on the central Hamilton trajectory. The map from $(\tau,\eta)$
to $(\bar X_I,z)$ has absolute Jacobian $\mathcal J(0)$. The next map
$(\bar X_I,z)\mapsto(\bar X_I,\partial_z\Psi)$ has block triangular
Jacobian with diagonal blocks $I_{|I|}$ and $(P_2)_{zz}$.
Since $\partial_z\Psi=(1-p(Y,\eta),X_J-\bar X_J)$ by \eqref{eq:return-critical-coordinates},
\begin{equation}\label{eq:quadratic-block-det}
 \mathcal J(0)\,|\det (P_2)_{zz}|
 =|\det D_{(\tau,\eta)}(p(Y,\eta),\bar X)|=|\det B|.
\end{equation}
For the last equality, $p(Y,\eta)$ is independent of $\tau$ and
$\partial_{\eta_s}p=\partial_\tau\bar t=1$ on this trajectory. Hence
$(\tau,\eta)\mapsto(p(Y,\eta),\bar t,\eta')$ has absolute Jacobian one.
Holding $p(Y,\eta)=1$ and $\bar t=t$ fixed gives
$D_{\eta'}\bar x=B$ by \eqref{eq:product-endpoint-rows}.

With $s,t$ fixed, \eqref{eq:quadratic-block-det} gives a smooth solution
$z=z(x,x')$ of $\partial_z\Psi=0$. The chain rule and
\eqref{eq:return-critical-coordinates} give the first identity below.
For the second, invert the endpoint map at fixed $x'$ using \eqref{eq:product-endpoint-rows}.
\[
 \partial_{x'}[\Psi(x,x',z(x,x'))]=-\eta',\qquad
 D_x\eta'=B^{-1}\quad\text{on the axis}.
\]
Thus the mixed Hessian is $-B^{-1}$. Let $H=(P_2)_{zz}$, with
signature $\operatorname{sgn}H$, and let $z_0(x,x')$ solve $(P_2)_z=0$. Since $P_2$ is quadratic, $z_0$ is affine and
\[
 \begin{aligned}
 P_2(x,x',z)
 &=P_2(x,x',z_0)+\tfrac12(z-z_0)^TH(z-z_0),\\
 P_2(x,x',z_0)&=P_+(x)+P_-(x')-x'\cdot(B^{-1}x)
 \end{aligned}
\]
for real quadratic polynomials $P_+,P_-$.
For $g\in\mathcal S(\R^{n-1})$, first use a smooth truncation
of Fourier inversion for $a(W)$. For a Fourier mode
$e^{\iu(u\cdot x+v\cdot x'+\zeta\cdot(z-z(U_*)))}$, with
$u,v\in\R^{n-1}$ and $\zeta\in\R^{1+|J|}$, completing the square gives
\[
 \begin{aligned}
 &\int e^{\iu\lambda P_2(x,x',z)+\iu\zeta\cdot(z-z(U_*))}\,dz\\
 &\quad=(2\pi/\lambda)^{(1+|J|)/2}|\det H|^{-1/2}
 e^{\iu\pi\operatorname{sgn}H/4}\\
 &\qquad\quad\times e^{\iu\lambda P_2(x,x',z_0)
       +\iu\zeta\cdot(z_0-z(U_*))
       -\iu\zeta^TH^{-1}\zeta/(2\lambda)}.
 \end{aligned}
\]
The integral is understood as the limit with a factor
$e^{-\varepsilon|z-z(U_*)|^2}$ as $\varepsilon\downarrow0$.
The extra phase is affine in $(x,x')$. Thus each Fourier mode gives,
up to multiplication at each endpoint by functions of modulus one,
\[
 g\longmapsto
 (\lambda/2\pi)^{(n-1)/2}|\det B|^{-1/2}
 \widehat g(\lambda B^{-1}x),
\]
where \eqref{eq:quadratic-block-det} was used.
Hausdorff--Young and the change of variables $\xi=\lambda B^{-1}x$ give
\[
 \begin{aligned}
 &\lambda^{(n-1)/2}|\det B|^{-1/2}
 \|\widehat g(\lambda B^{-1}\,\cdot)\|_q\\
 &\quad=\lambda^{(n-1)(1/2-1/q)}
 |\det B|^{-1/2+1/q}\|\widehat g\|_q\\
 &\quad\lesssim\lambda^{2\sigma(q)}|\det B|^{-1/2+1/q}\|g\|_{q'}.
 \end{aligned}
\]
The bound is independent of $u,v,\zeta$.
Since $\widehat a\in L^1$, the Fourier truncations converge
in $L^{q'}\to L^q$ operator norm.
Apply \eqref{eq:quadratic-mixed-phase}, sum its $O(1)$ kernels,
and use density to obtain \eqref{eq:quadratic-unitary-kernel}.
\end{proof}

\subsection{Product manifolds}\label{sec:linear-returns}
\begin{proof}[Proof of Proposition~\ref{prop:sharp-fine-vector}\textup{(i)}]

Use $m=n-k$ and the matrix $S_0$ of \eqref{eq:product-complementary-transfer} in \eqref{eq:quadratic-positive-curve}. By \eqref{eq:product-transfer-composition}, \eqref{eq:direct-return-matrix} and
\eqref{eq:product-short-transfer}, $R_\pm'\ge I_m/2$ and
\[
 \begin{aligned}
 B_\perp(t,s)&=(A_+,D_+)S_0\binom{-D_-^T}{A_-^T}=A_+GA_-^T,\\
 |\det B(t,s)|&=|N+t-s|^{k-1}|\det B_\perp(t,s)|
 \gtrsim |N|^{k-1}|\det G(t,s)|.
 \end{aligned}
\]
By Lemma~\ref{lem:complementary-determinant}, $\det B(t,s)\ne0$ for almost every $(t,s)$. Minkowski in $s$, \eqref{eq:quadratic-unitary-kernel} and \eqref{eq:quadratic-determinant} give
\[
 \|K_\nu f\|_{q_c}\lesssim\lambda^{2/q_c}|N|^{-2\beta_*}\|f\|_{q_c'},
 \qquad 2\beta_*=(k-1)/(n+1).
\]
In \eqref{eq:fine-cap-exterior-preimage} apply this to $C_{\nu,N}f$, use the individual $L^{q_c}$ bound from \eqref{eq:all-box-frame}, and sum by \eqref{eq:preimage-input-frame}. The errors contribute $O(\lambda^{-n}\theta^{-(2n-2)/q_c})\|f\|_{q_c'}$ by \eqref{eq:section-lattice-overlap}. Summing the finitely many boxes gives
\begin{equation}\label{eq:fine-return-vector}
 \|\mathsf Q_\theta G_N\|_{q_c'\to\ell^{q_c}L^{q_c}}
 \lesssim \lambda^{2/q_c}|N|^{-2\beta_*}.
\end{equation}
By \eqref{eq:operator-splitting} and \eqref{eq:return-bin}, $K_1=T^{-1}\sum_{N\in h\mathbb Z}G_N$. Since $2\beta_*<1$, $TT^*$, \eqref{eq:short-vector-rough}, \eqref{eq:fine-return-vector} and the dual of \eqref{eq:all-box-frame} give
\[
 \|\mathsf Q_\theta R_{\lambda,T}\|_{2\to\ell^{q_c}L^{q_c}}^2
 \lesssim \frac{\lambda^{2/q_c}}T\bigl(1+\sum_{2\le|N|\le2T}|N|^{-2\beta_*}\bigr)
 \lesssim \lambda^{2/q_c}T^{-2\beta_*}.\qedhere
\]
\end{proof}

\subsection{Manifolds without conjugate points}

Use $h,h_0$ and $\upsilon$ from \eqref{eq:return-bin}. For a smooth
function $b$ with bounded derivatives, let
\begin{equation}\label{eq:geometric-time-bin}
 G_N[b]=\frac1{2\pi}\int e^{\iu\tau(\lambda-P)}
       \upsilon(\tau-N)b(\tau)\,d\tau,\qquad N\in h\Z,
\end{equation}
and let $G_N^\alpha[b]$ denote its part in source box $\alpha$.
Choose the two larger radii
\begin{equation}\label{eq:geometric-scales}
 r=\lambda^{1/96}\theta,\qquad R=\lambda^{1/96}r,
 \qquad \lambda R^3=\lambda^{-1/16}.
\end{equation}
Decrease $c$ in $T=c\log\lambda$ so that, for the finitely many flow
and phase derivative bounds used below,
\begin{equation}\label{eq:geometric-scale-gaps}
 e^{CT}\theta=o(r),\qquad e^{CT}r=o(R),\qquad
 e^{CT}\lambda R^3=o(1).
\end{equation}

\begin{lemma}\label{lem:geometric-local-kernels}
If $M$ has no conjugate points, $2\le q\le q_c$,
$\theta\le\theta'\le R$ and $2\le|N|\le2T$, then
\begin{equation}\label{eq:geometric-row-bound}
 \|Q_\nu^{\theta'}G_N^\alpha[b]f\|_q
 \lesssim\lambda^{2\sigma(q)}J_{\nu_o}(0,-N)^{-1/2+1/q}
          \|C_{\nu,N}f\|_{q'}+\lambda^{-10n}\|f\|_{q'}.
\end{equation}
Here $Q_\nu^{\theta'}$ has weight $\chi_\gamma$ or
$\widetilde\chi_\gamma$, and $C_{\nu,N}$ is
\eqref{eq:input-true-pullback} at radius $\theta'$.
The constant uses finitely many derivative bounds of $b$.
\end{lemma}
\begin{proof}
The scales satisfy
\begin{equation}\label{eq:geometric-scale-errors}
 \frac{e^{CT}}{\sqrt\lambda\,\theta'}
 \le e^{CT}\lambda^{-1/8}=o(1),\qquad
 e^{CT}\lambda(\theta')^3\le e^{CT}\lambda R^3=o(1).
\end{equation}
Thus Lemmas~\ref{lem:input-localization} and
\ref{lem:fine-transverse-localization} apply at radius $\theta'$.
The support test gains powers of
$(\lambda(\theta')^2)^{-1}\le\lambda^{-1/4}$.
Choose its order and then $c$ to replace the remainder in
\eqref{eq:fine-cap-exterior-preimage} by $O(\lambda^{-10n})$.
In endpoint coordinates based at $\Phi_{-N}(\nu_o)$ and $\nu_o$,
\eqref{eq:geometric-final-minor} and \eqref{eq:jacobi-endpoint-bounds} give
\[
 B(u,v)=A_{\nu_o}(u,v-N),\qquad
 |\det B(u,v)|\approx_M J_{\nu_o}(0,-N),
 \qquad |u|,|v|<h_0.
\]
For $g=C_{\nu,N}f$, \eqref{eq:quadratic-unitary-kernel} yields
\[
 \|(K_\nu g)(u,\cdot)\|_q
 \lesssim\lambda^{2\sigma(q)}J_{\nu_o}(0,-N)^{-1/2+1/q}
       \int_{-h_0}^{h_0}\|g(v,\cdot)\|_{q'}\,dv.
\]
Take the $L^q$ norm in $u$, use H\"older in $v$, and apply
\eqref{eq:all-box-frame} to the left cutoff. This proves
\eqref{eq:geometric-row-bound}.
\end{proof}

Distances on $S^*M$ are taken with respect to a fixed smooth Riemannian metric.
Fix large constants $L,C_0$ and compact neighborhoods
$V_\alpha\Subset\mathcal U_\alpha\cap S^*M$ of
$\supp\widetilde\chi_\alpha\cap S^*M$. For $w\in S^*M$,
$t\in I_T$ and $\theta'\in\{r,R\}$, let
\begin{equation}\label{eq:geometric-orbit-cutoffs}
 \begin{aligned}
 \Gamma_w(t)&=\{\Phi_{t+v}w:|v|\le L\},\\
 \mathcal I_{\theta'}(w,t)
 &=\{(\alpha,\mu):\mu\in\Lambda_\alpha(\theta'),\
     |\mu-\pi_\alpha(z)|\le C_0\theta'
     \text{ for some }z\in\Gamma_w(t)\cap V_\alpha\},\\
 D_w(t)&=\sum_{(\alpha,\mu)\in\mathcal I_R(w,t)}
                 Q_{\alpha,\mu}^R[\chi_\alpha].
 \end{aligned}
\end{equation}

\begin{lemma}\label{lem:geometric-orbit-time}
If $M$ has no conjugate points, then
\begin{equation}\label{eq:critical-orbit-time}
 \|D_w(t)S_tf\|_{L^{q_c}(I_T\times M)}
 \lesssim_M\lambda^{1/q_c}\|f\|_2,
 \qquad w\in S^*M.
\end{equation}
\end{lemma}
\begin{proof}
Divide $[-L,L]$ into a fixed number of intervals so short that each
portion meeting $V_\alpha$ lies in $\mathcal U_\alpha$.
The coordinate $\pi_\alpha$ is constant on each such portion by
\eqref{eq:section-flow-invariance}. Lattice counting and
\eqref{eq:all-box-frame} give
\begin{equation}\label{eq:geometric-orbit-count}
 \#\mathcal I_{\theta'}(w,t)\lesssim_M1,\qquad
 \|D_w(t)\|_{q_c\to q_c}\lesssim_M1.
\end{equation}
Let $V(t)=D_w(t)S_t$. Since
\[
 S_tS_s^*=e^{\iu(t-s)(\lambda-P)}|\varrho|^2(\lambda-P),
 \qquad
 \|S_tS_s^*\|_{q_c'\to q_c}\lesssim\lambda^{2/q_c}
\]
by \eqref{eq:spectral-kernel-sum},
\eqref{eq:geometric-orbit-count} gives
$\|V(t)V(s)^*\|_{q_c'\to q_c}\lesssim_M\lambda^{2/q_c}$.
For larger $|t-s|$, Fourier inversion gives
\begin{equation}\label{eq:geometric-translated-bin}
 S_tS_s^*=\sum_{|N-(t-s)|\le C}G_N[b_{t,s}],\qquad
 b_{t,s}(\tau)=\widehat{|\varrho|^2}(\tau-t+s).
\end{equation}
The sum has $O(1)$ terms and $\|b_{t,s}\|_{C^j}\lesssim_j1$ by
\eqref{eq:smoothing-cutoffs}.
If $(\alpha,\nu)\in\mathcal I_R(w,t)$, then
$\operatorname{dist}(\nu_o,\Phi_{t+v}w)\lesssim R$ for some bounded $v$.
Time translation in \eqref{eq:jacobi-central-times} gives
\[
 J_{\Phi_{t+v}w}(0,-N)=J_w(t+v,t+v-N).
\]
Equations \eqref{eq:jacobi-direction-bound} and
\eqref{eq:jacobi-endpoint-bounds} imply
\[
 \begin{aligned}
 |\log J_{\nu_o}(0,-N)-\log J_w(t+v,t+v-N)|
 &\lesssim e^{C|N|}R=o(1),\\
 |\log J_w(t+v,t+v-N)-\log J_w(t,s)|&\lesssim_M1.
 \end{aligned}
\]
The second line uses $|N-(t-s)|\le C$ and sufficiently large $|t-s|$.
Hence
\begin{equation}\label{eq:geometric-return-comparison}
 J_{\nu_o}(0,-N)\approx_M J_w(t+v,t+v-N)\approx_M J_w(t,s).
\end{equation}
Apply \eqref{eq:geometric-row-bound} at $\theta'=R$, $q=q_c$ to
\eqref{eq:geometric-translated-bin}. Use
\eqref{eq:preimage-input-frame} for the input cutoffs and
\eqref{eq:geometric-orbit-count} at both endpoints. Since
$1/2-1/q_c=1/(n+1)$, for a fixed $C_*>0$,
\begin{equation}\label{eq:geometric-two-time-operator}
 \|V(t)V(s)^*\|_{q_c'\to q_c}
 \lesssim_M\lambda^{2/q_c}
 \big(\mathbf1_{\{|t-s|\le C_*\}}+J_w(t,s)^{-1/(n+1)}\big)
 +\lambda^{-10n}.
\end{equation}
For $Vf(t)=V(t)f$, Minkowski, Young's inequality and
\eqref{eq:jacobi-fractional} give
\[
 \begin{aligned}
 \|VV^*F\|_{L^{q_c}(I_T\times M)}
 &\lesssim_M\big(\lambda^{2/q_c}+\lambda^{-10n}T^{2/q_c}\big)
           \|F\|_{L^{q_c'}(I_T\times M)}\\
 &\lesssim_M\lambda^{2/q_c}\|F\|_{L^{q_c'}(I_T\times M)}.
 \end{aligned}
\]
Here the indicator kernel has bounded $L^{q_c/2}(\R)$ norm, and
the constant kernel on $I_T\times I_T$ has operator norm $T^{2/q_c}$.
The $TT^*$ identity proves \eqref{eq:critical-orbit-time}.
\end{proof}

\begin{proof}[Proof of Proposition~\ref{prop:sharp-fine-vector}\textup{(ii)}]
With box indices understood, write
\[
 f_\mu=Q_{\alpha,\mu}^r[\chi_\alpha]f,\qquad
 Q_\nu=Q_{\beta,\nu}^\theta[\widetilde\chi_\beta].
\]
Then
\begin{equation}\label{eq:geometric-input-resolution}
 \sum_\mu\|f_\mu\|_2^2\lesssim\|f\|_2^2,\qquad
 \big\|S_t(f-\sum_\mu f_\mu)\big\|_{q_c}
 \lesssim\lambda^{-10n}\|f\|_2.
\end{equation}
The first bound is \eqref{eq:all-box-frame}. For the second, the input
symbols sum to $\omega_l$ near $S^*M$ in each chart by
\eqref{eq:box-partition} and \eqref{eq:section-lattice-overlap}.
Thus their complement vanishes near the critical set in
\eqref{eq:return-support-test}. The same support test holds for bounded
times by \eqref{eq:wave-annular-mixed} and
\eqref{eq:return-critical-coordinates}; the part outside the fixed
spectral annulus is $O(\lambda^{-10n})$ by
\eqref{eq:return-spectral-localization}.

Fourier inversion restricts the propagation times in $S_t$ to
$t+v$, where $v\in\supp\widehat\varrho$.
On the critical neighborhood of \eqref{eq:return-support-test}, let
$\omega_-=(Y,\eta/p(Y,\eta))$ and
$\omega_+=(X,\xi/p(X,\xi))$.
By \eqref{eq:flow-box-cover}, a point in a cutoff of radius $\theta'$
has the form $\Phi_u(\mu_o)+O(\theta')$ with bounded $u$.
Applying $\Phi_{-(t+v)}$ or $\Phi_{t+v}$ and using
\eqref{eq:return-critical-coordinates} gives
\begin{equation}\label{eq:geometric-propagated-supports}
 \begin{aligned}
 (X,\xi)\in\supp q_\nu^\theta
 &\ \Longrightarrow\
 \operatorname{dist}(\omega_-,\Gamma_{\nu_o}(-t))
       \lesssim e^{CT}\theta=o(r),\\
 (Y,\eta)\in\supp q_\mu^r
 &\ \Longrightarrow\
 \operatorname{dist}(\omega_+,\Gamma_{\mu_o}(t))
       \lesssim e^{CT}r=o(R).
 \end{aligned}
\end{equation}
Choose $L$ larger than all possible $|u|+|v|$, and $C_0$ larger than
the fixed cutoff support constants.
The first inclusion confines the input labels to
$\mathcal I_r(\nu_o,-t)$. By the second, all nonzero terms at radius $R$
are selected near the propagated input. In each chart,
\[
 \sum_{\alpha\in\mathcal A_l}
 \sum_{\kappa:(\alpha,\kappa)\in\mathcal I_R(\mu_o,t)}
       q_{\alpha,\kappa}^R[\chi_\alpha]
 =\sum_{\alpha\in\mathcal A_l}\chi_\alpha=\omega_l.
\]
The support test therefore gives
\begin{align}
 \|Q_\nu S_tf_\mu\|_{q_c}
 &\lesssim\lambda^{-10n}\|f\|_2
 \quad\text{if }\mu\notin\mathcal I_r(\nu_o,-t),
 \label{eq:geometric-input-exclusion}\\
 \|(1-D_{\mu_o}(t))S_tf_\mu\|_{q_c}
 &\lesssim\lambda^{-10n}\|f\|_2.
 \label{eq:geometric-output-exclusion}
\end{align}
Since $\#\mathcal I_r(\nu_o,-t)\lesssim_M1$, H\"older in this finite
sum and then \eqref{eq:all-box-frame} give
\begin{equation}\label{eq:geometric-output-sum}
 \begin{aligned}
 \sum_\nu\|Q_\nu S_tf\|_{q_c}^{q_c}
 &\lesssim\sum_\nu\sum_{\mu\in\mathcal I_r(\nu_o,-t)}
      \|Q_\nu D_{\mu_o}(t)S_tf_\mu\|_{q_c}^{q_c}
       +O(\lambda^{-n})\|f\|_2^{q_c}\\
 &\lesssim\sum_\mu\|D_{\mu_o}(t)S_tf_\mu\|_{q_c}^{q_c}
       +O(\lambda^{-n})\|f\|_2^{q_c}.
 \end{aligned}
\end{equation}
The errors are summable since
$\#\Lambda_\alpha(\theta')\lesssim\theta^{-(2n-2)}$
for $\theta'\in\{\theta,r,R\}$.
Integrate in $t$ and apply \eqref{eq:critical-orbit-time} to obtain
\[
 \begin{aligned}
 \|\mathsf Q_\theta S_tf\|_{L^{q_c}(I_T;\ell^{q_c}L^{q_c})}^{q_c}
 &\lesssim_M\lambda\sum_\mu\|f_\mu\|_2^{q_c}
               +\lambda^{-n}T\|f\|_2^{q_c}\\
 &\le C_M\lambda\Big(\sum_\mu\|f_\mu\|_2^2\Big)^{q_c/2}
               +\lambda^{-n}T\|f\|_2^{q_c}
 \lesssim_M\lambda\|f\|_2^{q_c}.
 \end{aligned}
\]
This proves \eqref{eq:critical-vector-time}.
\end{proof}

\subsection{Manifolds with Anosov geodesic flow}
\begin{proof}[Proof of Proposition~\ref{prop:sharp-fine-vector}\textup{(iii)}]

At $q=q_c$, take $b=(1-\chi)W_T$ in \eqref{eq:geometric-row-bound}.
By \eqref{eq:anosov-jacobi-growth}, \eqref{eq:preimage-input-frame}
and \eqref{eq:section-lattice-overlap},
\[
 \|\mathsf Q_\theta G_N\|_{q_c'\to\ell^{q_c}L^{q_c}}
 \lesssim_M\lambda^{2/q_c}e^{-a(n-1)|N|/(n+1)}+\lambda^{-n},
 \qquad 2\le |N|\le2T .
\]
For $c$ small in \eqref{eq:smoothing-operators}, the first term absorbs
the second. At $q=2$, \eqref{eq:return-bin}, \eqref{eq:filter-weight-bounds}
and \eqref{eq:all-box-frame} give $\|\mathsf Q_\theta G_N\|_{2\to\ell^2L^2}
\lesssim_M1$. Interpolation gives, for $2\le q\le q_c$,
\begin{equation}\label{eq:anosov-bin-decay}
 \|\mathsf Q_\theta G_N\|_{q'\to\ell^q L^q}
 \lesssim_M \lambda^{2\sigma(q)}e^{-b_q|N|},
 \qquad b_q=a(n-1)(1/2-1/q).
\end{equation}
By \eqref{eq:operator-splitting} and \eqref{eq:return-bin},
$K_1=T^{-1}\sum_{2\le|N|\le2T}G_N$. Apply $TT^*$,
\eqref{eq:all-short}, \eqref{eq:anosov-bin-decay}, and the dual of
\eqref{eq:all-box-frame}. For $2<q\le q_c$,
\begin{equation}\label{eq:anosov-time-sum}
 \|\mathsf Q_\theta R_{\lambda,T}\|_{2\to\ell^qL^q}^2
 \lesssim_M\frac{\lambda^{2\sigma(q)}}{T}
 \bigg(1+\sum_{N\in h\mathbb Z}e^{-b_q|N|}\bigg)
 \lesssim_M\frac{\lambda^{2\sigma(q)}}{(q-2)T}.
\end{equation}
The last inequality follows from $1-e^{-h b_q}\approx_M q-2$.
Taking square roots proves \eqref{eq:anosov-fine-vector}.
\end{proof}

\section{Sharpness}\label{sec:sharp-example}
All lower bounds below concern the spectral projections in
\eqref{eq:main-parameters}. For $2\le q\le\infty$ and a measurable set
$E$ of volume $0<|E|<\infty$, H\"older's inequality gives
\begin{equation}\label{eq:local-mass-holder}
 \|u\|_q\ge |E|^{1/q-1/2}\|u\|_{L^2(E)} .
\end{equation}

\subsection{Product manifolds}\label{sec:product-spectra}
\begin{proof}[Lower bound in Theorem~\ref{thm:product} for $2<q\le q_c$]

Let $M=\prod_{i=1}^kS^{n_i}$, $n=\sum_i n_i$, and reorder the factors so that
$n_k=\min_i n_i$. The product metric gives
\begin{equation}\label{eq:product-laplacian}
 dV_g=\prod_i dV_{S^{n_i}},\qquad -\Delta_g=\sum_i(-\Delta_{S^{n_i}}).
\end{equation}
For $x_i=(x_{i,1},\ldots,x_{i,n_i+1})\in S^{n_i}\subset\R^{n_i+1}$, write
$\zeta_i=x_{i,1}+\iu x_{i,2}$ and $z_i=(x_{i,3},\ldots,x_{i,n_i+1})$.
On $\{\zeta_i\ne0\}$ let $\vartheta_i=\arg\zeta_i\in\R/(2\pi\Z)$;
then $z_i\in\R^{n_i-1}$ and $|z_i|<1$.
For each integer $r\ge1$, the polynomial $\zeta_i^r$ is harmonic and homogeneous of degree $r$, so the
polar-coordinate formula for the Euclidean Laplacian gives
\begin{equation}\label{eq:highest-weight-harmonic}
 -\Delta_{S^{n_i}}\zeta_i^r=r(r+n_i-1)\zeta_i^r.
\end{equation}
Let $g_i$ be the metric matrix in the coordinates $(\vartheta_i,z_i)$. Then
\begin{equation}\label{eq:spherical-coordinates-volume}
 \begin{gathered}
 \zeta_i=(1-|z_i|^2)^{1/2}e^{\iu\vartheta_i},\qquad
 \det g_i=(1-|z_i|^2)\det\!\left(I_{n_i-1}+\frac{z_iz_i^T}{1-|z_i|^2}\right)=1,\\
 dV_{S^{n_i}}=d\vartheta_i\,dz_i.
 \end{gathered}
\end{equation}
Thus
\begin{equation}\label{eq:lower-beam-integral}
 \|\zeta_i^r\|_2^2\le2\pi\int_{\R^{n_i-1}}e^{-r|z|^2}\,dz
 \lesssim_n r^{-(n_i-1)/2},\qquad
 |\zeta_i|^{2r}=(1-|z_i|^2)^r\ge1-r|z_i|^2.
\end{equation}

For a large integer $j$ and small $c_n>0$, set
\begin{equation}\label{eq:sphere-window-center}
 J_j=\big\lfloor c_n\sqrt{j/\log j}\big\rfloor,\qquad
 \lambda_j=\sqrt{kj^2+(n-k)j}.
\end{equation}
Sum over $\boldsymbol\ell=(\ell_1,\ldots,\ell_{k-1})\in\{0,\ldots,J_j-1\}^{k-1}$,
with $\ell_k=-\sum_{i<k}\ell_i$. Then $j/2\le j+\ell_i\le2j$ and
$\sqrt{k}\,j\le\lambda_j\le\sqrt{n}\,j$ for large $j$.
By \eqref{eq:product-laplacian} and \eqref{eq:highest-weight-harmonic},
the frequency $\mu_{j,\boldsymbol\ell}$ of $\prod_i\zeta_i^{j+\ell_i}$ satisfies
\begin{equation}\label{eq:sphere-product-frequencies}
 \begin{aligned}
 \mu_{j,\boldsymbol\ell}^2&=\sum_i(j+\ell_i)(j+\ell_i+n_i-1),\\
 0\le\mu_{j,\boldsymbol\ell}^2-\lambda_j^2
 &=\sum_i\ell_i^2+\sum_{i<k}(n_i-n_k)\ell_i\le C_nJ_j^2.
 \end{aligned}
\end{equation}
Here $\sum_i\ell_i=0$ cancels the linear term in $j$, and $n_i\ge n_k$.
For sufficiently small $c_n$, \eqref{eq:sphere-window-center} and
\eqref{eq:sphere-product-frequencies} give
\[
 0\le\mu_{j,\boldsymbol\ell}-\lambda_j
 \le\frac{C_nJ_j^2}{2\lambda_j}\le\frac1{\log\lambda_j}.
\]
Consequently the function
\begin{equation}\label{eq:lower-explicit-function}
 u_j=c_j\sum_{\boldsymbol\ell}\prod_i\zeta_i^{j+\ell_i},\qquad
 c_j>0,\qquad \|u_j\|_2=1,
\end{equation}
lies in the required spectral window. Distinct degree tuples are orthogonal by
\eqref{eq:highest-weight-harmonic}, so \eqref{eq:product-laplacian} and
\eqref{eq:lower-beam-integral} give
\begin{equation}\label{eq:sphere-window-normalization}
 c_j^{-2}=\sum_{\boldsymbol\ell}\prod_i\|\zeta_i^{j+\ell_i}\|_2^2
 \lesssim_n J_j^{k-1}j^{-(n-k)/2}.
\end{equation}
Represent the angles in $[0,2\pi)$ and let
\begin{equation}\label{eq:beam-concentration-set}
 E_j=\bigl\{0<\vartheta_k<1,\quad
 0<\vartheta_i-\vartheta_k<(4kJ_j)^{-1}\ (i<k),\quad
 |z_i|\le(4\sqrt j)^{-1}\ (1\le i\le k)\bigr\}.
\end{equation}
On $E_j$, \eqref{eq:lower-beam-integral} gives
\[
 0\le\sum_i\ell_i\vartheta_i
 =\sum_{i<k}\ell_i(\vartheta_i-\vartheta_k)<\tfrac14,\qquad
 |\zeta_i|^{j+\ell_i}\ge|\zeta_i|^{2j}\ge\tfrac{15}{16}.
\]
Hence
\begin{equation}\label{eq:sphere-beam-pointwise}
 |u_j|\ge\Re\bigl(e^{-\iu j\sum_i\vartheta_i}u_j\bigr)
 \ge c_jJ_j^{k-1}(15/16)^k\cos(1/4)\quad\text{on }E_j.
\end{equation}
The change from the angles to $\vartheta_k$ and the differences
$\vartheta_i-\vartheta_k$ has absolute Jacobian one. Equations
\eqref{eq:spherical-coordinates-volume}, \eqref{eq:sphere-window-center},
\eqref{eq:sphere-window-normalization} and \eqref{eq:sphere-beam-pointwise} give
\begin{equation}\label{eq:beam-volume-mass-calculation}
 \begin{aligned}
 |E_j|&\approx_n J_j^{-(k-1)}j^{-(n-k)/2}
 \approx_n\lambda_j^{-(n-1)/2}(\log\lambda_j)^{(k-1)/2},\\
 \|u_j\|_{L^2(E_j)}^2&\gtrsim_n c_j^2J_j^{k-1}j^{-(n-k)/2}\gtrsim_n1.
 \end{aligned}
\end{equation}
Apply \eqref{eq:local-mass-holder} to \eqref{eq:beam-volume-mass-calculation}.
By \eqref{eq:all-exponents} and \eqref{eq:product-exponents} this gives
\eqref{eq:sphere-lower-all} for the single sequence \eqref{eq:lower-explicit-function}.
\end{proof}

\subsection{Manifolds without conjugate points and manifolds with Anosov geodesic flow}
For each fixed $2<q\le q_c$, the flat examples of Huang and Sogge attain
\eqref{eq:geometric-low} on every closed flat manifold
\cite[Theorem~1.2, (1.12)]{HS}.
On every smooth closed manifold, the sharp unit-band estimates and
spectral subdivision give, for each fixed $2<q\le\infty$,
\begin{equation}\label{eq:universal-window-lower}
 \limsup_{\lambda\to\infty}
 (\log\lambda)^{1/2}\lambda^{-\sigma(q)}\|\Pi_\lambda\|_{2\to q}>0 .
\end{equation}
See \cite[p.~950 and Section~3, proof of (3.3)]{HS}.
This proves the supercritical sharpness in Theorems~\ref{thm:product}
and~\ref{thm:no-conjugate}, and sharpness for every $q>2$ in
Theorem~\ref{thm:anosov}.

\subsection{Best constants}\label{sec:best-constants}
For $2\le q\le\infty$ and $b\ge0$, let
\begin{equation}\label{eq:supercritical-constant-definition}
 C_M(q,b)=\sup_{\lambda\ge e}(\log\lambda)^b
   \lambda^{-\sigma(q)}\|\Pi_\lambda\|_{2\to q},\qquad
 C_M(q)=C_M(q,1/2).
\end{equation}

\begin{corollary}\label{cor:all-constants}
As $q\downarrow q_c$,
\begin{equation}\label{eq:geometric-best-constants}
 \begin{aligned}
 C_M(q)&\lesssim_M(q-q_c)^{\beta_*-1/2}
      &&\text{on products manifolds of $k$ factors},\\
 C_M(q)&\lesssim_M(q-q_c)^{-1/(n+1)}
      &&\text{for manifolds without conjugate points},\\
 C_M(q)&\longrightarrow C_M(q_c)\in(0,\infty)
      &&\text{for manifolds with Anosov geodesic flow}.
 \end{aligned}
\end{equation}
Products of round spheres attain the first growth rate for every tuple
of factor dimensions, and the standard flat torus $\mathbb T^n=(S^1)^n$
attains the second. As $q\downarrow2$,
\begin{equation}\label{eq:constants-near-two}
 \begin{aligned}
 C_M(q,\beta_k(q))&\longrightarrow1 &&\text{on products manifolds of $k$ factors},\\
 C_M(q,\sigma(q))&\longrightarrow1 &&\text{for manifolds without conjugate points},\\
 C_M(q)\approx_M&(q-2)^{-1/2} &&\text{for manifolds with Anosov geodesic flow}.
 \end{aligned}
\end{equation}
\end{corollary}

\begin{proof}
\emph{The limit $q\downarrow q_c$.}
Equations \eqref{eq:window-inversion} and \eqref{eq:all-uniform-super}
give $C_M(q)\lesssim_M(q-q_c)^{b-1/2}$ when
\eqref{eq:common-critical-bound} holds. The three upper proofs in
Section~\ref{sec:main-proofs} give $b=\beta_*,1/q_c,1/2$, respectively.
On $M=\prod_iS^{n_i}$ choose $j=\lceil e^{1/(q-q_c)}\rceil$.
Then $\log\lambda_j=(q-q_c)^{-1}+O_n(1)$ by \eqref{eq:sphere-window-center}.
Using $\|u_j\|_q\ge |M|^{1/q-1/q_c}\|u_j\|_{q_c}$ and
\eqref{eq:sphere-lower-all} at $q_c$ gives
\[
 C_M(q)\gtrsim_n(\log\lambda_j)^{1/2-\beta_*}
 \lambda_j^{-n(1/q_c-1/q)}\approx_n(q-q_c)^{\beta_*-1/2}.
\]
Taking $k=n$ gives the flat-torus case in
\eqref{eq:geometric-best-constants}.
For manifolds with Anosov geodesic flow, $\sigma(q)$ is affine in $1/q$ on $[q_c,\infty]$, so
\eqref{eq:geometric-high} and interpolation give
\[
 C_M(q)\le C_M(q_c)^{q_c/q}C_M(\infty)^{1-q_c/q}.
\]
For each fixed $\lambda$ the normalized projector norm in
\eqref{eq:supercritical-constant-definition} is continuous in $q$,
since the range is finite dimensional. Taking the supremum in $\lambda$
gives $\liminf_{q\downarrow q_c}C_M(q)\ge C_M(q_c)>0$.

\emph{The limit $q\downarrow2$.}
Let $b(q)=\beta_k(q)$ on product manifolds and $b(q)=\sigma(q)$ for manifolds without conjugate
points. For $s=(n+1)(1/2-1/q)$, \eqref{eq:all-exponents} and
\eqref{eq:product-exponents} give $\sigma(q)=s/q_c$ and $b(q)=s b(q_c)$.
Orthogonality and interpolation imply
\[
 C_M(q,b(q))\le C_M(q_c,b(q_c))^s .
\]
The right side tends to one by \eqref{eq:all-upper} and \eqref{eq:geometric-low}.
At any fixed nonzero projection, the normalized norm tends to its
$L^2\to L^2$ norm, which is one. This proves the first two limits in
\eqref{eq:constants-near-two}.

For manifolds with Anosov geodesic flow, let $2<q\le q_0$ and $x=(q-2)\log\lambda$.
By \eqref{eq:smoothing-operators},
\[
 \sqrt{(q-2)T}\,\lambda^{-(q-2)/(32q)}
 \le \sqrt{cx}\,e^{-x/(32q_0)}\lesssim_M1 .
\]
Thus \eqref{eq:anosov-refinement}, \eqref{eq:anosov-fine-vector} and
\eqref{eq:window-inversion} give $C_M(q)\lesssim_M(q-2)^{-1/2}$.
For the lower bound, Weyl's law gives an eigenfrequency
\[
 e^{1/(q-2)}\le\lambda\le2e^{1/(q-2)}
\]
for $q$ sufficiently close to two. Let $Pe_\lambda=\lambda e_\lambda$
and $\|e_\lambda\|_2=1$. Since $\Pi_\lambda e_\lambda=e_\lambda$ and
$\sigma(q)=(n-1)(q-2)/(4q)$, H\"older's inequality gives
\[
 C_M(q)\ge(\log\lambda)^{1/2}\lambda^{-\sigma(q)}
               |M|^{1/q-1/2}\gtrsim_M(q-2)^{-1/2}.\qedhere
\]
\end{proof}


\begin{thebibliography}{99}
\setlength{\baselineskip}{10.5pt}
\bibitem{Berard}
P. H. B\'erard,
On the wave equation on a compact Riemannian manifold without conjugate points,
\emph{Math. Z.} \textbf{155} (1977), no.~3, 249--276.

\bibitem{BHS} M. D. Blair, X. Huang, and C. D. Sogge,
Improved spectral projection estimates,
\emph{J. Eur. Math. Soc.} (2024), published online first.
doi:10.4171/JEMS/1571.

\bibitem{BS19} M. D. Blair and C. D. Sogge,
Logarithmic improvements in $L^p$ bounds for eigenfunctions at the
critical exponent in the presence of nonpositive curvature,
\emph{Invent. Math.} \textbf{217} (2019), no.~2, 703--748.

\bibitem{Bonthonneau}
Y. Bonthonneau,
The $\Theta$ function and the Weyl law on manifolds without conjugate points,
\emph{Doc. Math.} \textbf{22} (2017), 1275--1283.

\bibitem{CV} A. P. Calder\'on and R. Vaillancourt,
On the boundedness of pseudo-differential operators,
\emph{J. Math. Soc. Japan} \textbf{23} (1971), no.~2, 374--378.

\bibitem{CGbeams} Y. Canzani and J. Galkowski,
Eigenfunction concentration via geodesic beams,
\emph{J. reine angew. Math.} \textbf{775} (2021), 197--257.

\bibitem{CG23} Y. Canzani and J. Galkowski,
Growth of high $L^p$ norms for eigenfunctions: an application of
geodesic beams, \emph{Anal. PDE} \textbf{16} (2023), no.~10, 2267--2325.

\bibitem{CGWeyl} Y. Canzani and J. Galkowski,
Weyl remainders: an application of geodesic beams,
\emph{Invent. Math.} \textbf{232} (2023), no.~3, 1195--1272.

\bibitem{DGtor} C. Demeter and P. Germain,
$L^2$ to $L^p$ bounds for spectral projectors on the Euclidean two-dimensional torus,
\emph{Proc. Edinb. Math. Soc.} (2) \textbf{67} (2024), no.~2, 431--459.

\bibitem{Eberlein} P. Eberlein,
When is a geodesic flow of Anosov type? I,
\emph{J. Differential Geom.} \textbf{8} (1973), no.~3, 437--463.

\bibitem{GMcyl} P. Germain and S. Myerson,
Bounds for spectral projectors on the Euclidean cylinder,
\emph{C. R. Math. Acad. Sci. Paris} \textbf{360} (2022), 1257--1262.

\bibitem{GRM} P. Germain and S. L. Rydin Myerson,
Bounds for spectral projectors on tori, \emph{Forum Math. Sigma}
\textbf{10} (2022), Paper No.~e24, 20 pp.

\bibitem{GRMg} P. Germain and S. L. Rydin Myerson,
Bounds for spectral projectors on generic tori,
\emph{Math. Ann.} \textbf{388} (2024), no.~1, 731--767.

\bibitem{GRMP} P. Germain, S. L. Rydin Myerson, and D. Pezzi,
Bounds for spectral projectors on the three-dimensional torus,
\emph{Ars Inven. Anal.} (2026), Paper No.~6, 49 pp.

\bibitem{HT} A. Hassell and M. Tacy,
Improvement of eigenfunction estimates on manifolds of nonpositive curvature,
\emph{Forum Math.} \textbf{27} (2015), no.~3, 1435--1451.

\bibitem{Hor68} L. H\"ormander,
The spectral function of an elliptic operator,
\emph{Acta Math.} \textbf{121} (1968), 193--218.

\bibitem{Hor73} L. H\"ormander,
Oscillatory integrals and multipliers on $FL^p$,
\emph{Ark. Mat.} \textbf{11} (1973), 1--11.

\bibitem{HorSP} L. H\"ormander, \emph{The Analysis of Linear Partial Differential
Operators I: Distribution Theory and Fourier Analysis}, 2nd ed.,
Grundlehren der mathematischen Wissenschaften, vol.~256, Springer, Berlin, 1990.

\bibitem{HS} X. Huang and C. D. Sogge,
Curvature and sharp growth rates of log-quasimodes on compact manifolds,
\emph{Invent. Math.} \textbf{239} (2025), no.~3, 947--1008.

\bibitem{HST} X. Huang, C. D. Sogge, and M. E. Taylor,
Product manifolds with improved spectral cluster and Weyl remainder estimates,
in \emph{From Classical Analysis to Analysis on Fractals:
A Tribute to Robert Strichartz, Volume 1},
Applied and Numerical Harmonic Analysis, Birkh\"auser, Cham, 2023, 109--136.

\bibitem{Hwang} I. L. Hwang,
The $L^2$-boundedness of pseudodifferential operators,
\emph{Trans. Amer. Math. Soc.} \textbf{302} (1987), no.~1, 55--76.

\bibitem{IW} A. Iosevich and E. Wyman,
Weyl law improvement for products of spheres,
\emph{Anal. Math.} \textbf{47} (2021), no.~3, 593--612.

\bibitem{Keeler} B. Keeler,
A logarithmic improvement in the two-point Weyl Law for manifolds without
conjugate points, \emph{Ann. Inst. Fourier (Grenoble)} \textbf{74} (2024),
no.~2, 719--762.

\bibitem{Klingenberg} W. Klingenberg,
Riemannian manifolds with geodesic flow of Anosov type,
\emph{Ann. of Math.} (2) \textbf{99} (1974), no.~1, 1--13.

\bibitem{Landau} E. Landau,
Ueber die Anzahl der Gitterpunkte in gewissen Bereichen (Zweite Abhandlung),
\emph{Nachr. Ges. Wiss. G\"ottingen, Math.-Phys. Kl.} (1915), 209--243.

\bibitem{Lee06} S. Lee,
Linear and bilinear estimates for oscillatory integral operators
related to restriction to hypersurfaces,
\emph{J. Funct. Anal.} \textbf{241} (2006), no.~1, 56--98.

\bibitem{ManasseMisner1963} F. K. Manasse and C. W. Misner,
Fermi normal coordinates and some basic concepts in differential geometry,
\emph{J. Math. Phys.} \textbf{4} (1963), no.~6, 735--745.

\bibitem{Mane} R. Ma\~n\'e,
On a theorem of Klingenberg, in \emph{Dynamical Systems and Bifurcation
Theory} (Rio de Janeiro, 1985), Pitman Res. Notes Math. Ser., vol.~160,
Longman Scientific \& Technical, Harlow, 1987, 319--345.

\bibitem{Pezzi} D. Pezzi, Sharp spectral projection estimates for the torus at
$p=2(n+1)/(n-1)$, \emph{J. Geom. Anal.} \textbf{35} (2025), no.~1,
Paper No.~10, 30 pp.

\bibitem{Sog88} C. D. Sogge,
Concerning the $L^p$ norm of spectral clusters for second-order
elliptic operators on compact manifolds,
\emph{J. Funct. Anal.} \textbf{77} (1988), no.~1, 123--138.

\bibitem{SogFIO} C. D. Sogge,
\emph{Fourier Integrals in Classical Analysis}, 2nd ed.,
Cambridge Tracts in Mathematics, vol.~210, Cambridge University Press,
Cambridge, 2017.

\bibitem{TaylorPDEI} M. E. Taylor,
\emph{Partial Differential Equations I: Basic Theory}, 2nd ed.,
Applied Mathematical Sciences, vol.~115, Springer, New York, 2011.

\bibitem{TeschlODE} G. Teschl,
\emph{Ordinary Differential Equations and Dynamical Systems},
Graduate Studies in Mathematics, vol.~140,
American Mathematical Society, Providence, RI, 2012.

\bibitem{WangZoll} Y. Wang,
Weyl formula improvement for product of Zoll manifolds,
preprint, arXiv:2506.02299, 2025.

\end{thebibliography}
\end{document}